\pdfoutput=1
\documentclass[preprint,11pt,authoryear]{elsarticle}

\usepackage[a4paper,margin=2.2cm]{geometry}
\usepackage{setspace}
\usepackage{microtype}
\usepackage{graphicx}
\usepackage{multirow}
\usepackage{amsmath,amssymb,amsthm,amsfonts}
\usepackage{mathtools}
\usepackage[scr=rsfs]{mathalpha}
\usepackage{xcolor}
\usepackage{booktabs}
\usepackage{tabularx}
\usepackage{placeins}
\usepackage[ruled,vlined,linesnumbered]{algorithm2e}
\usepackage[colorlinks=true,citecolor=blue,linkcolor=blue,urlcolor=blue,bookmarksdepth=3]{hyperref}
\makeatletter
\def\ps@pprintTitle{%
  \let\@oddhead\@empty
  \let\@evenhead\@empty
  \def\@oddfoot{\reset@font\hfil\thepage\hfil}%
  \let\@evenfoot\@oddfoot
}
\makeatother

\newcommand{\doi}[1]{\href{https://doi.org/#1}{\nolinkurl{https://doi.org/#1}}}

\theoremstyle{plain}
\newtheorem{theorem}{Theorem}[section]
\newtheorem{proposition}[theorem]{Proposition}
\newtheorem{corollary}[theorem]{Corollary}

\theoremstyle{remark}

\newcommand{\R}{\mathbb{R}}
\newcommand{\Z}{\mathbb{Z}}
\newcommand{\X}{\mathcal{X}}
\newcommand{\U}{\mathcal{U}}
\newcommand{\cZ}{\mathcal{Z}}
\newcommand{\cR}{\mathcal{R}}
\newcommand{\sH}{\mathscr{H}}
\newcommand{\pos}[1]{[#1]_+}
\newcommand{\vertset}{\operatorname{vert}}
\newcommand{\alg}[1]{\texttt{#1}}

\SetKwInput{KwIn}{Input}
\SetKwInput{KwOut}{Output}
\SetKwFor{ForEach}{for each}{do}{end}
\SetKwComment{tcp}{$\triangleright\ $}{}
\SetAlCapNameFnt{\small\bfseries}
\SetAlCapFnt{\small}
\SetAlFnt{\singlespacing\footnotesize}
\SetAlgoNlRelativeSize{-1}
\SetNlSty{bfseries}{}{}
\DontPrintSemicolon

\graphicspath{{figures/}}

\begin{document}

\begin{frontmatter}

\title{Joint Parameter Decomposition and Exact Algorithms for Min--Max--Min Robust Combinatorial Optimization under Budgeted Uncertainty}

\author[zju1]{Xuhe Tan}
\ead{3190105342@zju.edu.cn}

\author[zju1,zju2]{Chuanhou Gao\corref{cor1}}
\ead{gaochou@zju.edu.cn}
\cortext[cor1]{Corresponding author.}

\affiliation[zju1]{organization={School of Mathematical Sciences, Zhejiang University},
            city={Hangzhou},
            postcode={310058},
            country={China}}

\affiliation[zju2]{organization={Center for Interdisciplinary Applied Mathematics, Zhejiang University},
            city={Hangzhou},
            postcode={310058},
            country={China}}

\begin{abstract}
In min--max--min robust binary combinatorial optimization under continuous budgeted uncertainty, a decision maker prepares a small portfolio of feasible solutions in advance and implements the cheapest one after costs are realized. Existing parameter decompositions fix a single uncertainty budget and discretize dual variables sequentially, breaking their joint polyhedral geometry and generating many redundant non-vertex subproblems. We show that, for any number of alternatives, local binary selection patterns across coordinates induce a common hyperplane arrangement whose vertices form a complete candidate set independent of the feasible set and budget, tightening existing candidate-count bounds. A matching lower bound establishes the optimal polynomial order of domain-independent parameter candidate sets for every fixed number of alternatives. For two alternatives, symmetry yields an explicit candidate set with a tight quadratic bound, reducing worst-case coordination subproblems from cubic to quadratic in distinct deviations across all binary feasible sets. Pairing this arrangement with dominance screening yields fast exact fixed-budget algorithms and recovers the full budget-response curve and portfolio-switching thresholds in one pass, without fixing the budget beforehand. Across selection, series-parallel shortest path, and minimum knapsack benchmarks up to dimension 1,600, our algorithms solve all instances with lower runtime and memory than existing exact methods, running one to two orders of magnitude faster than sequential baselines. The full curves show that optimal portfolios remain stable across wide budget intervals and that two alternatives capture most of the worst-case cost reduction of three.
\end{abstract}


\end{frontmatter}

\section{Introduction}\label{sec:intro}

\subsection{Background}\label{sec:intro_bg}

Many operational planning problems require committing to discrete decisions before uncertain costs are realized. In emergency logistics and multistage transportation routing, dispatchers often pre-approve a small set of contingency routes before travel times or disruptions become known. Similarly, in capacity-constrained procurement and project portfolio selection, managers frequently pre-contract backup supply plans or approve a shortlist of project bundles in advance to hedge against price spikes. In such settings, hedging with a single static robust solution \citep{bental1998robust,bental2009robust,bertsimas2011theory} can be overly conservative, whereas fully adjustable two-stage recourse \citep{bental2004adjustable} is often operationally impractical because every candidate plan must be vetted or contracted beforehand, and can also be computationally intractable. Under \emph{finite adaptability}, or \emph{$k$-adaptability} \citep{bertsimas2010finite,hanasusanto2015k}, the decision maker prepares at most $k$ feasible alternatives in advance and implements the cheapest one once costs are realized.

When the feasible set is deterministic and uncertainty enters only through linear objective coefficients, finite adaptability reduces to \emph{min--max--min robust combinatorial optimization} ($k$-MMM) \citep{buchheim2017min,chassein2019faster}. The outer minimization selects a tuple of $k$ feasible solutions, the adversary chooses a worst-case cost scenario, and the inner minimization executes the least costly prepared solution. A small number of complementary alternatives (e.g., $k=2$ or $3$) can reduce the worst-case cost compared with a single robust solution.

We work with the \emph{continuous budgeted uncertainty set} of \citet{bertsimas2003robust,bertsimas2004price}, where each cost may increase continuously up to a given deviation bound subject to an uncertainty budget $\Gamma\ge 0$ on the sum of normalized deviations. Two challenges limit the practical use of exact $k$-MMM models. First, the runtime and memory requirements of exact solvers grow rapidly with both the dimension and the number of distinct deviations. Second, decision makers rarely know the appropriate conservatism budget $\Gamma$ in advance, and single-budget solvers make it costly to explore how protection cost trades off against risk exposure. Computing the full budget-response curve $V_k(\Gamma)$ over $\Gamma\ge 0$ in one pass addresses this issue directly. It shows how much an additional alternative lowers worst-case cost at each budget, where the optimal contingency portfolio switches, and beyond which saturation budget extra alternatives bring no further savings.

\subsection{Related Literature}\label{sec:intro_lit}

For $k=1$, $k$-MMM reduces to static robust combinatorial optimization \citep{kouvelis1997robust,aissi2009min,kasperski2016robust,buchheim2018robust}. Under continuous budgeted uncertainty, \citet{bertsimas2003robust} reduce any static binary problem in dimension $n$ to at most $n+1$ nominal problems; for integer budgets, \citet{alvarez2013note} and \citet{lee2014short} tighten this bound, and \citet{poss2013robust,poss2018robust} extends the reduction to variable budgets and knapsack polyhedral sets. With $k\ge 2$ alternatives, solutions hedge complementary scenarios jointly, so single-solution reductions no longer apply.

In broader two-stage adjustable robust optimization \citep{bental2004adjustable,yanikoglu2019survey}, column-and-constraint generation \citep{zeng2013solving} and oracle-based methods for binary recourse \citep{kammerling2020oracle} provide general frameworks. For finite adaptability \citep{bertsimas2010finite}, \citet{hanasusanto2015k} derive a compact mixed-integer linear programming (MILP) reformulation by dualization and linearization and obtain complexity and approximation results. Subsequent work partitions the uncertainty set iteratively for multistage mixed-integer problems \citep{postek2016multistage}, develops branch-and-bound schemes for $K$-adaptability \citep{subramanyam2020k}, learns node-selection policies to accelerate branching \citep{julien2025machine}, and derives general bounds on the number of policies required for optimality \citep{kurtz2026bounding}.

For combinatorial $k$-MMM without first-stage design variables, earlier work studies structural and complexity properties under convex and discrete uncertainty \citep{buchheim2017min,buchheim2018complexity}, approximation guarantees \citep{kurtz2024approximation}, and row-and-column generation under discrete budgeted sets \citep{goerigk2020min}, where the problem can become NP-hard even for polynomially solvable nominal domains. Under continuous budgeted uncertainty, \citet{chassein2019faster} propose an alternating heuristic, a spatial branch-and-bound method for $k=2$, and nominal-threshold enumeration for small $k$. Domain-independent scenario-generation methods include vertex $p$-center cutting planes with dominance pruning and a finite-pool heuristic \citep{arslan2022min}, logic-based Benders decomposition with double-oracle iterations \citep{ghahtarani2023double}, and data-driven scenario prediction under discrete uncertainty \citep{goerigk2025data}; however, branching, enumeration, and scenario-generation approaches can all encounter exponentially many tuples or scenarios as $n$ or $\Gamma$ grows.

Closest to our work are finite parameter decompositions exploiting the dual of continuous budgeted uncertainty. \citet[Theorem~1]{chassein2019faster} reduce $k$-MMM to $O_k(n^{2k-1})$ \emph{coordination subproblems} parameterized by dual solution weights and the budget dual variable. \citet{chassein2021complexity} refine this to $O(4^{k^2}n^{2k-1})$ subproblems by enumerating candidate weights first and budget-dual breakpoints second, and design polynomial-time two-solution coordination algorithms for cardinality-constrained selection and series-parallel shortest path. For the special case of single-item selection ($p=1$), \citet{brauner2024single} obtain an $O(n^2\log n)$ exact algorithm; for general cardinality $p$, the sequential decomposition of \citet{chassein2021complexity} yields an $O(q^3 n\log n)\le O(n^4\log n)$ algorithm for $k=2$, where $q\le n$ denotes the number of distinct deviations. For general binary feasible sets, projecting intersections onto the weight simplex and then discretizing the budget dual variable per slice breaks the joint polyhedral geometry of the dual parameter space, generating many non-vertex grid points. Moreover, existing decompositions are formulated for a single fixed budget and do not exploit budget independence to trace the full response curve over $\Gamma$.

\subsection{Contributions}\label{sec:intro_contrib}
We develop an exact joint parameter-decomposition framework for $k$-MMM covering both fixed budgets and continuous budget intervals. Our main contributions are as follows.

\begin{enumerate}
\item We show that local binary selection patterns induce a common hyperplane arrangement whose vertices and coordination values are independent of both the feasible set and $\Gamma$ (Theorem~\ref{thm:joint_decomp}). This tightens the candidate upper bound to $O(q^k 2^{k^2})$ with $k!$ weight symmetry (Proposition~\ref{prop:count}) and matches an $\Omega_k(q^k)$ universal lower bound in polynomial order for every fixed $k\ge 1$ (Proposition~\ref{prop:lower_bound_universal}). For $k=2$, an explicit construction attains the tight vertex-count bound $q^2+2q+2$ (Propositions~\ref{prop:k2_explicit} and~\ref{prop:inclusion}).

\item For fixed budgets and general $k\ge 1$, we pair this arrangement with a compact MILP coordination formulation, two-tier dominance screening (Proposition~\ref{prop:lower_bounds}), and a static dual cutoff (Proposition~\ref{prop:static_theta_cap}). For $k=2$, worst-case complexity drops to $O(q^2 n\log n)$ for selection and $O(m\log m+q^2 m)$ for $m$-edge series-parallel shortest path (Corollary~\ref{cor:poly_complexity}), while minimum knapsack reduces to $O(q^2)$ compact MILPs with a shared constraint matrix and objective cutoff.

\item Exploiting budget independence, we recover $V_k(\Gamma)$, representative optimal tuples, and switching thresholds in one pass via a static warm start, logarithmic-time concavity dominance testing (Proposition~\ref{prop:finite_check}), and active-line updates (Theorem~\ref{thm:alg2_correct}). Extensive experiments across three combinatorial classes benchmark our two-solution algorithms against six exact methods and matched sequential baselines, complemented by a $k=3$ study validating the general-$k$ MILP.
\end{enumerate}

Section~\ref{sec:model} gives the formulation and dual representation; Sections~\ref{sec:joint} and~\ref{sec:fixed_budget} develop the joint decomposition, screening bounds, and two-solution algorithms; Section~\ref{sec:curve} treats the full budget-response curve; Sections~\ref{sec:comp} and~\ref{sec:conclusion} present the computational study and conclusions. Appendix~\ref{app:oracles} details the polynomial oracles, and Appendix~\ref{app:supp_tables} reports supplementary numerical tables.
\section{Problem Formulation and Dual Representation}\label{sec:model}

\subsection{Problem Definition and Budgeted Uncertainty Set}\label{sec:model_formulation}

Let $n\ge 1$ be the dimension, $[n]=\{1,\ldots,n\}$, and $\X\subseteq\{0,1\}^n$ a nonempty finite feasible set. Given $k\in\Z_{>0}$, the decision maker selects a tuple $X=(x^1,\ldots,x^k)\in\X^k$ in advance (allowing repetitions for fewer than $k$ distinct solutions) and implements the cheapest solution once costs $\tilde c$ are realized. Throughout, $\log x$ abbreviates $\max\{1,\log x\}$ in asymptotic bounds.

Let $c\in\R^n$ be nominal costs and $d\in\R_+^n$ maximum upward deviations. Following \citet{bertsimas2003robust,bertsimas2004price}, we adopt the continuous budgeted uncertainty set permitting noninteger $\Gamma\ge 0$:
\begin{equation}\label{eq:uncertainty_set}
\cZ_\Gamma=\left\{z\in[0,1]^n:\sum_{i=1}^n z_i\le\Gamma\right\},
\qquad
\U_\Gamma=\left\{c+d\circ z:z\in\cZ_\Gamma\right\},
\end{equation}
where $d\circ z=(d_1 z_1,\ldots,d_n z_n)$ and $z_i\in[0,1]$ is the fractional deviation of coordinate $i$. For $\Gamma=0$, we obtain the nominal problem with $\U_0=\{c\}$. As $\Gamma$ increases, more costs may deviate simultaneously. For $\Gamma\ge n$, the uncertainty set is the full interval box. Unlike discrete budgeted uncertainty ($z\in\{0,1\}^n$; see \citealt{goerigk2020min}), the polyhedron $\cZ_\Gamma$ allows worst-case evaluation by linear programming.

For a fixed tuple $X=(x^1,\ldots,x^k)\in\X^k$ and budget $\Gamma$, the \emph{robust cost} and the $k$-MMM optimal value are
\begin{equation}\label{eq:robust_value}
R_X(\Gamma)=\max_{z\in\cZ_\Gamma}\min_{j\in[k]}
\left\{c^\top x^j+\sum_{i=1}^n d_i x_i^j z_i\right\},
\end{equation}
\begin{equation}\label{eq:kmmm}
V_k(\Gamma)=\min_{X\in\X^k} R_X(\Gamma).
\end{equation}
Because $\X$ is unaffected by cost realizations, every prepared solution stays feasible in every scenario. Fixing $\Gamma_0$ defines the single-budget problem, while varying $\Gamma\ge 0$ yields the full budget-response curve $V_k(\Gamma)$.

\subsection{Dual Reformulation and Bounded Coordination Subproblems}\label{sec:model_dual}

To combine the adversary's problem $R_X(\Gamma)$ with the outer minimization in \eqref{eq:kmmm}, introduce $t\in\R$ bounding the cost of all $k$ solutions from below and write \eqref{eq:robust_value} as the linear program
\begin{equation}\label{eq:adv_primal}
\begin{aligned}
R_X(\Gamma)=\max_{z,t}\quad &t\\
\text{s.t.}\quad
&t-\sum_{i=1}^n d_i x_i^j z_i\le c^\top x^j\quad (j\in[k]),\\
&\sum_{i=1}^n z_i\le\Gamma,\qquad 0\le z_i\le 1\quad (i\in[n]).
\end{aligned}
\end{equation}
Since $\cZ_\Gamma$ is nonempty and compact, \eqref{eq:adv_primal} attains a finite optimum and strong duality holds. Introducing nonnegative dual multipliers $\alpha_j$ ($j\in[k]$), $\theta$, and $\lambda_i$ ($i\in[n]$) for the three constraint groups \citep{hanasusanto2015k,chassein2019faster,chassein2021complexity} yields
\begin{equation}\label{eq:adv_dual_full}
\begin{aligned}
R_X(\Gamma)=\min_{\alpha,\theta,\lambda\ge 0}\quad
&\sum_{j=1}^k \alpha_j c^\top x^j+\Gamma\theta+\sum_{i=1}^n\lambda_i\\
\text{s.t.}\quad
&\sum_{j=1}^k \alpha_j=1,\qquad
\theta+\lambda_i\ge d_i\sum_{j=1}^k \alpha_j x_i^j\quad (i\in[n]).
\end{aligned}
\end{equation}
Let $\Delta_k=\{\alpha\in\R_+^k:\sum_{j=1}^k \alpha_j=1\}$ and $\pos{u}=\max\{u,0\}$. For fixed $(\alpha,\theta)$, the optimal choice is $\lambda_i=\pos{d_i\sum_{j=1}^k \alpha_j x_i^j-\theta}$. We thus obtain the compact dual form
\begin{equation}\label{eq:adv_dual}
R_X(\Gamma)=\min_{\substack{\alpha\in\Delta_k\\\theta\ge 0}}
\left\{\sum_{j=1}^k \alpha_j c^\top x^j+\Gamma\theta
+\sum_{i=1}^n\pos{d_i\sum_{j=1}^k\alpha_j x_i^j-\theta}\right\}.
\end{equation}

Substituting \eqref{eq:adv_dual} into \eqref{eq:kmmm} and exchanging the two minimizations isolates the \emph{fixed-parameter coordination subproblem} for each $w=(\alpha,\theta)\in\Delta_k\times\R_+$:
\begin{equation}\label{eq:coord_def}
H_w=H(\alpha,\theta)=\min_{X\in\X^k}
\left\{\sum_{j=1}^k\alpha_j c^\top x^j
+\sum_{i=1}^n\pos{d_i\sum_{j=1}^k\alpha_j x_i^j-\theta}\right\}.
\end{equation}
The first term is the weighted sum of nominal costs. The second couples the $k$ solutions through the weighted coverage $\sum_{j=1}^k \alpha_j x_i^j$ of each item and penalizes overlap on items with large deviations.

Let $d_{\max}=\max_{i\in[n]} d_i$ and define the compact parameter domain
\begin{equation}\label{eq:param_domain}
P_k=\Delta_k\times[0,d_{\max}].
\end{equation}
As in \citet{chassein2019faster} and \citet{chassein2021complexity}, restricting $\theta$ to $[0,d_{\max}]$ preserves optimality.

\begin{proposition}[Bounded coordination representation]\label{prop:bounded_coord}
For every positive integer $k$ and uncertainty budget $\Gamma\ge 0$,
\begin{equation}\label{eq:bounded_coord}
V_k(\Gamma)=\min_{w=(\alpha,\theta)\in P_k}\left\{H_w+\Gamma\theta\right\},
\end{equation}
and the minimum on the right-hand side is attained in $P_k$.
\end{proposition}

\begin{proof}
By strong LP duality \eqref{eq:adv_primal}--\eqref{eq:adv_dual} and exchanging the minimizations over the finite set $\X^k$ and $\Delta_k\times\R_+$, we obtain $V_k(\Gamma)=\inf_{\alpha\in\Delta_k,\,\theta\ge 0}\{H(\alpha,\theta)+\Gamma\theta\}$. It remains to restrict $\theta$ to $[0,d_{\max}]$ and establish attainment. Since $x_i^j\in\{0,1\}$ and $\alpha\in\Delta_k$, we have $0\le\sum_{j=1}^k\alpha_j x_i^j\le 1$, so $d_i\sum_{j=1}^k\alpha_j x_i^j\le d_{\max}$. Hence for $\theta>d_{\max}$ all positive-part terms vanish at both $\theta$ and $d_{\max}$, implying $H(\alpha,\theta)=H(\alpha,d_{\max})$ while $\Gamma d_{\max}\le\Gamma\theta$. Thus $H(\alpha,d_{\max})+\Gamma d_{\max}\le H(\alpha,\theta)+\Gamma\theta$, restricting the search without loss to the compact set $P_k=\Delta_k\times[0,d_{\max}]$. Finally, for each $X\in\X^k$, the inner objective of \eqref{eq:adv_dual} is continuous in $w=(\alpha,\theta)$ on $P_k$, so their finite pointwise minimum $w\mapsto H_w+\Gamma\theta$ is continuous on $P_k$ and attains its minimum by Weierstrass's theorem.
\end{proof}

Note that Proposition~\ref{prop:bounded_coord} isolates $\Gamma$ in $\Gamma\theta$: neither $H_w$ nor its optimal tuples depend on $\Gamma$.

\section{Joint Finite-Candidate Decomposition}\label{sec:joint}

\subsection{Hyperplane Arrangement and Candidate Count}\label{sec:joint_general}

Although $|\X^k|$ can grow exponentially with $n$, at each coordinate $i\in[n]$ a tuple $X=(x^1,\ldots,x^k)\in\X^k$ produces one of only $2^k$ local selection patterns $s_i(X)=(x_i^1,\ldots,x_i^k)\in\{0,1\}^k$. We write the dual objective in \eqref{eq:adv_dual} as a function of $w=(\alpha,\theta)\in P_k$,
\begin{equation}\label{eq:GX_def}
G_X(w;\Gamma)=\sum_{j=1}^k \alpha_j c^\top x^j+\Gamma\theta
+\sum_{i=1}^n\pos{d_i\alpha^\top s_i(X)-\theta},
\end{equation}
where each positive-part term can change slope only across the hyperplane $\theta=d_i\alpha^\top s_i(X)$. Let $D=\{d_i:i\in[n]\}$ be the set of distinct deviations with $q=|D|\le n$. In the $k$-dimensional affine space $E_k=\{(\alpha,\theta)\in\R^k\times\R:\mathbf{1}^\top\alpha=1\}$, collecting all kink hyperplanes over $d\in D$ and $s\in\{0,1\}^k$ gives a \emph{common hyperplane family} independent of both $X$ and $\Gamma$:
\begin{equation}\label{eq:hyperplane_family}
\sH_k=\left\{\{(\alpha,\theta)\in E_k:\theta=d\,\alpha^\top s\}:d\in D,\ s\in\{0,1\}^k\right\}.
\end{equation}

The family $\sH_k$ induces a finite polyhedral decomposition of $P_k$ whose full-dimensional chambers have disjoint interiors \citep{zaslavsky1975facing,edelsbrunner1987algorithms}. Set $\ell_{d,s}(w)=d\,\alpha^\top s-\theta$. Each sign vector $\sigma\in\{-1,1\}^{D\times\{0,1\}^k}$ defines a (possibly empty or lower-dimensional) closed polyhedral cell
\begin{equation}\label{eq:cell_def}
C_\sigma=P_k\cap\bigcap_{\substack{d\in D\\s\in\{0,1\}^k}}\left\{w\in E_k:\sigma_{d,s}\ell_{d,s}(w)\ge 0\right\}.
\end{equation}
On each closed cell $C_\sigma$, every positive-part term in \eqref{eq:GX_def} is identically zero or equal to its affine argument; hence $G_X(\,\cdot\,;\Gamma)$ is affine on $C_\sigma$ for every $X\in\X^k$ and attains its minimum at a vertex whenever $C_\sigma\ne\varnothing$. Writing $\vertset(C)$ for the vertices of $C$, we define the \emph{joint candidate set}
\begin{equation}\label{eq:Wk_def}
W_k=\bigcup_{\sigma:C_\sigma\ne\varnothing}\vertset(C_\sigma).
\end{equation}

\begin{theorem}[Joint finite-candidate decomposition]\label{thm:joint_decomp}
For every positive integer $k$ and every uncertainty budget $\Gamma\ge 0$,
\begin{equation}\label{eq:joint_decomp}
V_k(\Gamma)=\min_{w=(\alpha,\theta)\in W_k}\left\{H_w+\Gamma\theta\right\}.
\end{equation}
The candidate set $W_k$ depends only on $k$ and $D$, and is complete for all $\Gamma\ge 0$ and every binary feasible set $\X\subseteq\{0,1\}^n$.
\end{theorem}

\begin{proof}
By Proposition~\ref{prop:bounded_coord} and finiteness of $\X^k$, some joint optimum $(X^\star,w^\star)\in\X^k\times P_k$ satisfies $G_{X^\star}(w^\star;\Gamma)=V_k(\Gamma)$. Setting $\sigma_{d,s}=+1$ when $\ell_{d,s}(w)\ge 0$ and $-1$ otherwise places any $w\in P_k$ in $C_\sigma$, so the nonempty cells cover $P_k$. Pick a cell $C_\sigma\ni w^\star$; as the intersection of the bounded polyhedron $P_k$ with finitely many closed half-spaces, $C_\sigma$ is a nonempty polytope and equals the convex hull of $\vertset(C_\sigma)=\{v^1,\ldots,v^L\}\subseteq W_k$. For every $i\in[n]$, with $d=d_i$ and $s=s_i(X^\star)$, $\pos{\ell_{d,s}(w)}$ equals $\ell_{d,s}(w)$ on $C_\sigma$ if $\sigma_{d,s}=+1$ and $0$ if $\sigma_{d,s}=-1$, so $G_{X^\star}(\,\cdot\,;\Gamma)$ is affine on $C_\sigma$. Writing $w^\star=\sum_{t=1}^L \mu_t v^t$ with $\mu\in\Delta_L$ gives $G_{X^\star}(w^\star;\Gamma)=\sum_{t=1}^L \mu_t G_{X^\star}(v^t;\Gamma)\ge \min_{t\in[L]} G_{X^\star}(v^t;\Gamma)$. Picking a minimizing vertex $v=(\alpha_v,\theta_v)\in\vertset(C_\sigma)\subseteq W_k$, we obtain
\[
V_k(\Gamma)
\le \min_{w\in W_k}\left\{H_w+\Gamma\theta\right\}
\le H_v+\Gamma\theta_v
\le G_{X^\star}(v;\Gamma)
\le G_{X^\star}(w^\star;\Gamma)
=V_k(\Gamma),
\]
using $W_k\subseteq P_k$ for the first inequality and the definition of $H_v$ for the third. Equality holds throughout, proving \eqref{eq:joint_decomp}. Independence of \eqref{eq:hyperplane_family}--\eqref{eq:Wk_def} from $\Gamma$ and $\X$ establishes completeness across all budgets and binary feasible sets.
\end{proof}

To bound $|W_k|$, adjoin the boundary hyperplanes of $P_k$ to $\sH_k$ and discard duplicates and empty hyperplanes in $E_k$. Because $s=\mathbf{0}$ yields $\theta=0$ and $(s,d)=(\mathbf{1},d_{\max})$ already yields $\theta=d_{\max}$, the remaining nontrivial hyperplanes (nonzero patterns plus $\alpha_j=0$ and $\theta=0$) satisfy
\begin{equation}\label{eq:hyperplane_count}
h\le h_0:=q(2^k-1)+k+1.
\end{equation}

\begin{proposition}[Joint candidate count]\label{prop:count}
The cardinality of the joint candidate set $W_k$ satisfies
\begin{equation}\label{eq:count_bound}
|W_k|\le\binom{q(2^k-1)+k+1}{k}\le 3q^k 2^{k^2}\le 3n^k 2^{k^2}.
\end{equation}
Permutation symmetry allows restricting the weights to the ordered simplex $\Delta_k^{\le}=\{\alpha\in\Delta_k:\alpha_1\le\cdots\le\alpha_k\}$, reducing the parameter search domain by a factor of $k!$ while preserving \eqref{eq:joint_decomp}.
\end{proposition}

\begin{proof}
If $d_{\max}=0$, then $D=\{0\}$, $q=1$, $P_k=\Delta_k\times\{0\}$, and $W_k=\{(e_j,0):j\in[k]\}$, so $|W_k|=k\le\binom{2^k+k}{k}\le 3\cdot 2^{k^2}$.

Assume $d_{\max}>0$. The affine space $E_k=\{(\alpha,\theta):\mathbf{1}^\top\alpha=1\}$ has dimension $k$. Adjoining the boundary hyperplanes of $P_k$ to $\sH_k$ and deduplicating yields a family $\widetilde{\sH}_k$ of size $h=|\widetilde{\sH}_k|\le h_0$ as in \eqref{eq:hyperplane_count}. For any vertex $v\in W_k$ of a cell $C_\sigma$, if the active hyperplanes $\widetilde{\sH}_k(v)\subseteq\widetilde{\sH}_k$ had normal rank $<k$ in the tangent space $T_k=\{(\delta_\alpha,\delta_\theta):\mathbf{1}^\top\delta_\alpha=0\}$, some nonzero $\delta\in T_k$ orthogonal to all active normals would satisfy $v\pm\varepsilon\delta\in C_\sigma$ for small $\varepsilon>0$, contradicting extremality of $v$. Thus $v$ is the unique intersection of $k$ hyperplanes in $\widetilde{\sH}_k$ with linearly independent normals, giving an injection into $k$-subsets of $\widetilde{\sH}_k$ and hence $|W_k|\le\binom{h}{k}\le\binom{h_0}{k}$.

Set $A=q2^k\ge 2^k$, so $h_0\le A+k+1$:
\begin{itemize}
\item For $k\ge 4$, $k+1<2^k\le A$ and $k!\ge 2^k$ (by induction from $4!=24>16$), giving $\binom{h_0}{k}\le(A+k+1)^k/k!\le(2A)^k/2^k=A^k=q^k 2^{k^2}\le 3q^k 2^{k^2}$.
\item For $k=1$, $h_0=q+2\le 3q\le 3q\cdot 2^1$; for $k=2$ ($A\ge 4$), $\binom{h_0}{2}\le\frac{(A+3)(A+2)}{2}\le\frac{21}{16}A^2\le 3q^2 2^4$; for $k=3$ ($A\ge 8$), $\binom{h_0}{3}\le\frac{(A+4)(A+3)(A+2)}{6}\le\frac{55}{128}A^3<3q^3 2^9$.
\end{itemize}
Since $q\le n$, \eqref{eq:count_bound} holds for all $k\ge 1$. Finally, for any $w=(\alpha,\theta)\in P_k$, some permutation $\pi\in S_k$ places $\alpha^\pi\in\Delta_k^{\le}$; because $\X^k$ is permutation-invariant, $G_{X^\pi}(\alpha^\pi,\theta;\Gamma)=G_X(\alpha,\theta;\Gamma)$ for all $X\in\X^k$, so $H(\alpha^\pi,\theta)=H(\alpha,\theta)$. Partitioning $\Delta_k$ into $k!$ symmetric simplices reduces the continuous domain volume to $1/k!$. Moreover, because both $\sH_k$ and $P_k$ are invariant under coordinate permutations of $\alpha$, the vertex set $W_k$ is itself permutation-invariant; hence every $w=(\alpha,\theta)\in W_k$ maps under some $\pi\in S_k$ to $(\alpha^\pi,\theta)\in W_k\cap(\Delta_k^{\le}\times[0,d_{\max}])$ with identical objective value, so only arrangement vertices in $\Delta_k^{\le}\times[0,d_{\max}]$ are needed.
\end{proof}

For $k\ge 2$, Proposition~\ref{prop:count} improves the sequential bound $O(4^{k^2}n^{2k-1})$ of \citet{chassein2019faster} and \citet[Theorem~2.4]{chassein2021complexity} in both the polynomial degree ($2k-1\to k$) and the exponential factor ($4^{k^2}\to 2^{k^2}$), because sequential discretization forms a slice-by-height product grid containing many non-vertex points whereas $W_k$ retains only true arrangement vertices (see Figure~\ref{fig:joint_candidates} for $k=2$). It also extends the distinct-deviation reduction of \citet{bertsimas2003robust} from $k=1$ to general $k$. We next show that for fixed $k$, the polynomial degree $k$ in $q$ cannot be improved by any domain-independent candidate set: each $k$-subset of distinct positive deviations defines a $k$-item hedging instance whose dual optimum is unique up to weight permutation and locks $(\alpha,\theta)$ to a harmonic-balance point that recovers those $k$ deviations.

\begin{proposition}[Lower bound for universal candidate sets]\label{prop:lower_bound_universal}
Fix an integer $k\ge 1$, a dimension $n\ge k$, and a deviation vector $d\in\R_+^n$ whose value set $D=\{d_i:i\in[n]\}$ contains $q'=|D\setminus\{0\}|\ge k$ distinct positive deviations. Suppose $W\subseteq\Delta_k\times\R_+$ is a domain-independent (\emph{universal}) candidate set such that, for a fixed budget $\Gamma\in(0,1)$ and nominal cost $c=\mathbf{0}$, $V_k(\Gamma)=\min_{w=(\alpha,\theta)\in W}\{H_w+\Gamma\theta\}$ holds for every nonempty binary feasible set $\X\subseteq\{0,1\}^n$. Then $|W|\ge\binom{q'}{k}$, even under permutation symmetry of $\alpha$. In particular, for every fixed $k\ge 1$, the optimal polynomial order in $q$ of any domain-independent complete candidate set is $\Theta_k(q^k)$, attained by $W_k$ (and its symmetry-reduced restriction on $\Delta_k^{\le}\times[0,d_{\max}]$).
\end{proposition}

\begin{proof}
Pick an index subset $I\subseteq[n]$ of size $q'$ carrying the $q'$ distinct positive deviations in $D\setminus\{0\}$. For each $k$-subset $S=\{i_1,\ldots,i_k\}\subseteq I$, define $\X_S=\{e_i:i\in S\}\subseteq\{0,1\}^n$, where $e_i$ is the $i$th standard basis vector, and set $\theta_S=(\sum_{i\in S}1/d_i)^{-1}>0$.

Fix $S=\{i_1,\ldots,i_k\}\subseteq I$. For any tuple $X=(x^1,\ldots,x^k)\in\X_S^k$ and any $w=(\alpha,\theta)\in\Delta_k\times\R_+$, define the aggregated weights $\beta_i=\sum_{j:x^j=e_i}\alpha_j$ for $i\in S$, so $\beta\in\Delta_S$. Because $c=\mathbf{0}$ and coordinates outside $S$ never appear in $X$, \eqref{eq:GX_def} reduces to $G_X(\alpha,\theta;\Gamma)=\Gamma\theta+\sum_{i\in S}\pos{d_i\beta_i-\theta}$. Set $M(\beta)=\max_{i\in S}(d_i\beta_i)$. If $\theta>M(\beta)$, then $G_X(\alpha,\theta;\Gamma)=\Gamma\theta>\Gamma M(\beta)$ since $\Gamma>0$; if $\theta<M(\beta)$, keeping a single index $i^\star\in S$ with $d_{i^\star}\beta_{i^\star}=M(\beta)$ gives $G_X(\alpha,\theta;\Gamma)\ge \Gamma\theta+(M(\beta)-\theta)=\Gamma M(\beta)+(1-\Gamma)(M(\beta)-\theta)>\Gamma M(\beta)$ since $\Gamma<1$. Hence $G_X(\alpha,\theta;\Gamma)\ge\Gamma M(\beta)$, with equality if and only if $\theta=M(\beta)$. Moreover, $1=\sum_{i\in S}\beta_i=\sum_{i\in S}(d_i\beta_i)/d_i\le M(\beta)\sum_{i\in S}1/d_i=M(\beta)/\theta_S$, so $M(\beta)\ge\theta_S$, with equality if and only if $\beta_i=\theta_S/d_i>0$ for all $i\in S$. Consequently, $G_X(\alpha,\theta;\Gamma)\ge\Gamma\theta_S$ for all $(X,w)\in\X_S^k\times(\Delta_k\times\R_+)$; choosing $X=(e_{i_1},\ldots,e_{i_k})$, $\alpha_j=\theta_S/d_{i_j}$, and $\theta=\theta_S$ attains $\Gamma\theta_S$, so $V_k(\Gamma)=\Gamma\theta_S$.

Now let $w^\star=(\alpha^\star,\theta^\star)\in W$ achieve $H_{w^\star}+\Gamma\theta^\star=V_k(\Gamma)$ for $\X_S$, and let $X^\star\in\X_S^k$ attain $H_{w^\star}=G_{X^\star}(w^\star;\Gamma)-\Gamma\theta^\star$. Equality $G_{X^\star}(w^\star;\Gamma)=\Gamma\theta_S$ forces $\theta^\star=\theta_S$ and $\beta_i^\star=\theta_S/d_i>0$ for all $i\in S$. Because every $i\in S$ satisfies $\sum_{j:(x^\star)^j=e_i}\alpha_j^\star=\beta_i^\star>0$ while $X^\star$ has only $k=|S|$ entries, each $e_i$ ($i\in S$) appears exactly once in $X^\star$. Thus $\alpha^\star$ is a coordinate permutation of $(\theta_S/d_i)_{i\in S}$, yielding $\alpha_j^\star>0$ for all $j\in[k]$ and $\{\theta^\star/\alpha_j^\star:j\in[k]\}=\{d_i:i\in S\}$. The left-hand side is invariant under coordinate permutations of $\alpha^\star$ with $\theta^\star$ fixed, whereas the right-hand side uniquely identifies $S$ because $\{d_i:i\in I\}$ are pairwise distinct. Distinct $k$-subsets $S\subseteq I$ therefore require candidates $w=(\alpha,\theta)$ in pairwise disjoint $S_k$-orbits $\{(\alpha^\pi,\theta):\pi\in S_k\}$, implying $|W|\ge\binom{q'}{k}$. Since $q'\ge q-1$, combining $\binom{q'}{k}=\Omega_k(q^k)$ as $q\to\infty$ with Theorem~\ref{thm:joint_decomp} and Proposition~\ref{prop:count} yields the $\Theta_k(q^k)$ order for every fixed $k\ge 1$.
\end{proof}

For $k\ge 2$, the same argument holds at the integer budget $\Gamma=1$, because once $M(\beta)=\theta_S$ and $\theta<\theta_S$ the $k-1\ge 1$ remaining positive-part terms add $(k-1)(\theta_S-\theta)>0$. Moreover, fixing $\X=\{e_i:i\in I\}$ and setting $c_i=0$ for $i\in S$ and $c_i>d_{\max}$ for $i\in I\setminus S$ excludes $I\setminus S$ from every positive-weight slot in $H_w$, giving the same $\binom{q'}{k}$ lower bound for any cost-independent candidate set even on single-item selection. Proposition~\ref{prop:lower_bound_universal} bounds the size of universal parameter candidate sets rather than the number of coordination subproblems solved on a specific instance after dominance screening (Sections~\ref{sec:fixed_budget}--\ref{sec:curve}) or the runtime of domain-specific algorithms such as \citet{brauner2024single}.

\subsection{Explicit Two-Solution Construction and Sequential Comparison}\label{sec:joint_k2}

For $k=2$, set $\alpha=\alpha_1$ and $\alpha_2=1-\alpha$. Symmetry between the two solutions halves the parameter domain to
\begin{equation}\label{eq:P2_hat}
\widehat P_2=\left[0,\frac{1}{2}\right]\times[0,d_{\max}].
\end{equation}
Let $\widehat W_2$ be the arrangement vertices on $\widehat P_2$, and set $D_0=D\cup\{0\}$ ($q_0=|D_0|\le q+1$). The hyperplanes in \eqref{eq:hyperplane_family} reduce to horizontal lines $\theta=0,\ \theta=d$ and sloped lines $\theta=d\alpha,\ \theta=d(1-\alpha)$ ($d\in D$). Collecting intersections with the vertical boundaries $\alpha\in\{0,1/2\}$ in $W_{\mathrm{bd}}$ and pairwise line intersections in $W_{\mathrm{int}}$ gives
\begin{align}
W_{\mathrm{bd}}&=\left\{(0,u),\left(\frac{1}{2},u\right),\left(\frac{1}{2},\frac{u}{2}\right):u\in D_0\right\},
\label{eq:k2_boundary}\\
W_{\mathrm{int}}&=\left\{\left(\frac{u}{v},u\right),\left(1-\frac{u}{v},u\right):u,v\in D_0,\ v>0\right\} \nonumber\\
  &\quad\cup\left\{\left(\frac{v}{u+v},\frac{uv}{u+v}\right):u,v\in D_0,\ u+v>0\right\}.
\label{eq:k2_interior}
\end{align}

\begin{proposition}[Explicit candidates and tight bound for two solutions]\label{prop:k2_explicit}
Let $q'=|D\setminus\{0\}|\le q$ be the number of distinct positive deviations. On the symmetry-reduced half-domain,
\begin{equation}\label{eq:W2_explicit}
\widehat W_2=(W_{\mathrm{bd}}\cup W_{\mathrm{int}})\cap\widehat P_2,
\qquad
|\widehat W_2|\le (q')^2+2q'+2\le q^2+2q+2.
\end{equation}
The bound $q^2+2q+2$ is attained for every $q\ge 1$. Generating and deduplicating $\widehat W_2$ takes $O(n\log n+q^2\log q)$ arithmetic and comparison operations.
\end{proposition}

\begin{proof}
Let $D_+:=D\setminus\{0\}$ ($q'=|D_+|\le q$). If $d_{\max}=0$, then $q'=0$, $\widehat P_2=[0,1/2]\times\{0\}$, and \eqref{eq:k2_boundary}--\eqref{eq:k2_interior} give $\widehat W_2=W_{\mathrm{bd}}=\{(0,0),(1/2,0)\}$ of size $2=(q')^2+2q'+2$.

Suppose $d_{\max}>0$. Cell vertices in $\widehat P_2$ are exactly the pairwise intersections in $\widehat P_2$ of lines from $\mathcal{L}=\{\theta=u,\ \theta=u\alpha,\ \theta=u(1-\alpha):u\in D_0\}$ and $\mathcal{L}_{\mathrm{bd}}=\{\alpha=0,\ \alpha=1/2\}$ (note that the lines corresponding to $\theta\in\{0,d_{\max}\}$ already belong to $\mathcal{L}$):
\begin{enumerate}
\item \textbf{Vertical boundaries:} $\alpha=0$ meets $\mathcal{L}$ at $(0,u)$ or $(0,0)$, and $\alpha=1/2$ meets $\mathcal{L}$ at $(1/2,u)$ or $(1/2,u/2)$, all of which lie in $W_{\mathrm{bd}}$.
\item \textbf{Horizontal--sloped:} $\theta=u$ meets $\theta=v\alpha$ and $\theta=v(1-\alpha)$ ($v>0$) at $(u/v,u)$ and $(1-u/v,u)$ in $W_{\mathrm{int}}$.
\item \textbf{Opposite slopes:} $\theta=u\alpha$ and $\theta=v(1-\alpha)$ ($u+v>0$) meet at $(v/(u+v),\,uv/(u+v))\in W_{\mathrm{int}}$.
\item \textbf{Remaining pairs:} parallel horizontals or verticals never meet; distinct $\theta=u\alpha,\theta=v\alpha$ meet at $(0,0)\in W_{\mathrm{bd}}$; distinct $\theta=u(1-\alpha),\theta=v(1-\alpha)$ meet at $(1,0)\notin\widehat P_2$.
\end{enumerate}
Conversely, every point in $(W_{\mathrm{bd}}\cup W_{\mathrm{int}})\cap\widehat P_2$ is the unique intersection in $\widehat P_2$ of two nonparallel lines from $\mathcal{L}\cup\mathcal{L}_{\mathrm{bd}}$ and hence a vertex of the induced planar arrangement on $\widehat P_2$, proving $\widehat W_2=(W_{\mathrm{bd}}\cup W_{\mathrm{int}})\cap\widehat P_2$.

Partition $\widehat W_2$ into $W_{\mathrm{bd}}$ and strictly interior points $W_{\mathrm{int}}^{\circ}:=\widehat W_2\cap((0,1/2)\times[0,d_{\max}])$. For $W_{\mathrm{bd}}$, $u=0$ yields $(0,0),(1/2,0)$ and each $u\in D_+$ yields at most three points $(0,u),(1/2,u),(1/2,u/2)$, so $|W_{\mathrm{bd}}|\le 3q'+2$. For $W_{\mathrm{int}}^{\circ}$, any point with $u=0$, $v=0$, or $u=v$ lies on $\alpha\in\{0,1/2\}$, so consider unordered positive pairs $\{u,v\}\subseteq D_+$ ($0<u<v$):
\begin{enumerate}
\item Swapping $u$ and $v$ in $(u/v,u)$ or $(1-u/v,u)$ places $\alpha$ outside $[0,1/2]$ (since $v/u>1$ and $1-v/u<0$). With $u<v$, $(u/v,u)$ has $\alpha\in(0,1/2)$ iff $2u<v$, while $(1-u/v,u)$ has $\alpha\in(0,1/2)$ iff $u<v<2u$ ($v=2u$ lies on $\alpha=1/2$). Since $2u<v$ and $v<2u$ are mutually exclusive, these two formulas yield at most one point per pair, i.e., $\le\binom{q'}{2}$.
\item Between the two opposite-slope intersections $(u/(u+v),\,uv/(u+v))$ and $(v/(u+v),\,uv/(u+v))$, only the former satisfies $\alpha\in(0,1/2)$ since $0<u<v$ (the latter has $\alpha>1/2$), giving at most one point per pair, i.e., $\le\binom{q'}{2}$.
\end{enumerate}
Summing yields $|\widehat W_2|\le (3q'+2)+2\binom{q'}{2}=(q')^2+2q'+2\le q^2+2q+2$.

\emph{Tightness.} For $D=\{q+1,\ldots,2q\}$, $D$ and $\{u/2:u\in D\}$ are disjoint, giving $3q+2$ boundary points. Every pair $u<v$ in $D$ satisfies $u<v<2u$, producing two interior points $P_{uv}=(1-u/v,u)$ (height $>q$) and $Q_{uv}=(u/(u+v),uv/(u+v))$ (height $<v/2\le q$ since $u<v$). Within each family, $(\alpha,\theta)$ uniquely recovers $(u,v)$ as $(\theta,\theta/(1-\alpha))$ for $P_{uv}$ and $(\theta/(1-\alpha),\theta/\alpha)$ for $Q_{uv}$, so $|\widehat W_2|=3q+2+2\binom{q}{2}=q^2+2q+2$. Forming $D_0$ takes $O(n\log n)$ time, and sorting and deduplicating $O(q^2)$ candidates (stored as reduced fractions for integer deviations) takes $O(q^2\log q)$ operations.
\end{proof}

Note that intersecting the full-domain vertex set $W_2$ directly with $\widehat P_2$ omits symmetry-boundary vertices $(1/2,u)$ whenever $2u\notin D$, lowering the count to at most $(q')^2+q'+1$, whereas retaining $W_{\mathrm{bd}}$ yields the complete arrangement vertex set $\widehat W_2$ on $\widehat P_2$. Compared with the $\binom{q'}{2}=\frac{1}{2}q'(q'-1)$ universal lower bound of Proposition~\ref{prop:lower_bound_universal}, attained on $\widehat P_2$ precisely at the opposite-slope intersections $(u/(u+v),\,uv/(u+v))\in W_{\mathrm{int}}$ for $0<u<v$ in $D$, the upper bound $(q')^2+2q'+2$ is within an asymptotic factor of two.

We restrict the sequential construction of \citet{chassein2021complexity} to $\widehat P_2$ and remove duplicate deviations. The construction first projects intersections onto the $\alpha$-axis to form $A_{\mathrm{seq}}$ and then enumerates all heights $\Theta(\alpha)$ along each slice:
\begin{align}
A_{\mathrm{seq}}&=\bigl[0,\tfrac{1}{2}\bigr]\cap\Bigl(\bigl\{0,\tfrac{1}{2}\bigr\}
  \cup\bigl\{\tfrac{u}{v},1-\tfrac{u}{v}:u,v\in D_0,\ v>0\bigr\} \nonumber\\
  &\hspace{5.8em}\cup\bigl\{\tfrac{v}{u+v}:u,v\in D_0,\ u+v>0\bigr\}\Bigr),
\label{eq:cg21_alpha}\\
\Theta(\alpha)&=\bigcup_{u\in D_0}\{u,\alpha u,(1-\alpha)u\},\qquad
C_{\mathrm{seq}}=\left\{(\alpha,\theta):\alpha\in A_{\mathrm{seq}},\ \theta\in\Theta(\alpha)\right\}.
\label{eq:cg21_cand}
\end{align}

\begin{proposition}[Strict inclusion of candidate sets]\label{prop:inclusion}
For every instance, $\widehat W_2\subseteq C_{\mathrm{seq}}$, with strict inclusion if and only if $q'\ge 2$. Moreover, $|\widehat W_2|=O(q^2)$ whereas $|C_{\mathrm{seq}}|=O(q^3)$.
\end{proposition}

\begin{proof}
Every $(\alpha,\theta)\in\widehat W_2$ has $\alpha\in A_{\mathrm{seq}}$ and $\theta\in\Theta(\alpha)$ directly from \eqref{eq:k2_boundary}--\eqref{eq:cg21_cand} (noting $uv/(u+v)=\alpha u$), so $\widehat W_2\subseteq C_{\mathrm{seq}}$. Proposition~\ref{prop:k2_explicit} gives $|\widehat W_2|=O(q^2)$, while $|A_{\mathrm{seq}}|\le 2+3q_0^2=O(q^2)$ and $|\Theta(\alpha)|\le 3q_0=O(q)$ give $|C_{\mathrm{seq}}|=O(q^3)$. If $q'\ge 2$, choose $0<u<v$ in $D$ and $\bar\alpha=u/(u+v)\in A_{\mathrm{seq}}\cap(0,1/2)$; then $(\bar\alpha,0)\in C_{\mathrm{seq}}$ lies only on the single arrangement line $\theta=0$ and hence is not in $\widehat W_2$. Conversely, if $q'\le 1$, then $A_{\mathrm{seq}}=\{0,1/2\}$ and $C_{\mathrm{seq}}=W_{\mathrm{bd}}=\widehat W_2$.
\end{proof}

\begin{figure}[htbp]
\singlespacing
  \centering
  \includegraphics[width=0.84\textwidth]{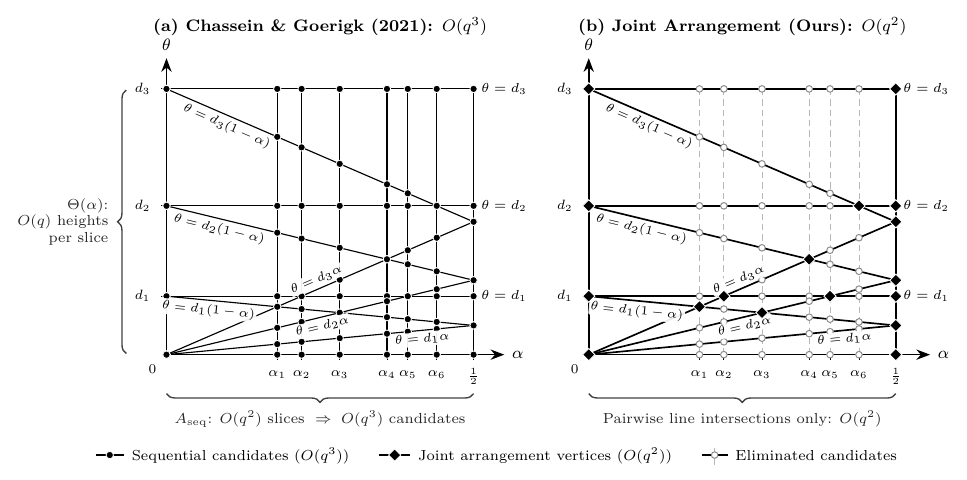}
  \caption{Sequential construction versus joint hyperplane arrangement on $\widehat{P}_2=[0,\tfrac{1}{2}]\times[0,d_{\max}]$ for a $q=3$ instance ($d_1<d_2<d_3$). (a) Sequential slices $A_{\mathrm{seq}}$ of \protect\citet{chassein2021complexity} yield $|C_{\mathrm{seq}}|=65$ candidates. (b) Retaining only arrangement vertices keeps $|\widehat{W}_2|=17=q^2+2q+2$ filled diamonds and discards 48 non-vertex points (open circles).}
  \label{fig:joint_candidates}
\end{figure}

Figure~\ref{fig:joint_candidates} illustrates this gap for $q=3$, where $|\widehat W_2|=17$ versus $|C_{\mathrm{seq}}|=65$.

\section{Exact Algorithms for a Fixed Budget}\label{sec:fixed_budget}

\subsection{Two-Tier Dominance Screening and the Fixed-Budget Algorithm}\label{sec:fixed_screening}

Fix a complete candidate set $W$ and a budget $\Gamma_0\ge 0$. Each candidate $w=(\alpha_w,\theta_w)\in W$ defines the affine function $f_w(\Gamma)=H_w+\Gamma\theta_w$. Rather than invoking the coordination solver (or \emph{oracle}) for every $w\in W$, we maintain an incumbent tuple $\overline X\in\X^k$ with upper bound $U$ and discard any candidate whose nominal or structural lower bound already reaches $U$. Both tests hold for every $k\ge 1$.

Whenever the oracle returns $(H_w,X_w)$ for $w\in W$, \eqref{eq:adv_dual} and Theorem~\ref{thm:joint_decomp} yield
\begin{equation}\label{eq:upper_witness}
V_k(\Gamma)\le R_{X_w}(\Gamma)\le H_w+\Gamma\theta_w=f_w(\Gamma),\qquad \forall\,\Gamma\ge 0.
\end{equation}
If $f_w(\Gamma_0)<U$, we update $U\leftarrow f_w(\Gamma_0)$ and $\overline X\leftarrow X_w$. For initialization, we solve the nominal problem once to obtain $x^0\in\arg\min_{x\in\X} c^\top x$ with $\nu=c^\top x^0$, set $\overline X=(x^0,\ldots,x^0)$, and compute $U=R_{\overline X}(\Gamma_0)$ by sorting the deviations of items selected by $x^0$ in descending order.

Because $\alpha\in\Delta_k$ and the positive-part terms in \eqref{eq:coord_def} are nonnegative, $\sum_{j=1}^k\alpha_j c^\top x^j\ge\nu$ gives the first-tier \emph{nominal lower bound}:
\begin{equation}\label{eq:nom_lb}
\nu\le H_w.
\end{equation}
The test $\nu+\Gamma_0\theta_w\ge U$ takes $O(1)$ time and eliminates candidates with large slopes $\theta_w$ when $\Gamma_0>0$.

For small $\theta_w$, excess-cost terms can lift $H_w$ well above $\nu$. Define the separate effective cost for each solution $j\in[k]$ and item $i\in[n]$ by
\begin{equation}\label{eq:gen_eff_cost}
a_i^{(j)}=\alpha_j c_i+\pos{\alpha_j d_i-\theta}.
\end{equation}
By superadditivity of $u\mapsto\pos{u-\theta}$ on $\R_+$ ($\theta\ge 0$; Proposition~\ref{prop:lower_bounds}), any $x_i^1,\ldots,x_i^k\in\{0,1\}$ satisfy
\begin{equation}\label{eq:superadd_k}
\sum_{j=1}^k \pos{\alpha_j d_i-\theta}x_i^j
\le \pos{d_i\sum_{j=1}^k \alpha_j x_i^j-\theta}.
\end{equation}
Decoupling the $k$ solutions via \eqref{eq:superadd_k} yields the \emph{separable lower bound} for all $k\ge 1$:
\begin{equation}\label{eq:sep_lb}
L_w^{\mathrm{sep}}=\sum_{j=1}^k \min_{x^j\in\X}\bigl(a^{(j)}\bigr)^\top x^j\le H_w.
\end{equation}
For NP-hard $\X$, relaxing $\X$ in \eqref{eq:sep_lb} to a tractable polyhedron $\X^{\mathrm{LP}}$ yields a fast LP bound; let $L_w^{\mathrm{str}}\le H_w$ denote the chosen second-tier \emph{structural lower bound}.

For arbitrary $k\ge 1$ and any polyhedrally representable binary feasible set $\X$, the coordination subproblem \eqref{eq:coord_def} at $w=(\alpha,\theta)$ admits the compact mixed-integer linear reformulation
\begin{equation}\label{eq:gen_k_milp}
\begin{aligned}
H_w=\min_{X,\lambda}\quad & \sum_{j=1}^k \alpha_j c^\top x^j + \sum_{i=1}^n \lambda_i\\
\text{s.t.}\quad & x^j\in\X\ (j\in[k]),\qquad \lambda_i\ge d_i\sum_{j=1}^k \alpha_j x_i^j-\theta,\quad \lambda_i\ge 0\ (i\in[n]),
\end{aligned}
\end{equation}
which uses $k$ copies of the binary variables of $\X$ and $n$ continuous auxiliary variables $\lambda_i$, with an optional objective cutoff $U-\Gamma_0\theta$. Section~\ref{sec:fixed_oracles} specializes \eqref{eq:coord_def} for $k=2$ to obtain faster problem-specific coordination oracles. Algorithm~\ref{alg:joint_point} (\alg{JOINT}) summarizes the exact fixed-budget procedure.

\begin{algorithm}[htbp]
\caption{Fixed-Budget Joint Candidate Enumeration and Screening (\alg{JOINT})}
\label{alg:joint_point}
\KwIn{Instance data $(\X, c, d)$, number of alternatives $k \ge 1$, budget $\Gamma_0 \ge 0$, complete candidate set $W$, coordination oracle.}
\KwOut{Optimal objective value $U$ and an optimal solution tuple $\overline{X} \in \X^k$.}
Compute nominal optimum $x^0 \in \arg\min_{x \in \X} c^\top x$ and $\nu \leftarrow c^\top x^0$\;
Initialize incumbent $\overline{X} \leftarrow (x^0, \ldots, x^0)$ and $U \leftarrow R_{\overline{X}}(\Gamma_0)$\;
\ForEach{$w = (\alpha_w, \theta_w) \in W$}{
    \If(\tcp*[f]{Tier-1 nominal screening}){$\nu + \Gamma_0 \theta_w < U$}{
        Compute structural lower bound $L_w^{\mathrm{str}}$\;
        \If(\tcp*[f]{Tier-2 structural screening}){$L_w^{\mathrm{str}} + \Gamma_0 \theta_w < U$}{
            Invoke coordination oracle for $w$ (with optional cutoff $U - \Gamma_0 \theta_w$) to obtain $(H_w, X_w)$\;
            \If{not cut off and $H_w + \Gamma_0 \theta_w < U$}{
                $U \leftarrow H_w + \Gamma_0 \theta_w$,\quad $\overline{X} \leftarrow X_w$\;
            }
        }
    }
}
\Return $(U, \overline{X})$\;
\end{algorithm}

\begin{theorem}[Correctness of the fixed-budget algorithm]\label{thm:alg1_correct}
For any positive integer $k$, suppose $W$ is complete as in Theorem~\ref{thm:joint_decomp} and $L_w^{\mathrm{str}}\le H_w$ for all $w\in W$. Upon termination, Algorithm~\ref{alg:joint_point} returns $U=V_k(\Gamma_0)$ and an optimal tuple $\overline X\in\X^k$.
\end{theorem}

\begin{proof}
Throughout execution, the incumbent $\overline X\in\X^k$ maintains $R_{\overline X}(\Gamma_0)\le U$: this holds at initialization with $U=R_{\overline X}(\Gamma_0)$ and is preserved whenever $U$ is updated to $f_w(\Gamma_0)=H_w+\Gamma_0\theta_w\ge R_{X_w}(\Gamma_0)$ by \eqref{eq:upper_witness}. Let $w^\star\in\arg\min_{w\in W}f_w(\Gamma_0)$, so $f_{w^\star}(\Gamma_0)=V_k(\Gamma_0)$ by Theorem~\ref{thm:joint_decomp}. When $w^\star$ is processed, if it is pruned at tier 1, at tier 2, or by the oracle cutoff, then \eqref{eq:nom_lb} or $L_{w^\star}^{\mathrm{str}}\le H_{w^\star}$ implies $U\le f_{w^\star}(\Gamma_0)=V_k(\Gamma_0)$ at that step; if $w^\star$ is evaluated, the update step likewise enforces $U\le f_{w^\star}(\Gamma_0)=V_k(\Gamma_0)$. Since $U$ is nonincreasing throughout Algorithm~\ref{alg:joint_point}, the final bound satisfies $U\le V_k(\Gamma_0)$. Combining $V_k(\Gamma_0)\le R_{\overline X}(\Gamma_0)\le U\le V_k(\Gamma_0)$ proves $U=R_{\overline X}(\Gamma_0)=V_k(\Gamma_0)$.
\end{proof}

When $\Gamma_0\ge 0$ is fixed, $W_k$ can also be filtered prior to enumeration, extending the static cutoff of \citet{alvarez2013note} to general $k\ge 1$.

\begin{proposition}[Static $\theta$ cutoff for a fixed budget]\label{prop:static_theta_cap}
Sort the deviations as $d_{(1)}\ge\cdots\ge d_{(n)}$ with $d_{(n+1)}=0$. For any $\Gamma_0\ge 0$, set $t=\min\{n+1,\,\lfloor\Gamma_0\rfloor+1\}$. Then, for every $k\ge 1$,
\begin{equation}\label{eq:static_theta_cap}
V_k(\Gamma_0)=\min_{w=(\alpha,\theta)\in W_k:\,\theta\le d_{(t)}}\left\{H_w+\Gamma_0\theta\right\}.
\end{equation}
\end{proposition}

\begin{proof}
Fix $X\in\X^k$ and $\alpha\in\Delta_k$. For $\theta\ge d_{(t)}$, let $I_+(\theta):=\{i\in[n]:d_i\alpha^\top s_i(X)>\theta\}$. Since $\alpha^\top s_i(X)\le 1$, any $i\in I_+(\theta)$ has $d_i>\theta\ge d_{(t)}$, which can hold only for the first $t-1$ ordered coordinates; hence $|I_+(\theta)|\le t-1\le\lfloor\Gamma_0\rfloor\le\Gamma_0$. The convex piecewise-linear function $\theta\mapsto G_X(\alpha,\theta;\Gamma_0)$ therefore has nonnegative right derivative $\Gamma_0-|I_+(\theta)|\ge 0$ on $[d_{(t)},d_{\max}]$, so $G_X(\alpha,d_{(t)};\Gamma_0)\le G_X(\alpha,\theta;\Gamma_0)$ for all $\theta\in[d_{(t)},d_{\max}]$. Minimizing over $X$ and $\alpha$ restricts the domain to $P_k^{(t)}:=\Delta_k\times[0,d_{(t)}]$ without loss.

If $d_{(t)}=0$, then $P_k^{(t)}=\Delta_k\times\{0\}$ has cell vertices $\{w\in W_k:\theta_w=0\}$. If $d_{(t)}>0$, then $\Pi_t:=\{\theta=d_{(t)}\}\in\sH_k$ (from $s=\mathbf{1}$), so every nonempty cell $C_\sigma$ lies either in $\{\theta\le d_{(t)}\}$ (leaving $C_\sigma\cap P_k^{(t)}=C_\sigma$) or in $\{\theta\ge d_{(t)}\}$ (making $C_\sigma\cap P_k^{(t)}=C_\sigma\cap\Pi_t$ a face whose vertices already belong to $\vertset(C_\sigma)$). Thus $\bigcup_{\sigma:C_\sigma\cap P_k^{(t)}\ne\varnothing}\vertset(C_\sigma\cap P_k^{(t)})=\{w\in W_k:\theta_w\le d_{(t)}\}$, and the extreme-point argument of Theorem~\ref{thm:joint_decomp} yields \eqref{eq:static_theta_cap}.
\end{proof}

In implementation, because coordination subproblems are independent, Algorithm~\ref{alg:joint_point} executes asynchronously across worker processes sharing only the scalar upper bound $U$. Static filtering by \eqref{eq:static_theta_cap} is applied directly when enumerating general-$k$ arrangement vertices (Section~\ref{sec:comp_k3}), whereas for $k=2$ we generate the closed-form set $\widehat W_2$ directly and let the $O(1)$ Tier-1 test discard large-$\theta$ candidates online. To tighten $U$ early for $k=2$, we traverse $\widehat W_2$ along $\alpha=1/2$ (increasing $\theta$), then $\alpha=0$ (increasing $\theta$), and finally $0<\alpha<1/2$ (decreasing $\alpha$, then increasing $\theta$). Candidate generation, deduplication, and the envelope intersections of Section~\ref{sec:curve} use exact rational arithmetic to prevent near-parallel collisions at large $q$. When the nominal problem is solved by an MILP solver under an optimality tolerance, its certified dual bound replaces $\nu$ in screening, and both dominance tests apply a conservative tolerance $\varepsilon_{\mathrm{prune}}=\max\{10^{-12},\,10^{-10}\max\{1,|U|\}\}$.

\subsection{Two-Solution Coordination and Algorithms for Three Feasible Sets}\label{sec:fixed_oracles}

For $k=2$, let $\alpha=\alpha_1\in[0,1/2]$ and $\beta=1-\alpha$. Following \citet{chassein2021complexity}, define for each item $i\in[n]$:
\begin{equation}\label{eq:coord_coeffs}
\begin{aligned}
a_i&=\alpha c_i+\pos{\alpha d_i-\theta},\qquad b_i=\beta c_i+\pos{\beta d_i-\theta},\\
\pi_i&=\pos{d_i-\theta}-\pos{\alpha d_i-\theta}-\pos{\beta d_i-\theta}.
\end{aligned}
\end{equation}
Checking all $(x_i,y_i)\in\{0,1\}^2$ turns \eqref{eq:coord_def} into a combinatorial optimization problem with nonnegative diagonal interaction costs $\pi_i\ge 0$ \citep{lendl2019combinatorial}:
\begin{equation}\label{eq:coord_quad}
H_w=\min_{x,y\in\X}\left\{a^\top x+b^\top y+\sum_{i=1}^n \pi_i x_i y_i\right\},
\end{equation}
where $a_i$ and $b_i$ are the separate costs \eqref{eq:gen_eff_cost} and $\pi_i$ penalizes simultaneous selection of item $i$. We consider \eqref{eq:coord_quad} for two polynomially solvable problems and one NP-hard problem.

\subsubsection{Cardinality-Constrained Selection}
Given $p\in\{0,\ldots,n\}$, each feasible solution to cardinality-constrained selection (Selection) picks $p$ items:
\begin{equation}\label{eq:domain_sel}
\X_{\mathrm{sel}}=\left\{x\in\{0,1\}^n:\sum_{i=1}^n x_i=p\right\}.
\end{equation}
Here $k$ complete $p$-item plans are chosen in advance, complementing recoverable robust selection with post-realization swaps \citep{chassein2018recoverable}.

For the structural lower bound, taking $L_w^{\mathrm{str}}=L_w^{\mathrm{sep}}=\min_{x\in\X_{\mathrm{sel}}} a^\top x+\min_{y\in\X_{\mathrm{sel}}} b^\top y$ requires only summing the $p$ smallest entries of $a$ and of $b$, which takes $O(n)$ expected time ($O(n\log n)$ worst case). To solve \eqref{eq:coord_quad} exactly in $O(n\log n)$ time, we combine the two-dimensional Lagrangian dual of \citet{chassein2021complexity} with the minimum-cost $b$-factor perspective of \citet{lendl2019combinatorial}. An equivalent minimum-cost flow network certifies integrality and strong duality; evaluating the dual along a grid line via order statistics takes $O(n)$ time, and concavity reduces the outer search to $O(\log n)$ evaluations. Grouping items by their at most 12 minimal-reduced-cost state sets then lets a constant-size integer circulation recover an optimal pair $(x_w,y_w)$ in $O(n)$ time (Appendix~\ref{app:sel_oracle}). In the degenerate single-item case $p=1$, \eqref{eq:coord_quad} reduces to $\min\{\min_i(a_i+b_i+\pi_i),\,\min_{i\ne j}(a_i+b_j)\}$, which runs in $O(n)$ time and yields an $O(n\log n+q^2 n)$ total bound; our analysis and experiments focus on general cardinality $p$.

\subsubsection{Series-Parallel Shortest Path}
For series-parallel shortest path (SP), let $G=(V,E)$ be a directed two-terminal series-parallel (TTSP) graph with source $s$, sink $t$, and $m=|E|$ edges, built recursively by series and parallel compositions \citep{valdes1982recognition}:
\begin{equation}\label{eq:domain_sp}
\X_{\mathrm{sp}}=\left\{x\in\{0,1\}^m:x\text{ is the incidence vector of a directed }s\text{--}t\text{ path}\right\}.
\end{equation}
Such graphs arise in multistage routing and can contain exponentially many $s$--$t$ paths (e.g., $2^{m/2}$ in nested parallel structures), yet their decomposition tree has at most $2m-1$ nodes and supports linear-time dynamic programming \citep{takamizawa1982linear}.

Evaluating $L_w^{\mathrm{str}}=L_w^{\mathrm{sep}}$ takes two $O(m)$ single-path recursions on the decomposition tree under edge costs $a$ and $b$. Exact coordination also runs in $O(m)$ time following \citet{chassein2021complexity}: a single bottom-up pass tracks single-path optima under $a$ and $b$ together with the joint two-path optimum, summing child values at series nodes and comparing single-branch coordination with disjoint-branch routing at parallel nodes. Storing constant-size pointers per node allows recovering both paths in $O(m)$ time and space (Appendix~\ref{app:sp_oracle}).

\subsubsection{Minimum Knapsack}
For minimum knapsack (Min-KP), given integer weights $\omega\in\Z_{>0}^n$ and threshold $\Omega\in\Z_{>0}$ ($\Omega\le\sum_{i=1}^n\omega_i$),
\begin{equation}\label{eq:domain_kp}
\X_{\mathrm{kp}}=\left\{x\in\{0,1\}^n:\sum_{i=1}^n \omega_i x_i\ge \Omega\right\}.
\end{equation}
Minimum knapsack models capacity-constrained procurement under cost uncertainty \citep{chassein2019faster}. Unlike the two preceding problems, it is NP-hard.

Because even the decoupled 0--1 knapsack problems in \eqref{eq:sep_lb} are NP-hard, we relax $\X_{\mathrm{kp}}$ to $\X_{\mathrm{kp}}^{\mathrm{LP}}=\{x\in[0,1]^n:\sum_{i=1}^n\omega_i x_i\ge\Omega\}$ and take the maximum with the nominal optimum $\nu$:
\begin{equation}\label{eq:kp_lp_lb}
L_w^{\mathrm{sep\text{-}LP}}=\min_{x\in\X_{\mathrm{kp}}^{\mathrm{LP}}} a^\top x
+\min_{y\in\X_{\mathrm{kp}}^{\mathrm{LP}}} b^\top y,
\qquad
L_w^{\mathrm{str}}=\max\bigl\{\nu,\ L_w^{\mathrm{sep\text{-}LP}}\bigr\}.
\end{equation}
Fixing any items with nonpositive effective cost to $1$ and sorting the remaining ratios $a_i/\omega_i$ and $b_i/\omega_i$ solves both fractional subproblems greedily in $O(n\log n)$ time, while taking the maximum with $\nu$ tightens the bound at low budgets.

For exact coordination, linearizing $\pi_i x_i y_i$ ($\pi_i\ge 0$) in \eqref{eq:coord_quad} \citep{chassein2021complexity} via continuous variables $\zeta_i\ge 0$ gives a compact MILP with $2n$ binary variables, $n$ continuous variables, and $n+2$ constraints:
\begin{equation}\label{eq:kp_coord_milp}
\begin{aligned}
H_w=\min\bigl\{a^\top x+b^\top y+\pi^\top \zeta:\ &x,y\in\X_{\mathrm{kp}},\\
&\zeta_i\ge x_i+y_i-1,\ \zeta_i\ge 0,\ i\in[n]\bigr\}.
\end{aligned}
\end{equation}
Since the constraint matrix is independent of $w=(\alpha,\theta)$, one MILP model is reused across candidates by updating only $(a,b,\pi)$ and passing $U-\Gamma_0\theta_w$ as an objective cutoff.

\subsubsection{Validity of Bounds, Complexity, and Screening Trade-offs}

\begin{proposition}[Validity of the coordination lower bounds]\label{prop:lower_bounds}
For every $k\ge 1$, binary $\X\subseteq\{0,1\}^n$, and $w\in W$, $\nu\le L_w^{\mathrm{sep}}\le H_w$. At $k=2$, setting $L_w^{\mathrm{str}}=L_w^{\mathrm{sep}}$ for Selection and SP and $L_w^{\mathrm{str}}=\max\{\nu,L_w^{\mathrm{sep\text{-}LP}}\}$ for Min-KP yields $\nu\le L_w^{\mathrm{str}}\le H_w$.
\end{proposition}

\begin{proof}
For $u_1,\ldots,u_k\ge 0$ and $\theta\ge 0$, set $J_+=\{j\in[k]:u_j>\theta\}$. If $J_+=\varnothing$, then $\sum_j\pos{u_j-\theta}=0\le\pos{\sum_j u_j-\theta}$. If $|J_+|=t\ge 1$, then $(t-1)\theta\ge 0$ gives
\[
\sum_{j=1}^k \pos{u_j-\theta}=\sum_{j\in J_+}u_j-t\theta\le\sum_{j=1}^k u_j-\theta\le\pos{\sum_{j=1}^k u_j-\theta}.
\]
Setting $u_j=\alpha_j d_i x_i^j$ and noting $\pos{\alpha_j d_i x_i^j-\theta}=\pos{\alpha_j d_i-\theta}x_i^j$ for $x_i^j\in\{0,1\}$ proves \eqref{eq:superadd_k}. Summing over $i\in[n]$, adding $\sum_{j=1}^k\alpha_j c^\top x^j$, and minimizing over $X\in\X^k$ yields $L_w^{\mathrm{sep}}\le H_w$. Since $a_i^{(j)}\ge\alpha_j c_i$ and $x_i^j\ge 0$, we also have $\min_{x^j\in\X}(a^{(j)})^\top x^j\ge\alpha_j\nu$, and summing over $j$ gives $\nu\le L_w^{\mathrm{sep}}\le H_w$. For $k=2$, Selection and SP set $L_w^{\mathrm{str}}=L_w^{\mathrm{sep}}$, while for Min-KP, $\X_{\mathrm{kp}}\subseteq\X_{\mathrm{kp}}^{\mathrm{LP}}$ implies $L_w^{\mathrm{sep\text{-}LP}}\le L_w^{\mathrm{sep}}\le H_w$; combining this with $\nu\le H_w$ yields $\nu\le\max\{\nu,L_w^{\mathrm{sep\text{-}LP}}\}=L_w^{\mathrm{str}}\le H_w$.
\end{proof}

Compared with sequential decomposition, combining $|\widehat W_2|=O(q^2)$ (Proposition~\ref{prop:k2_explicit}) with the two polynomial oracles in Table~\ref{tab:oracles} lowers candidate-processing complexity by a factor of $q$.

\begin{corollary}[Total complexity for the two polynomially solvable cases]\label{cor:poly_complexity}
In the arithmetic and comparison model, with $\widehat W_2$ from \eqref{eq:k2_boundary}--\eqref{eq:k2_interior} and the bounds and oracles in Table~\ref{tab:oracles}, Algorithm~\ref{alg:joint_point} runs in worst-case time $O(q^2 n\log n)\le O(n^3\log n)$ for Selection and $O(m\log m+q^2 m)\le O(m^3)$ for SP.
\end{corollary}

\begin{proof}
By Proposition~\ref{prop:k2_explicit}, generating $\widehat W_2$ ($N=O(q^2)$) takes $O(n\log n+q^2\log q)$ time (with $m$ for $n$ in SP), and initialization takes $O(n\log n)$ for Selection and $O(m\log m)$ for SP. Each candidate undergoes at most one $O(1)$ nominal check, one structural bound, and one coordination solve. For Selection, both the worst-case structural bound and the coordination oracle take $O(n\log n)$ (Appendix~\ref{app:sel_oracle}); since $1\le q\le n$, total time is $O(q^2 n\log n)\le O(n^3\log n)$. For SP, both operations take $O(m)$ (Appendix~\ref{app:sp_oracle}); since $q\le m$ implies $q^2\log q=O(q^2 m)$, total time is $O(m\log m+q^2 m)\le O(m^3)$. Skipping structural bounds gives the same worst-case bounds.
\end{proof}

\begin{table}[htbp]
\singlespacing
\caption{Second-tier structural lower bounds, coordination algorithms, and total complexity of joint decomposition for the three feasible sets at $k=2$.}\label{tab:oracles}
\setlength{\tabcolsep}{2.5pt}
\footnotesize
\begin{tabular*}{\textwidth}{@{\extracolsep{\fill}}l l c l c c@{}}
\toprule
 & \multicolumn{2}{c}{Structural lower bound $L_w^{\mathrm{str}}$} & \multicolumn{2}{c}{Coordination solve} & Joint decomposition \\
\cmidrule(lr){2-3}\cmidrule(lr){4-5}
Feasible set & Form & Time & Method & Time & Total complexity \\
\midrule
Selection $\X_{\mathrm{sel}}$ & $L_w^{\mathrm{sep}}$ (order stat.) & $O(n)^\ast$ & 2D dual \& circ. & $O(n\log n)$ & $O(q^2 n\log n)$ \\
SP $\X_{\mathrm{sp}}$ & $L_w^{\mathrm{sep}}$ (tree rec.) & $O(m)$ & Joint tree DP & $O(m)$ & $O(m\log m + q^2 m)$ \\
Min-KP $\X_{\mathrm{kp}}$ & $\max\{\nu,L_w^{\mathrm{sep\text{-}LP}}\}$ & $O(n\log n)$ & MILP \eqref{eq:kp_coord_milp} & NP-hard & $\le O(q^2)$ MILPs \\
\bottomrule
\end{tabular*}
\par\vspace{3pt}
\begin{minipage}{\textwidth}\footnotesize\singlespacing
\emph{Notes:} $\ast$ denotes expected linear time ($O(n\log n)$ worst case); $q\le n,m$ yields worst-case totals $O(n^3\log n)$ for Selection and $O(m^3)$ for SP.
\end{minipage}
\end{table}

Second-tier screening reduces total runtime whenever evaluating $L_w^{\mathrm{str}}$ is markedly cheaper than the coordination solve it avoids, as when an $O(n\log n)$ fractional bound replaces an NP-hard MILP on Min-KP or $O(n)$ expected-time order statistics replace the $O(n\log n)$ dual search and circulation on Selection. On SP, by contrast, $L_w^{\mathrm{sep}}$ requires two $O(m)$ tree traversals whereas joint coordination requires only one. We retain the uniform two-tier configuration across all three domains in our main benchmarks and quantify this overhead in the ablation study of Section~\ref{sec:comp_sens}.
\section{Full Budget-Response Curve and Exact Algorithm}\label{sec:curve}

\subsection{Piecewise-Affine Lower Envelope and Solution Recovery}\label{sec:curve_structure}

Because both $W$ and $H_w$ in Theorem~\ref{thm:joint_decomp} are independent of $\Gamma$, every candidate evaluation supplies an entire affine function of the budget:
\begin{equation}\label{eq:curve_env}
V_k(\Gamma)=\min_{w\in W} f_w(\Gamma)=\min_{w\in W}\left\{H_w+\Gamma\theta_w\right\},\qquad \Gamma\ge 0.
\end{equation}
Thus $V_k(\Gamma)$ is the lower envelope of $N=|W|$ nondecreasing lines. General linear parametric optimization methods repeatedly call a fixed-parameter solver to find breakpoints \citep{eisner1976mathematical,nemesch2025survey}. In our formulation, the supporting lines come directly from budget-independent candidates. Interval lower bounds allow us to discard redundant candidates before coordination.

\begin{proposition}[Structure of the full budget-response curve]\label{prop:curve_struct}
Let $N=|W|$ and $r=|\{i\in[n]:d_i>0\}|$. For any $k\ge 1$, $V_k:[0,\infty)\to\R$ is continuous, nondecreasing, concave, and piecewise affine, and satisfies:
\begin{enumerate}
\item Each positive-length affine segment has slope $\theta_w$ for some active candidate, and slopes are nonincreasing in $\Gamma$, reflecting diminishing marginal protection cost.
\item Merging adjacent collinear segments leaves at most $N$ segments and $N-1$ interior breakpoints on any finite interval.
\item Define the saturation budget $\Gamma_{\mathrm{sat}}:=\inf\{\Gamma\ge 0:V_k(\Gamma)=\min_{x\in\X}(c+d)^\top x\}$. The endpoint and saturation values satisfy
\begin{equation}\label{eq:curve_endpoints}
V_k(0)=\min_{x\in\X} c^\top x,\qquad
V_k(\Gamma)=\min_{x\in\X}(c+d)^\top x\quad (\Gamma\ge \Gamma_{\mathrm{sat}}),
\end{equation}
with
\begin{equation}\label{eq:gamma_sat_bound}
\Gamma_{\mathrm{sat}}\le \min\left\{r,\ k\cdot\max_{x\in\X}\bigl|\{i\in[n]:x_i=1,\,d_i>0\}\bigr|\right\}.
\end{equation}
\end{enumerate}
\end{proposition}

\begin{proof}
In \eqref{eq:curve_env}, $V_k(\Gamma)=\min_{w\in W}\{H_w+\Gamma\theta_w\}$ is the pointwise minimum of $N$ affine functions with $\theta_w\ge 0$, which preserves continuity, monotonicity, concavity, and piecewise affineness.

\emph{Properties (1)--(2).} Each active region $I_w=\{\Gamma\ge 0:f_w(\Gamma)=V_k(\Gamma)\}=\bigcap_{v\in W}\{\Gamma\ge 0:f_w(\Gamma)\le f_v(\Gamma)\}$ is a closed interval (possibly empty or a singleton), so each line supports at most one positive-length segment of slope $\theta_w$. Concavity forces slopes to be nonincreasing, and merging collinear segments leaves at most $N$ segments and $N-1$ interior breakpoints.

\emph{Property (3).} At $\Gamma=0$, $\U_0=\{c\}$ gives $R_X(0)=\min_j c^\top x^j\ge\min_{x\in\X}c^\top x$, attained by $(x^0,\ldots,x^0)$. For \eqref{eq:gamma_sat_bound}, let $s_{\max}:=\max_{x\in\X}|\{i:x_i=1,d_i>0\}|$ and $\overline\Gamma:=\min\{r,ks_{\max}\}$. For any $X\in\X^k$, its active support $S_+(X):=\bigcup_{j=1}^k\{i:x_i^j=1,d_i>0\}$ satisfies $|S_+(X)|\le\overline\Gamma$. Whenever $\Gamma\ge\overline\Gamma$, the indicator $\bar z^X\in\{0,1\}^n$ of $S_+(X)$ lies in $\cZ_\Gamma$ and satisfies $(c+d\circ z)^\top x^j\le(c+d)^\top x^j=(c+d\circ\bar z^X)^\top x^j$ for every $z\in\cZ_\Gamma$ and $j\in[k]$. Thus $R_X(\Gamma)=\min_j(c+d)^\top x^j$, minimizing over $X\in\X^k$ gives $V_k(\Gamma)=\min_{x\in\X}(c+d)^\top x$, and $\Gamma_{\mathrm{sat}}\le\overline\Gamma$.
\end{proof}

For sparse feasible sets such as paths, \eqref{eq:gamma_sat_bound} places $\Gamma_{\mathrm{sat}}$ well below $r$, as observed on the shortest-path instances in Section~\ref{sec:comp_curve}. By \eqref{eq:curve_endpoints}, it suffices to compute the curve on $[0,r]$ (trivial if $r=0$).

\begin{proposition}[Optimal solution tuple of an active candidate]\label{prop:curve_witness}
If $w\in W$ is active at budget $\Gamma$, i.e., $f_w(\Gamma)=V_k(\Gamma)$, then any coordination-optimal tuple $X_w$ attaining $H_w$ is optimal for \eqref{eq:kmmm} at budget $\Gamma$.
\end{proposition}

\begin{proof}
If $f_w(\Gamma)=V_k(\Gamma)$ and $X_w$ attains $H_w$, then \eqref{eq:upper_witness} gives $V_k(\Gamma)\le R_{X_w}(\Gamma)\le f_w(\Gamma)=V_k(\Gamma)$, so $R_{X_w}(\Gamma)=V_k(\Gamma)$.
\end{proof}

Hence one representative tuple stays optimal across each affine segment. Treating permutations of a tuple as equivalent and merging adjacent segments with the same representative yields the reported optimality intervals, whose internal boundaries are the \emph{switching thresholds} of the chosen representatives.

\begin{figure}[htbp]
\singlespacing
  \centering
  \includegraphics[width=0.82\textwidth]{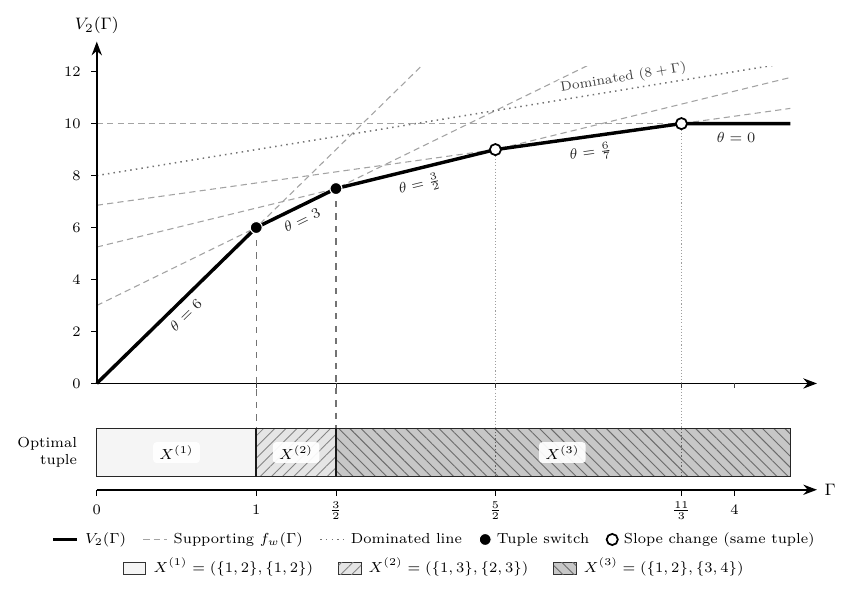}
  \caption{Full budget-response curve $V_2(\Gamma)$ and merged optimal-tuple intervals for example \eqref{eq:curve_example}. Top: five-segment lower envelope with tuple switches at $\Gamma=1,\tfrac{3}{2}$, same-tuple slope changes at $\Gamma=\tfrac{5}{2},\tfrac{11}{3}$, and the interval-dominated line $8+\Gamma$. Bottom: the three merged intervals for $X^{(1)},X^{(2)},X^{(3)}$.}
  \label{fig:budget_witness}
\end{figure}

A slope change need not trigger a tuple switch, because the adversary can saturate additional deviations while the same tuple stays optimal. For example, consider four-item selection ($n=4,\,p=2,\,k=2$) with $c=(0,0,3,4)$ and $d=(6,6,2,1)$, whose exact curve is
\begin{equation}\label{eq:curve_example}
V_2(\Gamma)=
\renewcommand{\arraystretch}{1.00}
\left\{\begin{array}{@{}l@{\quad}l@{}}
6\Gamma, & 0\le \Gamma\le 1,\\
3+3\Gamma, & 1\le \Gamma\le \tfrac{3}{2},\\
\tfrac{21}{4}+\tfrac{3}{2}\Gamma, & \tfrac{3}{2}\le \Gamma\le \tfrac{5}{2},\\
\tfrac{48}{7}+\tfrac{6}{7}\Gamma, & \tfrac{5}{2}\le \Gamma\le \tfrac{11}{3},\\
10, & \Gamma\ge \tfrac{11}{3}.
\end{array}\right.
\end{equation}
Figure~\ref{fig:budget_witness} shows five segments (slopes $6,3,\tfrac{3}{2},\tfrac{6}{7},0$) but only three merged optimal-tuple intervals: $X^{(1)}=(\{1,2\},\{1,2\})$ on $[0,1]$, $X^{(2)}=(\{1,3\},\{2,3\})$ on $[1,\tfrac{3}{2}]$, and $X^{(3)}=(\{1,2\},\{3,4\})$ for $\Gamma\ge\tfrac{3}{2}$. At $\Gamma=\tfrac{5}{2}$ and $\tfrac{11}{3}$, items 3 and 4 saturate in turn, lowering the slope while $X^{(3)}$ remains optimal. Meanwhile, $f_w(\Gamma)=8+\Gamma$ for $w=(0,1)\in\widehat W_2$ lies strictly above $V_2(\Gamma)$ throughout, illustrating interval dominance below.

\subsection{Interval Dominance Screening and the Exact Curve Algorithm}\label{sec:curve_alg}

On a closed budget interval $I=[\Gamma_{\min},\Gamma_{\max}]\subset[0,\infty)$ (default $I=[0,r]$), any nonempty evaluated subset $S\subseteq W$ defines a feasible upper-bound envelope
\begin{equation}\label{eq:upper_envelope_def}
U_S(\Gamma)=\min_{w\in S}\left\{H_w+\Gamma\theta_w\right\},\qquad \Gamma\in I,
\end{equation}
with each segment carrying an optimal tuple $X_w$ satisfying $R_{X_w}(\Gamma)\le U_S(\Gamma)$. If a lower bound $L_w\le H_w$ places $L_w+\Gamma\theta_w$ on or above $U(\Gamma)$ over all of $I$, candidate $w$ cannot improve the envelope anywhere on $I$.

\begin{theorem}[Interval dominance]\label{thm:interval_dom}
For any $k\ge 1$, let $U(\Gamma)$ be a feasible upper bound on $I=[\Gamma_{\min},\Gamma_{\max}]$ backed at each point by a tuple $X_U(\Gamma)$ with $R_{X_U(\Gamma)}(\Gamma)\le U(\Gamma)$, and let $L_w\le H_w$ for $w\in W$. If
\begin{equation}\label{eq:interval_dom}
L_w+\Gamma\theta_w\ge U(\Gamma)\qquad\text{for all }\Gamma\in I,
\end{equation}
then skipping the coordination solve for $w$ while retaining $U$ preserves $V_k(\Gamma)$ on $I$:
\begin{equation}\label{eq:interval_dom_eq}
V_k(\Gamma)=\min\left\{U(\Gamma),\ \min_{v\in W\setminus\{w\}} f_v(\Gamma)\right\},
\qquad \Gamma\in I,
\end{equation}
with the minimum over the empty set defined as $+\infty$.
\end{theorem}

\begin{proof}
Feasibility of $U$ gives $V_k(\Gamma)\le U(\Gamma)$ for all $\Gamma\in I$; by Theorem~\ref{thm:joint_decomp}, $V_k(\Gamma)=\min\{U(\Gamma),\allowbreak\min_{v\in W}f_v(\Gamma)\}$ on $I$. Since $L_w\le H_w$ and \eqref{eq:interval_dom} imply $f_w(\Gamma)\ge L_w+\Gamma\theta_w\ge U(\Gamma)$ on $I$, we have $\min\{U(\Gamma),f_w(\Gamma)\}=U(\Gamma)$, giving \eqref{eq:interval_dom_eq}.
\end{proof}

Observe that concavity of $U$ reduces the continuous test \eqref{eq:interval_dom} to a single comparison at a critical breakpoint.

\begin{proposition}[Single-point dominance test by concavity]\label{prop:finite_check}
Let $U$ be a continuous, concave, piecewise-affine upper bound on $I=[\Gamma_{\min},\Gamma_{\max}]$ with breakpoints $\Gamma_{\min}=\gamma_0<\cdots<\gamma_M=\Gamma_{\max}$ ($M=0$ if $I$ is a singleton) and, for $M\ge 1$, maximal-segment slopes $s_1>\cdots>s_M$. For $w=(\alpha_w,\theta_w)$ and $L_w\le H_w$, define
\begin{equation}\label{eq:critical_knot}
j^\star(\theta_w)=\bigl|\{j:1\le j\le M,\ s_j>\theta_w\}\bigr|,
\qquad \gamma^\star(\theta_w)=\gamma_{j^\star(\theta_w)}.
\end{equation}
Then $\gamma^\star(\theta_w)$ is the leftmost minimizer of $L_w+\Gamma\theta_w-U(\Gamma)$ on $I$, so \eqref{eq:interval_dom} holds on $I$ if and only if
\begin{equation}\label{eq:finite_check}
L_w+\gamma^\star(\theta_w)\theta_w\ge U\bigl(\gamma^\star(\theta_w)\bigr).
\end{equation}
Binary search finds $\gamma^\star(\theta_w)$ in $O(\log M)$ time ($O(1)$ if $M=0$), followed by one comparison.
\end{proposition}

\begin{proof}
Let $\delta_w(\Gamma)=L_w+\Gamma\theta_w-U(\Gamma)$ and $j^\star=j^\star(\theta_w)$. If $M=0$, then $I=\{\gamma_0\}$ and $\gamma^\star(\theta_w)=\gamma_0$. For $M\ge 1$, $\delta_w$ has slope $\theta_w-s_j$ on $(\gamma_{j-1},\gamma_j)$; because $s_1>\cdots>s_M$, this slope is strictly negative for $j\le j^\star$ and nonnegative for $j>j^\star$, making $\gamma_{j^\star}$ the leftmost minimizer of $\delta_w$ on $I$ (even when $\theta_w$ equals some $s_j$). Thus $\min_{\Gamma\in I}\delta_w(\Gamma)=\delta_w(\gamma^\star(\theta_w))$, proving the equivalence of \eqref{eq:interval_dom} and \eqref{eq:finite_check} with $O(\log M)$ binary search.
\end{proof}

At a singleton $I=[\Gamma_0,\Gamma_0]$, \eqref{eq:finite_check} reduces to fixed-budget screening; for MILP coordination, $U(\gamma^\star(\theta_w))-\gamma^\star(\theta_w)\theta_w$ provides an exact interval objective cutoff.

To tighten the initial envelope, we include the boundary subset $W_{\mathrm{bd}}^0=\{(e_k,u):u\in D_0\}$ in $W$. Each candidate in this subset assigns all weight to one solution. Thus evaluating \eqref{eq:coord_def} over $W_{\mathrm{bd}}^0$ requires at most $q+1$ nominal solves and gives the static robust curve $V_1(\Gamma)$ \citep{bertsimas2003robust}. This warm start coincides with $V_k$ at $\Gamma=0$ and for $\Gamma\ge r$. On $I=[0,r]$ with $r>0$ and $U(0)=\nu$, the nominal line $\nu+\Gamma\theta_w$ shares the left endpoint $(0,\nu)$ with the concave envelope $U$, so the first-tier test \eqref{eq:finite_check} simplifies directly to $\theta_w\ge s_1$: the line stays on or above $U$ across $[0,r]$ if and only if its slope is at least the initial envelope slope $s_1$ on $[0,\gamma_1]$.

To avoid rebuilding the envelope from all evaluated lines, let $\widetilde S$ be the candidates evaluated at the last envelope update, $A=\mathrm{ActiveLines}(U_{\widetilde S}, I)$ one supporting line per maximal segment of $U_{\widetilde S}$ on $I$ (or one minimizer if $I$ is a singleton), and $B$ the newly evaluated batch ($S=\widetilde S\cup B$). Because $A$ reproduces $U_{\widetilde S}$ exactly, omitted lines can never become active later \citep{edelsbrunner1987algorithms}. Rebuilding from $A\cup B$ after every $b\ge 1$ evaluations lowers rebuild cost from $O(|S|\log|S|)$ to $O((M+b)\log(M+b))$, while between rebuilds
\begin{equation}\label{eq:cached_envelope}
U_A(\Gamma)=U_{\widetilde S}(\Gamma)\ge U_S(\Gamma)\ge V_k(\Gamma),\qquad \forall\,\Gamma\in I.
\end{equation}
Algorithm~\ref{alg:joint_curve} (\alg{JOINT-C}) integrates these steps for general $k\ge 1$.

\begin{algorithm}[!tb]
\caption{Full Budget-Response Curve via Joint Decomposition (\alg{JOINT-C})}
\label{alg:joint_curve}
\KwIn{Instance data $(\X, c, d)$, number of alternatives $k \ge 1$, complete candidate set $W$, budget interval $I = [\Gamma_{\min}, \Gamma_{\max}]$, coordination oracle, batch size $b \ge 1$.}
\KwOut{The complete optimal-value curve on $I$, its interior breakpoints, and one representative optimal tuple per segment.}
Evaluate boundary set $W_{\mathrm{bd}}^0 = \{(e_k, u) : u \in D_0\}$ via single-solution nominal solves to obtain static robust curve $V_1(\Gamma)$ on $I$ and nominal optimum $\nu$ (at $u = d_{\max}$)\;
Initialize active envelope line set $A \leftarrow \mathrm{ActiveLines}(V_1, I)$, pending batch $B \leftarrow \varnothing$, and cached slopes $(s_1 > \cdots > s_M)$ and breakpoints $(\gamma_0, \ldots, \gamma_M)$ of $U_A$\;
\ForEach{$w = (\alpha_w, \theta_w) \in W \setminus W_{\mathrm{bd}}^0$}{
    Find the leftmost minimizer $\gamma^\star \leftarrow \gamma^\star(\theta_w)$ by \eqref{eq:critical_knot} (Proposition~\ref{prop:finite_check})\;
    \If(\tcp*[f]{Tier-1 screening}){$\nu + \gamma^\star \theta_w < U_A(\gamma^\star)$}{
        Compute structural lower bound $L_w^{\mathrm{str}}$\;
        \If(\tcp*[f]{Tier-2 screening}){$L_w^{\mathrm{str}} + \gamma^\star \theta_w < U_A(\gamma^\star)$}{
            Invoke coordination oracle for $w$ (with optional cutoff $U_A(\gamma^\star) - \gamma^\star \theta_w$) to obtain $(H_w, X_w)$\;
            \lIf{not cut off}{$B \leftarrow B \cup \{w\}$}
            \If{$|B| \ge b$}{
                Merge $A \cup B$ to rebuild lower envelope $U_{A\cup B}$ on $I$\;
                $A \leftarrow \mathrm{ActiveLines}(U_{A\cup B}, I)$,\quad $B \leftarrow \varnothing$,\quad update slopes and breakpoints\;
            }
        }
    }
}
\lIf{$B \neq \varnothing$}{Merge $A \cup B$ to build final lower envelope $U^\star$ on $I$}\lElse{$U^\star \leftarrow U_A$}
\Return the segments and breakpoints of $U^\star$ and a representative optimal tuple for each segment\;
\end{algorithm}

\begin{theorem}[Correctness of the full-curve algorithm]\label{thm:alg2_correct}
For any $k\ge 1$, suppose $W$ is complete as in Theorem~\ref{thm:joint_decomp} with $W_{\mathrm{bd}}^0\subseteq W$, and $L_w^{\mathrm{str}}\le H_w$ for all $w\in W$. Then Algorithm~\ref{alg:joint_curve} returns $U^\star=V_k$ throughout $I$, and the tuple attached to each affine segment is optimal throughout that segment.
\end{theorem}

\begin{proof}
First, for any nonempty $T\subseteq W$ and $A=\mathrm{ActiveLines}(U_T,I)$, $U_A=U_T$ holds on every open maximal segment $(\gamma_{m-1},\gamma_m)$ (or at $\gamma_0$ if $I=\{\gamma_0\}$) and extends to all of $I$ by continuity. Merging any finite batch $B\subseteq W$ therefore gives
\[
U_{A\cup B}(\Gamma)=\min\bigl\{U_A(\Gamma),\min_{w\in B}f_w(\Gamma)\bigr\}=\min\bigl\{U_T(\Gamma),\min_{w\in B}f_w(\Gamma)\bigr\}=U_{T\cup B}(\Gamma),\quad \forall\,\Gamma\in I.
\]

In Algorithm~\ref{alg:joint_curve}, let $S$, $\widetilde S\subseteq S$, and $\cR$ denote evaluated candidates, candidates at the last rebuild, and unprocessed candidates, respectively, so $U_A=U_{\widetilde S}$ and $S=\widetilde S\cup B$. We show by induction that
\begin{equation}\label{eq:app_alg2_inv}
V_k(\Gamma)=\min\left\{U_S(\Gamma),\ \min_{v\in\cR} f_v(\Gamma)\right\},\qquad \forall\,\Gamma\in I.
\end{equation}
Initially, each $w=(e_k,u)\in W_{\mathrm{bd}}^0$ places weight $1$ on solution $k$, giving $H_w=\min_{y\in\X}\sum_i(c_i+\pos{d_i-u})y_i$ attained by $(y_u,\ldots,y_u)$; thus $S=\widetilde S=W_{\mathrm{bd}}^0$, $U_A=U_S=V_1$, $\cR=W\setminus W_{\mathrm{bd}}^0$, and Theorem~\ref{thm:joint_decomp} yields \eqref{eq:app_alg2_inv}.

At each step with $w\in\cR$ ($\cR'=\cR\setminus\{w\}$), $\widetilde S\subseteq S$ and active-line invariance maintain \eqref{eq:cached_envelope}: $U_A(\Gamma)=U_{\widetilde S}(\Gamma)\ge U_S(\Gamma)\ge V_k(\Gamma)$ on $I$.
\begin{itemize}
\item If $w$ is pruned at tier 1 or 2, Proposition~\ref{prop:finite_check}, \eqref{eq:cached_envelope}, and $L_w\le H_w$ yield $f_w(\Gamma)\ge U_A(\Gamma)\ge U_S(\Gamma)$ on $I$, preserving \eqref{eq:app_alg2_inv} by Theorem~\ref{thm:interval_dom}.
\item If coordination is cut off at $U_A(\gamma^\star)-\gamma^\star\theta_w$, then $H_w\ge U_A(\gamma^\star)-\gamma^\star\theta_w$, so Proposition~\ref{prop:finite_check} again yields $f_w(\Gamma)\ge U_A(\Gamma)\ge U_S(\Gamma)$ on $I$, preserving \eqref{eq:app_alg2_inv}.
\item Otherwise $w$ enters $B$, giving $S'=S\cup\{w\}$ and $U_{S'}=\min\{U_S,f_w\}$, preserving \eqref{eq:app_alg2_inv}; whenever $|B|\ge b$ triggers a rebuild, active-line merging ensures $U_{A'}=U_{A\cup B}=U_{\widetilde S\cup B}=U_{S'}$.
\end{itemize}
At termination $\cR=\varnothing$, the final merge gives $U^\star=U_S=V_k$ on $I$, and Proposition~\ref{prop:curve_witness} certifies the representative tuple $X_w$ on each active segment.
\end{proof}

Algorithm~\ref{alg:joint_curve} recovers the entire curve on $[0,r]$ and its switching thresholds in one pass. Applying the same procedure to the budget-independent sequential set $C_{\mathrm{seq}}$ gives a matched sequential baseline (denoted \alg{CG21-C} in Section~\ref{sec:comp}).
\FloatBarrier
\section{Computational Experiments}\label{sec:comp}

\subsection{Experimental Setup and Baseline Methods}\label{sec:comp_setup}

We focus primarily on the two-solution ($k=2$) algorithms on Selection, SP, and Min-KP, and report a three-solution ($k=3$) evaluation in Section~\ref{sec:comp_k3}.

\paragraph{Computing environment}
All experiments ran on a Windows workstation (Intel Core i5-14600KF at 3.50\,GHz, 14 cores / 20 threads, 64\,GB RAM) using Python 3.11 and CPLEX 22.2.0.1 with relative optimality gap tolerance $10^{-8}$. Except in the parallel scaling study, each run was allocated four cores: parameter decomposition used four single-threaded asynchronous workers, and CPLEX-based literature baselines used four threads. For each configuration, we generated ten test instances from consecutive random seeds ($\text{seed}\in\{1,\ldots,10\}$) and ran each instance once with a 300\,s wall-clock limit. We recorded the number of instances solved within tolerance, mean and median runtimes, and peak memory usage (measured via process-tree peak resident set size; see Table~\ref{tab:b2_memory} in Appendix~\ref{app:supp_tables}).

\paragraph{Test instances}
Each problem uses one primary benchmark family and two correlation variants:
\begin{itemize}
\item \textbf{Cardinality-constrained selection (Selection).} Following \citet[Section~3.2.2]{goerigk2024benchmarking} with $p=n/2$ and default $d_{\max}=100$: \texttt{iid} draws $c_i,d_i\sim\mathcal U\{1,\ldots,100\}$; \texttt{common-upper} draws $c_i\sim\mathcal U\{1,\ldots,100\}$ and sets $d_i=100-c_i$; \texttt{anticorrelated} draws $c_i\sim\mathcal U\{1,\ldots,10\}$ and $d_i\sim\mathcal U\{100-c_i-1,\ldots,100\}$. We set the uncertainty budget to $\Gamma=\rho p$, with default $\rho=0.5$.
\item \textbf{Series-parallel shortest path (SP).} Following \citet{valdes1982recognition}, the default random SP graph connects four serial stages, splitting each recursively with proportions in $[0.3,0.7]$ and equal probability of series or parallel composition, avoiding single-edge shortcuts. Topology tests also include \texttt{wide} graphs with at most 12 parallel chains and \texttt{nested} graphs consisting of $m/2$ serial stages of two parallel edges, which yield $2^{m/2}$ paths. We consider three edge-cost families: the primary \texttt{proportional} scheme \citep{hanasusanto2015k,chassein2019faster} draws $c_e\sim\mathcal U\{20,\ldots,100\}$ and sets $d_e=\max\{1,\lfloor\delta_e c_e\rfloor\}$ with $\delta_e\sim\mathcal U[0.25,0.75]$; \texttt{iid} draws $c_e,d_e\sim\mathcal U\{1,\ldots,100\}$; and \texttt{anticorrelated} draws $c_e\sim\mathcal U\{1,\ldots,20\}$ with $d_e=\max\{1,\,100-3c_e+\mathcal U\{-5,\ldots,5\}\}$. The budget is set to $\Gamma=\max\{1,\rho\ell_{\mathrm{nom}}\}$ (default $\rho=0.5$), where $\ell_{\mathrm{nom}}$ denotes the edge count of a nominal shortest path.
\item \textbf{Minimum knapsack (Min-KP).} Primary \texttt{iid} follows \citet[Section~4.2.1, Table~8]{chassein2019faster} with floored threshold: $c_i,\omega_i\sim\mathcal U\{1,\ldots,100\}$, $\Omega=\lfloor 0.35\sum_i \omega_i\rfloor$, $d_i\sim\mathcal U\{1,\ldots,c_i\}$, using $\Gamma=6$ in benchmark comparisons and $\Gamma=0.15n$ in large-scale and curve tests. Strongly \texttt{correlated} uses $\omega_i\sim\mathcal U\{1,\ldots,100\}$, $c_i=\omega_i+\mathcal U\{1,\ldots,20\}$, $d_i\sim\mathcal U\{1,\ldots,\min\{100,c_i\}\}$ \citep{martello1990knapsack,kellerer2004knapsack,pisinger2005where}; \texttt{anticorrelated} uses $\omega_i\sim\mathcal U\{20,\ldots,100\}$, $c_i\sim\mathcal U\{1,\ldots,20\}$, $d_i\sim\mathcal U\{100-c_i-1,\ldots,100\}$.
\end{itemize}

\paragraph{Methods and validation criteria}
We evaluate our methods alongside published exact algorithms and a heuristic:
\begin{itemize}
\item \alg{JOINT}, \alg{JOINT-NS}, and \alg{JOINT-C}: Algorithm~\ref{alg:joint_point}, its unscreened/no-cutoff variant, and Algorithm~\ref{alg:joint_curve} ($b=32$).
\item \alg{CG21}, \alg{CG21+Screen}, and \alg{CG21-C}: sequential decomposition \eqref{eq:cg21_alpha}--\eqref{eq:cg21_cand} using the same coordination oracles as \alg{JOINT}, in unscreened form, with matched two-tier screening, traversal order, and Min-KP matrix reuse/cutoff, and with matched $V_1(\Gamma)$ warm start, concavity binary search, active-line updates, and interval cutoff, respectively.
\item \alg{HKW15}: linearized compact MILP formulation of \citet{hanasusanto2015k}.
\item \alg{CGKP19-BB} and \alg{CGKP19-EA}: spatial branch-and-bound (Algorithm~1) and nominal-threshold enumeration (Algorithm~2) of \citet{chassein2019faster}.
\item \alg{APS22-Ex} and \alg{APS22-H}: scenario-generation vertex $p$-center exact method (Algorithm~4, candidate pool capped at $50{,}000$; overflow logged as \texttt{RL}) and finite-pool heuristic (Algorithm~5, pool 200, scenario cap 256) of \citet{arslan2022min}.
\item \alg{GSGD23}: double-oracle method (Algorithm~2) of \citet{ghahtarani2023double} for inner $k$-MMM with tightened big-$M$ bounds.
\end{itemize}
Optimal objective values agreed across all exact methods within solver tolerances on every jointly solved instance. Unless stated otherwise, all tables and figures report ten-seed results under four cores (or four threads) and a 300\,s time limit; \texttt{TL} denotes 0/10 instances solved within 300\,s, with timed-out runs entering mean runtimes at their recorded termination time (and speedup lower bounds at 300\,s), and \texttt{RL} denotes hitting the $50{,}000$-candidate enumeration cap.

\subsection{Benchmark Comparison and Scalability}\label{sec:comp_main}

\subsubsection{Benchmark Comparison}
Table~\ref{tab:e1_main} compares all seven exact methods and \alg{APS22-H} on 120 primary-family instances: Selection (\texttt{iid}, $n\in\{40,80,160,320\}$), SP (\texttt{proportional}, random SP, $m\in\{40,80,160,320\}$), and Min-KP (\texttt{iid}, $n\in\{50,100,150,200\}$).

\begin{table}[htbp]
\singlespacing
\caption{Two-solution ($k=2$) benchmark comparison (ten seeds per group, four cores or four threads, 300\,s time limit).}\label{tab:e1_main}
\setlength{\tabcolsep}{1.5pt}
\footnotesize
\begin{tabular*}{\textwidth}{@{\extracolsep{\fill}}r ccccccc c@{}}
\toprule
 & \multicolumn{7}{c}{Exact methods: number solved (mean runtime in s)} & Heuristic \\
\cmidrule(lr){2-8}\cmidrule(l){9-9}
$n/m$ & \texttt{JOINT} & \texttt{CG21} & \shortstack{\texttt{CGKP19-}\\\texttt{BB}} & \texttt{GSGD23} & \shortstack{\texttt{CGKP19-}\\\texttt{EA}} & \shortstack{\texttt{APS22-}\\\texttt{Ex}} & \texttt{HKW15} & \shortstack{\texttt{APS22-H}\\(s / Gap)} \\
\midrule
\multicolumn{9}{@{}l}{\emph{Panel A: Cardinality-constrained selection (\texttt{iid})}} \\
40 & \textbf{10 (0.41)} & 10 (10.6) & 10 (12.4) & 0 (\texttt{TL}) & 0 (\texttt{TL}) & 0 (\texttt{RL}) & 0 (\texttt{TL}) & 14.53 / 2.07\% \\
80 & \textbf{10 (0.57)} & 10 (43.2) & 10 (72.3) & 0 (\texttt{TL}) & 0 (\texttt{TL}) & 0 (\texttt{RL}) & 0 (\texttt{TL}) & 5.01 / 2.40\% \\
160 & \textbf{10 (0.99)} & 10 (125.8) & 0 (\texttt{TL}) & 0 (\texttt{TL}) & 0 (\texttt{TL}) & 0 (\texttt{RL}) & 0 (\texttt{TL}) & 2.84 / 2.45\% \\
320 & \textbf{10 (1.71)} & 10 (237.1) & 0 (\texttt{TL}) & 0 (\texttt{TL}) & 0 (\texttt{TL}) & 0 (\texttt{RL}) & 0 (\texttt{TL}) & 2.18 / 2.34\% \\
\midrule
\multicolumn{9}{@{}l}{\emph{Panel B: Series-parallel shortest path (\texttt{proportional}, random SP)}} \\
40 & 10 (0.36) & 10 (3.01) & 10 (2.93) & \textbf{10 (0.25)} & 10 (3.34) & 10 (0.46) & 10 (0.29) & 0.17 / 0.26\% \\
80 & \textbf{10 (0.53)} & 10 (8.65) & 10 (6.74) & 10 (23.5) & 8 (66.5) & 8 (2.82$^\ast$) & 10 (49.2) & 0.14 / 0.21\% \\
160 & \textbf{10 (0.70)} & 10 (18.6) & 10 (16.8) & 7 (91.4) & 5 (165.7) & 2 (1.77$^\ast$) & 1 (279.9) & 0.31 / 0.22\% \\
320 & \textbf{10 (1.20)} & 10 (27.7) & 10 (34.3) & 8 (77.7) & 4 (209.8) & 1 (0.58$^\ast$) & 0 (\texttt{TL}) & 0.17 / 0.36\% \\
\midrule
\multicolumn{9}{@{}l}{\emph{Panel C: Minimum knapsack (\texttt{iid})}} \\
50 & \textbf{10 (0.70)} & 10 (92.6) & 10 (11.4) & 10 (59.9) & 10 (13.2) & 2 (1.97$^\ast$) & 0 (\texttt{TL}) & 0.20 / 0.53\% \\
100 & \textbf{10 (1.20)} & 1 (300.0) & 9 (52.1) & 3 (240.7) & 0 (\texttt{TL}) & 0 (\texttt{RL}) & 0 (\texttt{TL}) & 0.42 / 0.51\% \\
150 & \textbf{10 (1.63)} & 0 (\texttt{TL}) & 8 (116.2) & 4 (201.4) & 0 (\texttt{TL}) & 0 (\texttt{RL}) & 0 (\texttt{TL}) & 0.91 / 0.62\% \\
200 & \textbf{10 (2.20)} & 0 (\texttt{TL}) & 4 (203.4) & 1 (271.1) & 0 (\texttt{TL}) & 0 (\texttt{RL}) & 0 (\texttt{TL}) & 0.78 / 0.37\% \\
\midrule
\textbf{Total} & \textbf{120 (100\%)} & 91 (75.8\%) & 91 (75.8\%) & 53 (44.2\%) & 37 (30.8\%) & 23 (19.2\%) & 21 (17.5\%) & 120 (heur.) \\
\bottomrule
\end{tabular*}
\par\vspace{3pt}
\begin{minipage}{\textwidth}\footnotesize\singlespacing
\emph{Notes:} Bold marks the fastest exact method solving all ten instances. Cells marked $\ast$ average solved runs only (remaining runs hit \texttt{RL}). In Panel~C ($n=100$), \texttt{CG21} solved one instance in 299.4\,s, so the ten-seed mean (299.96\,s) rounds to 300.0\,s. See Section~\ref{sec:comp_setup} for \texttt{TL}/\texttt{RL} conventions.
\end{minipage}
\end{table}

\alg{JOINT} is the only exact method that solves all 120 benchmark instances, finishing in 0.36--2.20\,s on average. Among the baselines, \alg{CG21} and \alg{CGKP19-BB} each solve 91/120, while the remaining exact methods fall below 45\%.

Baseline bottlenecks vary markedly across the three problem classes. On Selection, the combinatorial size of $\X_{\mathrm{sel}}$ causes \alg{HKW15}, \alg{CGKP19-EA}, and \alg{GSGD23} to time out already at $n=40$ and \alg{APS22-Ex} to exhaust the candidate cap throughout; \alg{CG21} solves all 40 instances, whereas \alg{JOINT} finishes 26$\times$--139$\times$ faster. On SP, although \alg{GSGD23} and \alg{HKW15} are marginally faster at $m=40$, \alg{JOINT} achieves the lowest mean runtime on all larger sizes, outperforming both \alg{CG21} and \alg{CGKP19-BB} by over 20$\times$ at $m=320$. On Min-KP, where \alg{CG21}, \alg{HKW15}, and \alg{CGKP19-EA} fail to solve any instance with $n\ge 150$, \alg{JOINT} averages 2.20\,s at $n=200$ and runs 16$\times$--93$\times$ faster than \alg{CGKP19-BB}. The heuristic \alg{APS22-H} maintains gaps below 0.7\% on SP and Min-KP, but incurs mean gaps of 2.1\%--2.5\% (up to 5.01\%) on Selection while taking longer than exact \alg{JOINT}.

\subsubsection{Scalability Analysis}

\paragraph{Large-scale comparison}
Table~\ref{tab:e2a_scale} evaluates 180 larger instances across two families and three sizes per domain: Selection ($n\in\{400,800,1{,}600\}$, \texttt{iid} and \texttt{common-upper}), SP ($m\in\{400,800,1{,}600\}$, \texttt{proportional} and \texttt{anticorrelated}), and Min-KP ($n\in\{400,600,800\}$, \texttt{iid} and \texttt{correlated}). Because the standard benchmark generators use integer deviations bounded by $d_{\max}=100$, the number of distinct deviations saturates at $q\le 100$ as $n$ or $m$ grows, keeping $|\widehat W_2|$ below $10{,}000$; the next paragraph specifically tests larger $q$ up to 500. Comparing \alg{JOINT} against unscreened \alg{CG21} and the matched baseline \alg{CG21+Screen} separates screening effects from joint geometric reduction.

\begin{table}[htbp]
\singlespacing
\caption{Large-scale comparison across two families and three sizes per feasible set ($k=2$). \texttt{JOINT} solves all ten instances in each group (180/180).}\label{tab:e2a_scale}
\setlength{\tabcolsep}{1.8pt}
\footnotesize
\begin{tabular*}{\textwidth}{@{\extracolsep{\fill}}r rrr r cr cr rr@{}}
\toprule
 & \multicolumn{3}{c}{Mean candidate counts} & \texttt{JOINT} & \multicolumn{2}{c}{\texttt{CG21}} & \multicolumn{2}{c}{\texttt{CG21+Screen}} & \multicolumn{2}{c}{Mean speedup} \\
\cmidrule(lr){2-4}\cmidrule(lr){6-7}\cmidrule(lr){8-9}\cmidrule(l){10-11}
$n/m$ & $|\widehat{W}_2|$ & $|C_{\mathrm{seq}}|$ & Ratio & \shortstack{Mean\\(s)} & Solved & \shortstack{Mean\\(s)} & Solved & \shortstack{Mean\\(s)} & \shortstack{vs.\\{\ttfamily CG21}} & \shortstack{vs.\\{\ttfamily CG21+Scr}} \\
\midrule
\multicolumn{11}{@{}l}{\emph{Panel A1: Cardinality-constrained selection (\texttt{iid})}} \\
400 & 9,673 & 879,629 & $91\times$ & \textbf{1.89} & 10/10 & 273.3 & 10/10 & 112.9 & $144.5\times$ & $59.7\times$ \\
800 & 9,982 & 906,405 & $91\times$ & \textbf{2.85} & 0/10 & \texttt{TL} & 10/10 & 193.0 & $>105.1\times$ & $67.6\times$ \\
1,600 & 9,982 & 906,405 & $91\times$ & \textbf{5.66} & 0/10 & \texttt{TL} & 0/10 & \texttt{TL} & $>53.0\times$ & $>53.0\times$ \\
\midrule
\multicolumn{11}{@{}l}{\emph{Panel A2: Cardinality-constrained selection (\texttt{common-upper})}} \\
400 & 9,458 & 853,791 & $90\times$ & \textbf{1.66} & 10/10 & 202.2 & 10/10 & 97.5 & $122.0\times$ & $58.8\times$ \\
800 & 9,765 & 883,311 & $90\times$ & \textbf{2.26} & 0/10 & \texttt{TL} & 10/10 & 165.6 & $>132.7\times$ & $73.3\times$ \\
1,600 & 9,785 & 885,550 & $91\times$ & \textbf{3.75} & 0/10 & \texttt{TL} & 10/10 & 275.4 & $>80.0\times$ & $73.4\times$ \\
\midrule
\multicolumn{11}{@{}l}{\emph{Panel B1: Series-parallel shortest path (\texttt{proportional})}} \\
400 & 3,984 & 262,034 & $66\times$ & \textbf{1.35} & 10/10 & 29.9 & 10/10 & 38.9 & $22.1\times$ & $28.8\times$ \\
800 & 4,526 & 313,521 & $69\times$ & \textbf{1.75} & 10/10 & 63.4 & 10/10 & 66.6 & $36.2\times$ & $38.0\times$ \\
1,600 & 4,659 & 326,310 & $70\times$ & \textbf{2.68} & 10/10 & 115.4 & 10/10 & 125.3 & $43.1\times$ & $46.8\times$ \\
\midrule
\multicolumn{11}{@{}l}{\emph{Panel B2: Series-parallel shortest path (\texttt{anticorrelated})}} \\
400 & 4,558 & 551,594 & $121\times$ & \textbf{1.55} & 10/10 & 53.5 & 10/10 & 72.5 & $34.6\times$ & $46.9\times$ \\
800 & 4,691 & 569,875 & $121\times$ & \textbf{2.04} & 10/10 & 93.3 & 10/10 & 128.8 & $45.7\times$ & $63.1\times$ \\
1,600 & 4,718 & 572,730 & $121\times$ & \textbf{2.89} & 10/10 & 171.8 & 10/10 & 242.0 & $59.4\times$ & $83.6\times$ \\
\midrule
\multicolumn{11}{@{}l}{\emph{Panel C1: Minimum knapsack (\texttt{iid})}} \\
400 & 6,394 & 488,401 & $76\times$ & \textbf{3.95} & 0/10 & \texttt{TL} & 9/10 & 203.4 & $>76.0\times$ & $51.5\times$ \\
600 & 7,157 & 570,503 & $80\times$ & \textbf{4.71} & 0/10 & \texttt{TL} & 5/10 & 283.0 & $>63.7\times$ & $60.1\times$ \\
800 & 8,116 & 679,020 & $84\times$ & \textbf{7.83} & 0/10 & \texttt{TL} & 0/10 & \texttt{TL} & $>38.3\times$ & $>38.3\times$ \\
\midrule
\multicolumn{11}{@{}l}{\emph{Panel C2: Minimum knapsack (\texttt{correlated})}} \\
400 & 7,513 & 615,722 & $82\times$ & \textbf{8.21} & 0/10 & \texttt{TL} & 8/10 & 253.0 & $>36.5\times$ & $30.8\times$ \\
600 & 8,473 & 721,739 & $85\times$ & \textbf{16.47} & 0/10 & \texttt{TL} & 0/10 & \texttt{TL} & $>18.2\times$ & $>18.2\times$ \\
800 & 9,128 & 799,632 & $88\times$ & \textbf{14.28} & 0/10 & \texttt{TL} & 0/10 & \texttt{TL} & $>21.0\times$ & $>21.0\times$ \\
\midrule
\textbf{Total} & --- & --- & --- & \textbf{180/180} & 80/180 & --- & 132/180 & --- & --- & --- \\
\bottomrule
\end{tabular*}
\par\vspace{3pt}
\begin{minipage}{\textwidth}\footnotesize\singlespacing
\emph{Notes:} Ratio $=|C_{\mathrm{seq}}|/|\widehat{W}_2|$; \texttt{CG21+Scr} abbreviates \texttt{CG21+Screen} (matched configuration; Section~\ref{sec:comp_setup}); \texttt{TL} follows Section~\ref{sec:comp_setup}.
\end{minipage}
\end{table}

Equipping the sequential method with identical screening and cutoffs raises its solve count from 80/180 to 132/180, yet the $O(q^3)$ candidate set still causes \alg{CG21+Screen} to time out on the largest \texttt{iid} Selection and Min-KP groups. The joint arrangement reduces the number of candidates by factors of 66--121. As a result, \alg{JOINT} solves all 180 instances, with mean speedups of approximately 18$\times$--84$\times$ over \alg{CG21+Screen}. Mean runtimes are below 6\,s for 1{,}600-dimensional Selection and SP and below 17\,s for all Min-KP groups up to $n=800$ (with the slightly higher mean at $n=600$ on \texttt{correlated} Min-KP driven by tail MILP variance; median runtimes grow monotonically in Table~\ref{tab:e4a_pruning}). On SP, \alg{CG21+Screen} is slightly slower than unscreened \alg{CG21} due to the two-pass second-tier bound overhead analyzed in Table~\ref{tab:e4a_pruning}.

\paragraph{Large-\texorpdfstring{$q$}{q} stress test}
To isolate $O(q^2)$ scaling and check the bound in Proposition~\ref{prop:k2_explicit} beyond the $q\le 100$ regime of Table~\ref{tab:e2a_scale}, we fix $n=m=1{,}000,\ d_{\max}=1{,}000$ on the two polynomially solvable domains (Selection and SP) and vary $q\in\{50,100,200,300,500\}$ (Figure~\ref{fig:large_q}; full numerical results are reported in Table~\ref{tab:b1_large_q} in Appendix~\ref{app:supp_tables}); Min-KP is omitted from this high-$q$ sweep because solving tens of thousands of MILP subproblems exceeds the 300\,s time limit. Mean $|\widehat W_2|$ stays above 99.7\% of $q^2+2q+2$ throughout. At $q=100$, \alg{CG21} already generates 2.69 million candidates, 264$\times$ more than \alg{JOINT}, and times out on every instance. At $q=500$, the sequential count on seed~1 exceeds $2.03\times 10^8$, roughly 812$\times$ the Selection mean of $|\widehat W_2|$, so \alg{CG21} is excluded for $q\ge 200$. \alg{JOINT} solves all 100 instances. Mean runtimes grow approximately as $q^2$ and reach 44.1\,s on Selection and 91.6\,s on SP at $q=500$.

\begin{figure}[htbp]
\singlespacing
  \centering
  \includegraphics[width=0.94\textwidth]{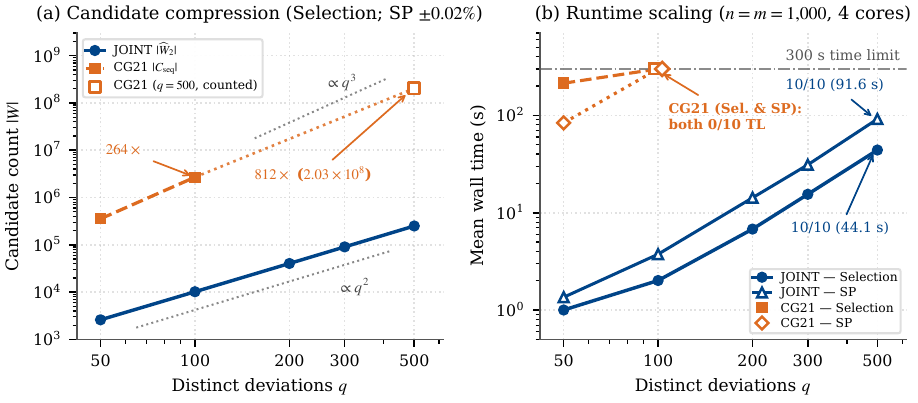}
  \caption{Large-$q$ stress test ($n=m=1{,}000,\ d_{\max}=1{,}000$). (a) Candidate counts $|\widehat W_2|$ and $|C_{\mathrm{seq}}|$ versus $q$ with $q^2,q^3$ slopes (Selection shown; SP differs by $<0.02\%$). (b) Mean runtimes versus $q$; open markers at $q=100$ denote 0/10 solved by \alg{CG21}.}
  \label{fig:large_q}
\end{figure}

\paragraph{Peak memory usage}
Table~\ref{tab:b2_memory} in Appendix~\ref{app:supp_tables} summarizes peak memory across all 12 two-solution ($k=2$) methods. Both \alg{JOINT} and \alg{JOINT-C} remain below 540\,MB overall, and below 330\,MB in four-core large-scale runs, while active-line updates keep \alg{CG21-C} within 428\,MB. In contrast, unscreened \alg{JOINT-NS} and \alg{CG21} exceed 7--8\,GB on timed-out $n=600$ \texttt{correlated} Min-KP instances as concurrent CPLEX trees grow; adding screening and cutoffs lowers \alg{CG21+Screen} to 694.5\,MB. The remaining literature baselines peak at 3.3--3.7\,GB (\alg{HKW15}, \alg{CGKP19-BB}, \alg{GSGD23}) and 56.1\,GB (\alg{CGKP19-EA}).

\subsection{Sensitivity and Ablation Analysis}\label{sec:comp_sens}

\subsubsection{Sensitivity to Parameters and Instance Structure}
We next examine sensitivity to the budget $\Gamma$, to cost--deviation correlation across all nine families, and to SP graph topology at $m=80$. For budget sensitivity, we compare \alg{JOINT}, \alg{CG21}, \alg{CGKP19-BB}, and \alg{GSGD23} on the primary families: Selection at $n=80$ and SP at $m=80$ with $\rho\in[0.1,1.0]$, and Min-KP at $n=50$ with $\Gamma\in[1,15]$.

\begin{figure}[htbp]
\singlespacing
  \centering
  \includegraphics[width=0.94\textwidth]{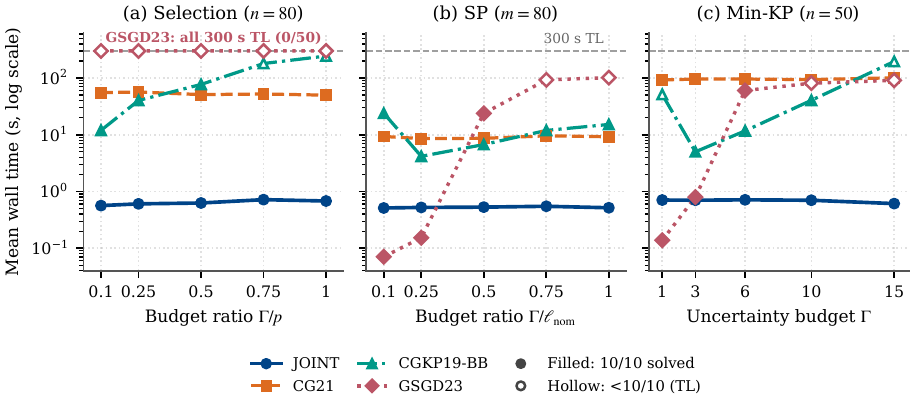}
  \caption{Budget sensitivity across primary families ($k=2$). Filled markers denote 10/10 solved; open markers indicate at least one timeout.}
  \label{fig:budget_sens}
\end{figure}

In Figure~\ref{fig:budget_sens}, \alg{JOINT} solves all 150 instances with nearly constant mean runtimes below 0.75\,s across every budget. At very small budgets ($\Gamma=1$ on Min-KP, $\rho=0.1$ on SP), sparse worst-case scenarios allow \alg{GSGD23} and \alg{CGKP19-BB} to finish in roughly 0.1\,s. As $\Gamma$ grows, however, \alg{GSGD23} slows by two to three orders of magnitude on SP and Min-KP and solves 0/50 Selection instances, while \alg{CGKP19-BB} times out on half of the largest-budget Selection and Min-KP runs. In these experiments, scenario generation is competitive only at very small budgets. The runtimes of the parameter-decomposition methods vary little with $\Gamma$.

\begin{figure}[htbp]
\singlespacing
  \centering
  \includegraphics[width=0.95\textwidth]{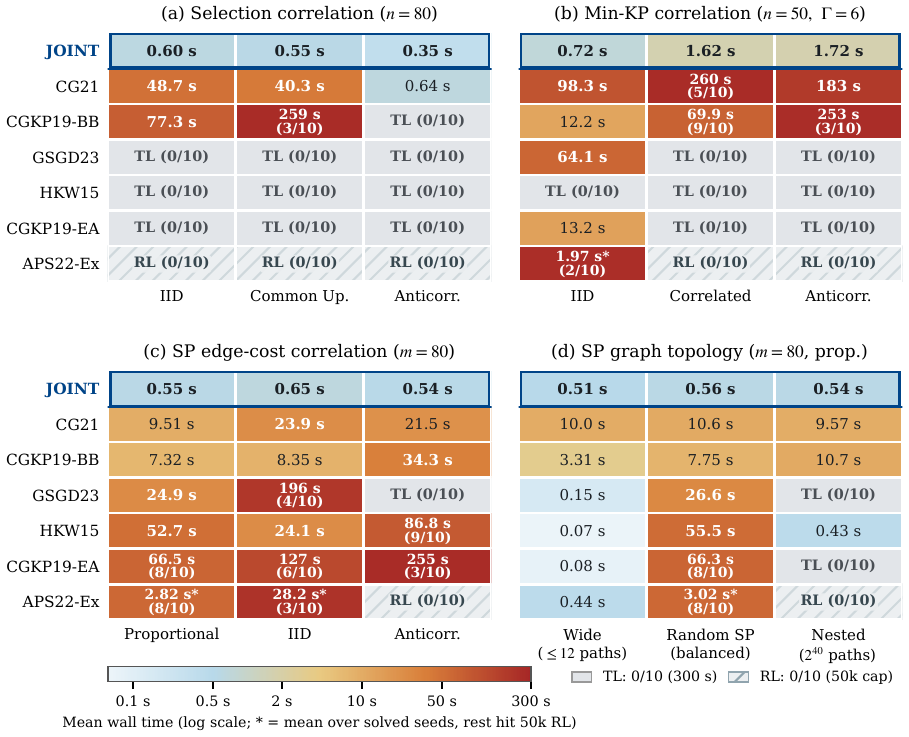}
  \caption{Exact-method heatmaps across cost--deviation correlations (a--c) and SP topologies (d) ($k=2$). Darker shading indicates larger log mean runtime (imputing 300\,s for unsolved runs). Incomplete groups list solve counts; gray \texttt{TL} marks 0/10 solved, hatched \texttt{RL} marks all runs hitting the $50{,}000$-pool cap, and $\ast$ averages only solved runs in mixed-\texttt{RL} groups.}
  \label{fig:corr_topo}
\end{figure}

Across the nine correlation families in Figure~\ref{fig:corr_topo}(a)--(c), \alg{JOINT} solves every instance in 0.35--1.72\,s. Negative cost--deviation correlation sharply degrades branch-and-bound, double-oracle, and enumeration methods on Selection and Min-KP. On the same instances, \alg{JOINT} is largely unaffected and even speeds up to 0.35\,s on \texttt{anticorrelated} Selection, because deviations cluster in $[89,100]$ ($q\le 12$). In Figure~\ref{fig:corr_topo}(d), all seven methods solve the \texttt{wide} instances ($\le 12$ paths). For the \texttt{nested} graphs with $2^{40}$ paths, \alg{CGKP19-EA}, \alg{APS22-Ex}, and \alg{GSGD23} solve no instances. By using the decomposition tree, \alg{JOINT} achieves a mean runtime of 0.54\,s.

\subsubsection{Screening Ablation and Parallel Speedup}
Table~\ref{tab:e4a_pruning} compares \alg{JOINT-NS} and \alg{JOINT} on the 180 large instances of Table~\ref{tab:e2a_scale}, confirming the trade-off noted in Section~\ref{sec:fixed_oracles}. On Min-KP, screening removes roughly 80\%--83\% of candidates, with about 56.5\% pruned at the $O(1)$ nominal tier and 25.3\% at the fractional LP tier. Together with the objective cutoff, this lifts solve counts from 25/60 to 60/60, including from 0/30 to 30/30 on \texttt{correlated}, with 18$\times$--45$\times$ median speedups. On Selection, pruning is driven mainly by the structural bound, removing 46.0\% at the structural tier versus 6.2\% at the nominal tier, and yields 1.5$\times$--2.2$\times$ speedups. On SP, screening eliminates 41\%--68\% of candidates, split nearly evenly between 28.9\% at the nominal tier and 27.4\% at the structural tier, yet slows execution to 0.67$\times$--0.83$\times$ because two $O(m)$ bound scans cost more than the single $O(m)$ joint pass they save; hence the second tier should be omitted for SP.

\begin{table}[htbp]
\singlespacing
\caption{Ablation of candidate screening and the objective cutoff (\texttt{JOINT-NS} vs.\ \texttt{JOINT}) on the 180 instances of Table~\ref{tab:e2a_scale}.}\label{tab:e4a_pruning}
\setlength{\tabcolsep}{2.5pt}
\footnotesize
\begin{tabular*}{\textwidth}{@{\extracolsep{\fill}}r rrr rrr r r@{}}
\toprule
 & \multicolumn{3}{c}{\texttt{JOINT-NS}} & \multicolumn{3}{c}{\texttt{JOINT}} & \shortstack{Outer\\pruning} & \shortstack{Median\\speedup} \\
\cmidrule(lr){2-4}\cmidrule(lr){5-7}
$n/m$ & Solved & \shortstack{Mean\\(s)} & \shortstack{Median\\(s)} & Solved & \shortstack{Mean\\(s)} & \shortstack{Median\\(s)} & & \\
\midrule
\multicolumn{9}{@{}l}{\emph{Panel A1: Cardinality-constrained selection (\texttt{iid})}} \\
400 & 10/10 & 2.77 & 2.79 & 10/10 & \textbf{1.89} & \textbf{1.91} & 46.5\% & $1.46\times$ \\
800 & 10/10 & 4.60 & 4.59 & 10/10 & \textbf{2.85} & \textbf{2.83} & 45.6\% & $1.62\times$ \\
1,600 & 10/10 & 9.97 & 10.18 & 10/10 & \textbf{5.66} & \textbf{5.91} & 46.6\% & $1.72\times$ \\
\midrule
\multicolumn{9}{@{}l}{\emph{Panel A2: Cardinality-constrained selection (\texttt{common-upper})}} \\
400 & 10/10 & 2.86 & 2.86 & 10/10 & \textbf{1.66} & \textbf{1.65} & 58.7\% & $1.73\times$ \\
800 & 10/10 & 4.90 & 4.89 & 10/10 & \textbf{2.26} & \textbf{2.25} & 57.7\% & $2.17\times$ \\
1,600 & 10/10 & 7.87 & 7.35 & 10/10 & \textbf{3.75} & \textbf{3.76} & 58.0\% & $1.96\times$ \\
\midrule
\multicolumn{9}{@{}l}{\emph{Panel B1: Series-parallel shortest path (\texttt{proportional})}} \\
400 & 10/10 & \textbf{0.91} & \textbf{0.91} & 10/10 & 1.35 & 1.37 & 41.0\% & $0.67\times$ \\
800 & 10/10 & \textbf{1.27} & \textbf{1.28} & 10/10 & 1.75 & 1.77 & 53.1\% & $0.73\times$ \\
1,600 & 10/10 & \textbf{1.96} & \textbf{1.95} & 10/10 & 2.68 & 2.74 & 48.8\% & $0.71\times$ \\
\midrule
\multicolumn{9}{@{}l}{\emph{Panel B2: Series-parallel shortest path (\texttt{anticorrelated})}} \\
400 & 10/10 & \textbf{1.26} & \textbf{1.26} & 10/10 & 1.55 & 1.51 & 62.5\% & $0.83\times$ \\
800 & 10/10 & \textbf{1.60} & \textbf{1.60} & 10/10 & 2.04 & 2.09 & 64.1\% & $0.76\times$ \\
1,600 & 10/10 & \textbf{2.28} & \textbf{2.28} & 10/10 & 2.89 & 2.86 & 68.4\% & $0.80\times$ \\
\midrule
\multicolumn{9}{@{}l}{\emph{Panel C1: Minimum knapsack (\texttt{iid})}} \\
400 & 10/10 & 70.19 & 68.24 & 10/10 & \textbf{3.95} & \textbf{3.73} & 80.3\% & $18.29\times$ \\
600 & 10/10 & 144.50 & 139.89 & 10/10 & \textbf{4.71} & \textbf{4.39} & 82.0\% & $31.83\times$ \\
800 & 5/10 & 274.49 & 288.76 & 10/10 & \textbf{7.83} & \textbf{7.29} & 82.1\% & $>39.6\times$ \\
\midrule
\multicolumn{9}{@{}l}{\emph{Panel C2: Minimum knapsack (\texttt{correlated})}} \\
400 & 0/10 & \texttt{TL} & \texttt{TL} & 10/10 & \textbf{8.21} & \textbf{6.72} & 81.2\% & $>44.7\times$ \\
600 & 0/10 & \texttt{TL} & \texttt{TL} & 10/10 & \textbf{16.47} & \textbf{9.40} & 82.3\% & $>31.9\times$ \\
800 & 0/10 & \texttt{TL} & \texttt{TL} & 10/10 & \textbf{14.28} & \textbf{13.17} & 83.1\% & $>22.8\times$ \\
\midrule
\textbf{Total} & 145/180 & --- & --- & \textbf{180/180} & --- & --- & --- & --- \\
\bottomrule
\end{tabular*}
\par\vspace{3pt}
\begin{minipage}{\textwidth}\footnotesize\singlespacing
\emph{Notes:} Smaller mean and median runtimes per row are bold; \texttt{TL} follows Section~\ref{sec:comp_setup}. For Min-KP, speedup reflects both two-tier screening and the objective cutoff; outer pruning counts pre-coordination eliminations only.
\end{minipage}
\end{table}

\begin{figure}[htbp]
\singlespacing
  \centering
  \includegraphics[width=0.94\textwidth]{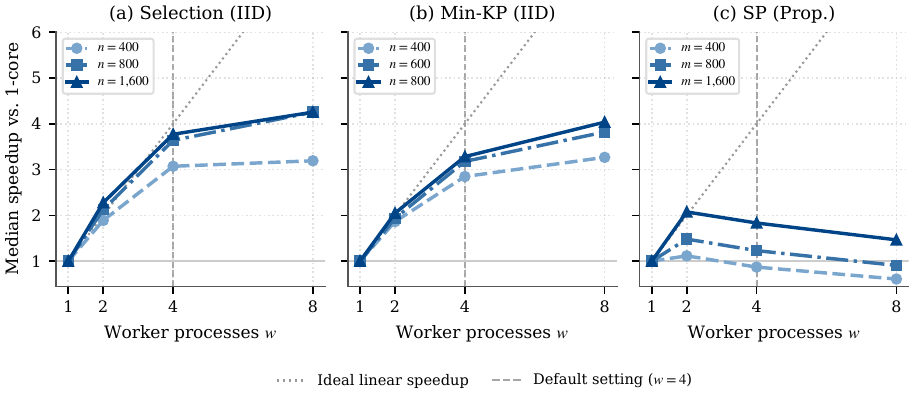}
  \caption{Parallel scaling for the primary families of the three feasible sets. Median speedup over ten seeds compares a serial one-core run with asynchronous execution using $w\in\{2,4,8\}$ worker processes.}
  \label{fig:parallel}
\end{figure}

Figure~\ref{fig:parallel} shows median parallel speedups of \alg{JOINT} over $w\in\{1,2,4,8\}$ asynchronous worker processes while the main process performs screening and dispatch. Because each coordination call in Selection and Min-KP carries enough work to amortize inter-process communication (IPC) overhead, speedups reach roughly 2.9$\times$--3.8$\times$ with four workers and 3.2$\times$--4.3$\times$ with eight workers before saturating from communication and contention; overlapping screening occasionally pushes speedup slightly above $2\times$ with two workers. On SP, sub-millisecond $O(m)$ solves let IPC overhead dominate, so speedup peaks near 2.1$\times$ at two workers and declines at larger worker counts. We therefore use four workers ($w=4$) by default.

\FloatBarrier
\subsection{Full-Curve Computation and Value of a Second Alternative}\label{sec:comp_curve}

Table~\ref{tab:e5a_curve} compares full-curve computation over $[0,r]$ against single-budget solves across 110 primary-family instances. \alg{JOINT-C} solves every instance, spending at most 0.324\,s on envelope maintenance; full-curve runtimes exceed single-budget runtimes by only 16\%--51\% on Selection and SP and by a factor of 1.7$\times$--4.7$\times$ on Min-KP. Equipped with identical curve enhancements, \alg{CG21-C} runs 21$\times$--76$\times$ slower than \alg{JOINT-C} and times out on Selection at $n=800$ and Min-KP at $n=200$. Because representative tuples frequently remain optimal across adjacent slope segments, tuple switches are noticeably sparser than envelope breakpoints, averaging 127.3 switches across 157.4 segments on Selection ($n=800$) and 16.2 switches across 32.5 segments on Min-KP ($n=200$).

Evaluating ten equally spaced interior budgets in $(0,r)$ via independent fixed-budget solves already takes longer than computing the entire curve in one pass: 10.48\,s vs.\ 1.60\,s on Selection ($n=160$), 4.89\,s vs.\ 0.75\,s on SP ($m=160$), and 5.87\,s vs.\ 4.30\,s on Min-KP ($n=100$). Consequently, \alg{JOINT-C} recovers all exact breakpoints while breaking even after roughly two single-budget queries on Selection and SP, and after seven to eight queries on Min-KP.

\begin{table}[htbp]
\singlespacing
\caption{Runtime comparison for full budget-response curves on $[0,r]$ ($k=2$). \texttt{JOINT-C} solves all ten instances in each group (110/110).}\label{tab:e5a_curve}
\setlength{\tabcolsep}{2.2pt}
\footnotesize
\begin{tabular*}{\textwidth}{@{\extracolsep{\fill}}r r rrr r cr r rr@{}}
\toprule
 & \multicolumn{1}{c}{Fixed} & \multicolumn{3}{c}{\texttt{JOINT-C} (all 10/10)} & \shortstack{Curve /\\fixed} & \multicolumn{2}{c}{\texttt{CG21-C}} & \shortstack{Relative\\speedup} & \shortstack{Mean\\seg.} & \shortstack{Tuple\\switches} \\
\cmidrule(lr){2-2}\cmidrule(lr){3-5}\cmidrule(lr){7-8}
$n/m$ & Mean (s) & Mean (s) & Maint.\ (s) & Pruned & & Solved & Mean (s) & & & \\
\midrule
\multicolumn{11}{@{}l}{\emph{Panel A: Cardinality-constrained selection (\texttt{iid})}} \\
80 & 0.60 & \textbf{0.89} & 0.058 & 4.6\% & 1.47$\times$ & 10/10 & 43.7 & $49.2\times$ & 56.1 & 26.2 \\
160 & 1.06 & \textbf{1.57} & 0.154 & 4.7\% & 1.47$\times$ & 10/10 & 115.0 & $73.4\times$ & 89.6 & 44.6 \\
400 & 2.09 & \textbf{3.13} & 0.291 & 4.8\% & 1.50$\times$ & 10/10 & 237.7 & $76.0\times$ & 130.5 & 87.4 \\
800 & 3.08 & \textbf{4.66} & 0.324 & 4.7\% & 1.51$\times$ & 0/10 & \texttt{TL} & $>64.4\times$ & 157.4 & 127.3 \\
\midrule
\multicolumn{11}{@{}l}{\emph{Panel B: Series-parallel shortest path (\texttt{proportional})}} \\
80 & 0.57 & \textbf{0.66} & 0.023 & 6.8\% & 1.16$\times$ & 10/10 & 13.9 & $21.2\times$ & 20.1 & 6.6 \\
160 & 0.85 & \textbf{1.03} & 0.043 & 7.0\% & 1.21$\times$ & 10/10 & 33.0 & $32.1\times$ & 25.4 & 8.8 \\
400 & 1.63 & \textbf{2.04} & 0.065 & 4.1\% & 1.25$\times$ & 10/10 & 72.8 & $35.7\times$ & 32.9 & 10.6 \\
800 & 1.82 & \textbf{2.44} & 0.067 & 12.6\% & 1.34$\times$ & 10/10 & 112.5 & $46.1\times$ & 38.4 & 13.7 \\
\midrule
\multicolumn{11}{@{}l}{\emph{Panel C: Minimum knapsack (\texttt{iid})}} \\
50 & 0.82 & \textbf{1.38} & 0.004 & 18.1\% & 1.68$\times$ & 10/10 & 40.8 & $29.6\times$ & 14.3 & 5.2 \\
100 & 1.51 & \textbf{4.20} & 0.009 & 15.0\% & 2.78$\times$ & 10/10 & 199.3 & $47.4\times$ & 23.2 & 8.8 \\
200 & 1.77 & \textbf{8.30} & 0.016 & 18.0\% & 4.69$\times$ & 1/10 & 299.7 & $36.1\times$ & 32.5 & 16.2 \\
\bottomrule
\end{tabular*}
\par\vspace{3pt}
\begin{minipage}{\textwidth}\footnotesize\singlespacing
\emph{Notes:} Fixed-budget \texttt{JOINT} uses $\Gamma_0=0.5p$ (Selection), $0.5\ell_{\mathrm{nom}}$ (SP), and $0.15n$ (Min-KP). Maint.\ reports lower-envelope maintenance time. \texttt{CG21-C} shares all curve enhancements with \texttt{JOINT-C} (Section~\ref{sec:comp_setup}); \texttt{TL} follows Section~\ref{sec:comp_setup}.
\end{minipage}
\end{table}

\begin{figure}[htbp]
\singlespacing
  \centering
  \includegraphics[width=0.95\textwidth]{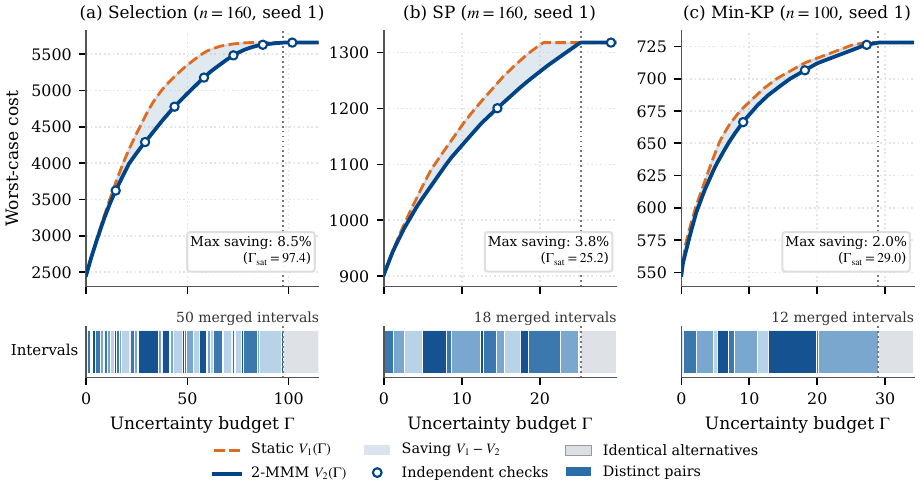}
  \caption{Full budget-response curve $V_2(\Gamma)$, static baseline $V_1(\Gamma)$, and merged optimal-tuple intervals on representative instances. White circles mark independent fixed-budget checks; dotted verticals mark $\Gamma_{\mathrm{sat}}$. Bottom bands show merged tuple intervals (light gray: identical alternatives; alternating blue/gray: distinct pairs).}
  \label{fig:curve_showcase}
\end{figure}

Figure~\ref{fig:curve_showcase} compares $V_2(\Gamma)$ with the static curve $V_1(\Gamma)$ \citep{bertsimas2003robust}. Both curves coincide at $\Gamma=0$ and for $\Gamma\ge\Gamma_{\mathrm{sat}}$; the observed saturation budgets $\Gamma_{\mathrm{sat}}=97.4,\,25.2,\,29.0$ all lie well below $r$ and satisfy \eqref{eq:gamma_sat_bound}. At intermediate budgets, a second alternative reduces worst-case cost by up to 8.5\% (Selection), 3.8\% (SP), and 2.0\% (Min-KP), while the bottom bands show 50, 18, and 12 merged optimal-tuple intervals, respectively. From a planning perspective, the savings from a second alternative are concentrated at intermediate budgets; at very low budgets or once $\Gamma$ reaches $\Gamma_{\mathrm{sat}}$, a single static robust solution achieves the same worst-case cost. Moreover, because each representative pair stays optimal across several consecutive slope segments and relatively wide budget intervals, a rough estimate of $\Gamma$ is often sufficient to choose a robust contingency portfolio.

\subsection{Computational Validation for Three Alternatives (\texorpdfstring{$k=3$}{k=3})}\label{sec:comp_k3}

To test the general-$k$ framework beyond $k=2$, we evaluate $k=3$ across nine groups (90 instances under the default protocol) on the same primary families with controlled distinct deviation counts $q\in\{3,5,8,10\}$: Selection ($n\in\{80,160\}$), SP ($m\in\{40,80,160\}$), and Min-KP ($n=50$). Our \alg{JOINT} implementation enumerates the symmetry-reduced vertex set $W_3^\le = W_3\cap(\Delta_3^\le\times[0,d_{(t)}])$ in exact integer arithmetic (incorporating Proposition~\ref{prop:static_theta_cap}), applies the general-$k$ two-tier screening of Algorithm~\ref{alg:joint_point}, and solves the compact coordination MILP~\eqref{eq:gen_k_milp} in four asynchronous worker processes with persistent constraint matrices and exact objective cutoffs $U-\Gamma_0\theta$. Candidates are traversed hierarchically by support arity: evaluating the embedded one- and two-solution boundary faces $(0,0,1)$ and $(0,\alpha_2,\alpha_3)$ first (with inactive copies $\alpha_j=0$ fixed) tightens $U$ to at most $V_2(\Gamma_0)$ before solving coupled three-copy subproblems. We benchmark \alg{JOINT} against the finite-pool heuristic \alg{APS22-H} and the two general-$k$ exact baselines from Section~\ref{sec:comp_setup}, \alg{HKW15} (with symmetry breaking $\alpha_1\le\alpha_2\le\alpha_3$) and \alg{GSGD23}. To quantify geometric compression relative to sequential discretization at $k=3$, where the symmetry-reduced sequential grid $|C_{\mathrm{seq},3}^\le|$ already reaches $1.15\text{--}1.23\times 10^5$ candidates at $q=5$ and $4.34\text{--}4.70\times 10^6$ at $q=10$, we also report the exact candidate ratio $|C_{\mathrm{seq},3}^\le|/|W_3^\le|$.

\begin{table}[htbp]
\singlespacing
\caption{Computational comparison for three alternatives ($k=3$). \texttt{JOINT} solves all ten instances in each group (90/90).}\label{tab:e6_k3}
\setlength{\tabcolsep}{1.8pt}
\footnotesize
\begin{tabular*}{\textwidth}{@{\extracolsep{\fill}}r rr rr cc c c@{}}
\toprule
 & \multicolumn{2}{c}{Candidates} & \multicolumn{2}{c}{\texttt{JOINT} (10/10)} & \texttt{HKW15} & \texttt{GSGD23} & \texttt{APS22-H} & Saving vs.\ $V_1$ \\
\cmidrule(lr){2-3}\cmidrule(lr){4-5}
$(n/m,\,q)$ & $|W_3^\le|$ & Seq./Joint & \shortstack{Mean\\(s)} & Pruned & \shortstack{Solved\\(mean s)} & \shortstack{Solved\\(mean s)} & (s / Gap) & ($k=2$ / $k=3$) \\
\midrule
\multicolumn{9}{@{}l}{\emph{Panel A: Cardinality-constrained selection (\texttt{iid})}} \\
$(80,\,5)$ & 214 & $572\times$ & \textbf{0.54} & 15.6\% & 0 (\texttt{TL}) & 0 (\texttt{TL}) & 66.2 / 2.38\% & 8.92 / 10.25\% \\
$(80,\,10)$ & 1,571 & $2{,}960\times$ & \textbf{1.17} & 26.1\% & 0 (\texttt{TL}) & 0 (\texttt{TL}) & 82.1 / 2.53\% & 9.71 / 10.88\% \\
$(160,\,10)$ & 1,563 & $2{,}778\times$ & \textbf{1.64} & 33.0\% & 0 (\texttt{TL}) & 0 (\texttt{TL}) & 10.4 / 2.23\% & 8.04 / 9.53\% \\
\midrule
\multicolumn{9}{@{}l}{\emph{Panel B: Series-parallel shortest path (\texttt{proportional}, random SP)}} \\
$(40,\,8)$ & 806 & $1{,}759\times$ & \textbf{1.06} & 23.8\% & 10 (16.0) & 6 (137.3) & 37.2 / 0.06\% & 6.66 / 7.16\% \\
$(80,\,10)$ & 1,605 & $2{,}926\times$ & \textbf{1.89} & 32.1\% & 3 (262.3) & 2 (258.7) & 155.0 / 0.20\% & 6.99 / 7.82\% \\
$(160,\,10)$ & 1,543 & $2{,}918\times$ & \textbf{2.24} & 45.5\% & 0 (\texttt{TL}) & 0 (\texttt{TL}) & 252.5 / 0.35\% & 8.71 / 9.80\% \\
\midrule
\multicolumn{9}{@{}l}{\emph{Panel C: Minimum knapsack (\texttt{iid})}} \\
$(50,\,3)$ & 51 & $118\times$ & \textbf{0.75} & 25.6\% & 0 (\texttt{TL}) & 0 (\texttt{TL}) & 5.00 / 4.32\% & 6.46 / 8.25\% \\
$(50,\,5)$ & 208 & $553\times$ & \textbf{1.35} & 26.9\% & 0 (\texttt{TL}) & 0 (\texttt{TL}) & 4.18 / 2.06\% & 9.80 / 11.80\% \\
$(50,\,8)$ & 829 & $1{,}755\times$ & \textbf{2.34} & 32.7\% & 0 (\texttt{TL}) & 0 (\texttt{TL}) & 5.91 / 2.83\% & 11.28 / 14.24\% \\
\midrule
\textbf{Total} & --- & --- & \textbf{90/90} & --- & 13/90 & 8/90 & 90 (heur.) & --- \\
\bottomrule
\end{tabular*}
\par\vspace{3pt}
\begin{minipage}{\textwidth}\footnotesize\singlespacing
\emph{Notes:} $|W_3^\le|$ is the mean full symmetry-reduced vertex count (Proposition~\ref{prop:static_theta_cap} trims $\le 7$ vertices per group on average); Seq./Joint $=$ mean $|C_{\mathrm{seq},3}^\le|/$mean $|W_3^\le|$. \texttt{Pruned} counts outer two-tier eliminations; \texttt{TL} follows Section~\ref{sec:comp_setup}. The final column reports mean reductions relative to $V_1(\Gamma_0)$.
\end{minipage}
\end{table}

Table~\ref{tab:e6_k3} shows that preserving the joint three-dimensional arrangement reduces candidate counts by factors of 118--2{,}960 relative to sequential discretization. Without any specialized $k=3$ combinatorial oracle, \alg{JOINT} solves all 90 instances in 0.54--2.34\,s on average: two-tier screening removes 15.6\%--45.5\% of candidates beforehand, and the MILP objective cutoff prunes 79.2\%--97.2\% of the remaining subproblems. By contrast, \alg{HKW15} solves 13/90 instances and \alg{GSGD23} solves 8/90, both succeeding only on SP at $m\in\{40,80\}$; even at $(m,q)=(40,8)$, where \alg{HKW15} solves all ten instances in 16.0\,s, \alg{JOINT} is $15.1\times$ faster (1.06\,s). Exact \alg{JOINT} is also faster than the heuristic \alg{APS22-H} on every group (13/90 heuristic runs reach 300\,s) while eliminating mean optimality gaps of 2.23\%--2.53\% on Selection, 0.06\%--0.35\% on SP, and 2.06\%--4.32\% (maximum 9.30\%) on Min-KP. Peak memory for \alg{JOINT} remains between 229.5\,MB (median) and 244.7\,MB (maximum), compared with maxima of 3{,}053.1\,MB for \alg{HKW15} and 2{,}872.6\,MB for \alg{GSGD23}.

The final column of Table~\ref{tab:e6_k3} compares the mean worst-case cost reduction relative to $V_1(\Gamma_0)$ for two and three alternatives. Across the nine groups, $k=2$ reduces robust cost by 6.46\%--11.28\%, while a third alternative raises total savings to 7.16\%--14.24\%, adding 0.50--2.96 percentage points. Hence two alternatives already capture 78.2\%--93.0\% of the three-alternative reduction, empirically supporting the focus on $k=2$ in Sections~\ref{sec:comp_main}--\ref{sec:comp_curve}. Exploratory runs on Min-KP at $n=100$ (300 binary variables per three-copy subproblem) remain difficult for the generic MILP~\eqref{eq:gen_k_milp} even at low $q$, indicating that larger NP-hard $k\ge 3$ instances would benefit from tighter polyhedral relaxations or specialized coordination algorithms.

\section{Conclusions and Future Research}\label{sec:conclusion}

We presented a joint parameter-space decomposition for binary $k$-MMM robust combinatorial optimization under continuous budgeted uncertainty. Replacing sequential discretization with the vertices of the common hyperplane arrangement induced by local binary patterns tightens the candidate upper bound to $O(q^k 2^{k^2})$ for general $k$, matches the $\Omega_k(q^k)$ lower bound on universal parameter candidate sets in polynomial order for every fixed $k$, and gives an explicit construction attaining the tight vertex-count bound $q^2+2q+2$ for $k=2$. Because both the candidate set and coordination values are independent of the budget, pairing this arrangement with two-tier dominance screening, concavity-based interval dominance, and active-line updates yields exact algorithms for fixed budgets and recovers full budget-response curves and portfolio-switching thresholds in one pass. Empirically, the resulting curves show that two alternatives already capture 78\%--93\% of the worst-case cost reduction achieved by three alternatives, and that optimal contingency portfolios remain stable across wide budget intervals, so rough budget estimates often suffice in practice.

Our computational study also clarifies the regimes where parameter decomposition is less advantageous. Under very small uncertainty budgets, scenario-generation methods can converge in a few iterations, and direct path enumeration remains competitive on graphs with only a handful of $s$--$t$ paths. On NP-hard domains, solving up to $O(q^2)$ coordination MILPs eventually dominates runtime when the number of distinct deviations $q$ grows very large.

While Section~\ref{sec:comp_k3} shows that ordered-simplex symmetry breaking, hierarchical lower-arity traversal, and compact MILP coordination already make $k=3$ tractable for moderate $q$, scaling to larger $q$ or $k\ge 4$ will require incremental vertex enumeration and stronger primal heuristics. On NP-hard coordination domains such as general-graph shortest path or larger minimum knapsack instances, tighter second-tier lower bounds via joint linear or Lagrangian relaxations and valid inequalities could further reduce MILP calls. Extending joint parameter arrangements and lower-envelope reuse to variable, multiple, or knapsack polyhedral budgeted uncertainty sets \citep{poss2013robust,poss2018robust} is another direction for future work.

\appendix
\makeatletter
\def\@seccntformat#1{\@ifundefined{#1@cntformat}%
   {\csname the#1\endcsname\quad}%
   {\csname #1@cntformat\endcsname}}%
\newcommand{\section@cntformat}{Appendix \thesection.\quad}
\makeatother
\renewcommand{\thesection}{\Alph{section}}
\renewcommand{\thesubsection}{\Alph{section}.\arabic{subsection}}
\counterwithin{equation}{section}
\counterwithin{table}{section}
\counterwithin{figure}{section}
\renewcommand{\theequation}{\Alph{section}.\arabic{equation}}
\renewcommand{\thetable}{\Alph{section}.\arabic{table}}
\renewcommand{\thefigure}{\Alph{section}.\arabic{figure}}
\renewcommand{\theHsection}{appendix.\Alph{section}}
\renewcommand{\theHsubsection}{appendix.\Alph{section}.\arabic{subsection}}
\renewcommand{\theHequation}{appendix.\Alph{section}.\arabic{equation}}
\renewcommand{\theHtable}{appendix.\Alph{section}.\arabic{table}}
\renewcommand{\theHfigure}{appendix.\Alph{section}.\arabic{figure}}

\section{Solving Polynomial Coordination Subproblems and Recovering Solutions}\label{app:oracles}

Fix $w=(\alpha,\theta)$ and write \eqref{eq:coord_quad} as $\Phi(x,y)=\sum_{i=1}^n(a_i x_i+b_i y_i+\pi_i x_i y_i)$ with $\pi_i\ge 0$.

\subsection{Dual Optimization and Solution Recovery for Cardinality-Constrained Selection}\label{app:sel_oracle}

\emph{Network flow and duality.} If $p\in\{0,n\}$ the feasible pair is unique, so assume $0<p<n$. Build a minimum-cost flow network with source $s_0$, solution nodes $u_1,u_2$, item nodes $v_i$, and sink $t_0$: arcs $(s_0,u_1),(s_0,u_2)$ of capacity $p$ and cost $0$; arcs $(u_1,v_i)$ and $(u_2,v_i)$ of capacity $1$ and costs $a_i,b_i$; and two parallel arcs $(v_i,t_0)$ of capacity $1$ and costs $0,\pi_i$, with total flow $2p$. Because $\pi_i\ge 0$, outgoing costs at $v_i$ for flows $0,1,2$ are $0,0,\pi_i$, making integer minimum-cost flow equivalent to \eqref{eq:coord_quad}. Total unimodularity and integral capacities ensure an integral LP optimum \citep{ahuja1993network}.

Dualizing the two cardinality constraints with $(\mu_1,\mu_2)\in\R^2$ gives reduced costs $0,\ a_i-\mu_1,\ b_i-\mu_2,\ a_i+b_i+\pi_i-\mu_1-\mu_2$ for states $0,1,2,3$ corresponding to $(x_i,y_i)=(0,0),\allowbreak(1,0),\allowbreak(0,1),\allowbreak(1,1)$, and dual function
\begin{equation}\label{eq:app_sel_dual}
\psi(\mu_1,\mu_2)=p(\mu_1+\mu_2)+\sum_{i=1}^n\min\left\{0,\ a_i-\mu_1,\ b_i-\mu_2,\ a_i+b_i+\pi_i-\mu_1-\mu_2\right\},
\end{equation}
with $H_w=\max_{(\mu_1,\mu_2)\in\R^2}\psi(\mu_1,\mu_2)$ by strong duality.

\emph{Grid-line optimality and $O(n\log n)$ search.} Let $\mathcal A=\{a_i,a_i+\pi_i:i\in[n]\}$ and $\mathcal B=\{b_i,b_i+\pi_i:i\in[n]\}$ define the coordinate grid lines. Among the six pairwise ties between states $0,1,2,3$, the four axis-aligned ties lie on grid lines ($(0,1)$ and $(2,3)$ on $\mu_1\in\mathcal A$; $(0,2)$ and $(1,3)$ on $\mu_2\in\mathcal B$). The grid lines partition $\R^2$ into bounded and unbounded open grid cells:
\begin{itemize}
\item Any minimizing tie of slope $-1$, $0=a_i+b_i+\pi_i-\mu_1-\mu_2$, between states $0$ and $3$ requires $0\le a_i-\mu_1$ and $0\le b_i-\mu_2$, hence $(a_i-\mu_1)+(b_i-\mu_2)+\pi_i=0$; since $\pi_i\ge 0$, this forces $a_i-\mu_1=b_i-\mu_2=\pi_i=0$, which lies on the grid lines $\mu_1\in\mathcal A$ and $\mu_2\in\mathcal B$ rather than inside any open grid cell.
\item In each open grid cell, only parallel diagonals of slope $1$, $\mu_1-\mu_2=a_i-b_i$ (between states $1$ and $2$), can occur, so $\psi$ is affine along direction $(1,1)$ throughout that cell. Moreover, along every ray $(\mu_1+t,\mu_2+t)$, all items adopt state $0$ as $t\to-\infty$ ($\psi\sim 2pt\to-\infty$ since $p>0$) and state $3$ as $t\to+\infty$ ($\psi\sim 2(p-n)t\to-\infty$ since $p<n$), ensuring that $\psi$ attains a finite global maximum on $\R^2$. If a maximizer lies in an open grid cell, $\psi$ must be constant along $(1,1)$ across that cell; sliding along $\pm(1,1)$ until hitting a cell boundary (which exists in at least one direction since $\mathcal A,\mathcal B\ne\varnothing$) yields a global maximizer on $\mu_1\in\mathcal A$ or $\mu_2\in\mathcal B$.
\end{itemize}
For fixed $\mu_1=\xi$, set $m_i=\min\{0,a_i-\xi\}$, $h_i=\min\{b_i,a_i+b_i+\pi_i-\xi\}$, and $\rho_i=h_i-m_i$, so that $\psi(\xi,\eta)=p\xi+p\eta+\sum_{i=1}^n\min\{m_i,\,h_i-\eta\}$. As a concave piecewise-linear function of $\eta$, its right derivative is $p-|\{i:\rho_i\le\eta\}|$ (and left derivative $p-|\{i:\rho_i<\eta\}|$), which changes from positive to nonpositive at the $p$th smallest $\rho_i$. Hence the $p$th smallest $\rho_i$ maximizes $\psi(\xi,\eta)$ over $\eta$ and can be found by linear-time selection in worst-case $O(n)$ time. Sorting $\mathcal A$ into $\xi_1<\cdots<\xi_L$ ($L\le 2n$), concavity of $\psi_1(\xi)=\max_\eta\psi(\xi,\eta)$ implies nonincreasing secant slopes $\Delta_j/(\xi_{j+1}-\xi_j)$ ($\Delta_j:=\psi_1(\xi_{j+1})-\psi_1(\xi_j)$), so binary search finds the first $j$ with $\Delta_j\le 0$ (or $L$ if none exists) in $O(\log n)$ evaluations. Repeating over $\mathcal B$ yields optimal multipliers $(\mu_1^\star,\mu_2^\star)$ in $O(n\log n)$ total time.

\emph{Constant-size integer circulation recovery.} Let $M_i\subseteq\{0,1,2,3\}$ be the minimal-reduced-cost states at $(\mu_1^\star,\mu_2^\star)$. Following \citet[Lemma~4.8]{chassein2021complexity}, group items with identical $M_i$ into groups $g$ of size $n_g$. Since $\pi_i\ge 0$ forces $\{0,3\}\subseteq M_i\Rightarrow M_i=\{0,1,2,3\}$, the subsets $\{0,3\},\{0,1,3\},\{0,2,3\}$ cannot arise, leaving at most 12 groups. We recover an optimal integer pair via a constant-size integer circulation (replacing an LP): add return arc $(t_0,s_0)$ of flow $2p$, fix flows on $(s_0,u_1)$ and $(s_0,u_2)$ to $p$, bound flows $n_g^x,n_g^y$ from $u_1,u_2$ to group $g$ by $n_g$ times the extrema of $x$ and $y$ over $M_g$, and bound flow on $(g,t_0)$ by $n_g$ times the extrema of $x+y$ over $M_g$. By strong duality and complementary slackness, any optimal integer pair assigns each item $i$ to a state in $M_i$, so its group counts satisfy all bounds and form a feasible circulation; integrality of bounds then guarantees an integer circulation \citep{ahuja1993network}, found by constant-size max-flow. Choosing $n_g^{xy}$ inside the nonempty integer intervals of Table~\ref{tab:sel_12groups} yields nonnegative state counts
\[
n_g^{(0)}=n_g-n_g^x-n_g^y+n_g^{xy},\qquad
n_g^{(1)}=n_g^x-n_g^{xy},\qquad
n_g^{(2)}=n_g^y-n_g^{xy},\qquad
n_g^{(3)}=n_g^{xy},
\]
with zero weight on disallowed states (for $\{0,1,2,3\}$, $0\le n_g^x,n_g^y\le n_g$ ensures $\max\{0,n_g^x+n_g^y-n_g\}\le\min\{n_g^x,n_g^y\}$). Assigning states accordingly satisfies both cardinality constraints while placing every item in $M_i$, so complementary slackness yields an optimal pair with $\Phi(x,y)=\psi(\mu_1^\star,\mu_2^\star)=H_w$ in $O(n)$ time, keeping total complexity $O(n\log n)$.

\begin{table}[htbp]
\singlespacing
\caption{Circulation bounds and admissible integer intervals for $n_g^{xy}$ for all 12 complementary-slackness state sets $M_g$ in cardinality-constrained selection.}\label{tab:sel_12groups}
\setlength{\tabcolsep}{2.4pt}
\footnotesize
\begin{tabular*}{\textwidth}{@{\extracolsep{\fill}}l l c c c c@{}}
\toprule
Type & \shortstack{Allowed\\states $M_g$} & \shortstack{Bounds\\on $n_g^x$} & \shortstack{Bounds\\on $n_g^y$} & \shortstack{Bounds on\\$n_g^x+n_g^y$} & \shortstack{Integer interval\\for $n_g^{xy}$} \\
\midrule
\multirow{4}{*}{Singleton (4)}
  & $\{0\}$ & $0$ & $0$ & $0$ & $\{0\}$ \\
  & $\{1\}$ & $n_g$ & $0$ & $n_g$ & $\{0\}$ \\
  & $\{2\}$ & $0$ & $n_g$ & $n_g$ & $\{0\}$ \\
  & $\{3\}$ & $n_g$ & $n_g$ & $2n_g$ & $\{n_g\}$ \\
\midrule
\multirow{5}{*}{Pair (5)}
  & $\{0,1\}$ & $[0,n_g]$ & $0$ & $[0,n_g]$ & $\{0\}$ \\
  & $\{0,2\}$ & $0$ & $[0,n_g]$ & $[0,n_g]$ & $\{0\}$ \\
  & $\{1,2\}$ & $[0,n_g]$ & $[0,n_g]$ & $n_g$ & $\{0\}$ \\
  & $\{1,3\}$ & $n_g$ & $[0,n_g]$ & $[n_g,2n_g]$ & $\{n_g^y\}$ \\
  & $\{2,3\}$ & $[0,n_g]$ & $n_g$ & $[n_g,2n_g]$ & $\{n_g^x\}$ \\
\midrule
\multirow{2}{*}{Triple (2)}
  & $\{0,1,2\}$ & $[0,n_g]$ & $[0,n_g]$ & $[0,n_g]$ & $\{0\}$ \\
  & $\{1,2,3\}$ & $[0,n_g]$ & $[0,n_g]$ & $[n_g,2n_g]$ & $\{n_g^x+n_g^y-n_g\}$ \\
\midrule
\multirow{2}{*}{Quadruple (1)}
  & \multirow{2}{*}{$\{0,1,2,3\}$} & \multirow{2}{*}{$[0,n_g]$} & \multirow{2}{*}{$[0,n_g]$} & \multirow{2}{*}{$[0,2n_g]$} & $\bigl[\max\{0,n_g^x+n_g^y-n_g\},$ \\
  & & & & & $\min\{n_g^x,n_g^y\}\bigr]$ \\
\bottomrule
\end{tabular*}
\par\vspace{3pt}
\begin{minipage}{\textwidth}\footnotesize\singlespacing
\emph{Notes:} For all 12 cases, the circulation bounds keep $(n_g^{(0)},n_g^{(1)},n_g^{(2)},n_g^{(3)})$ nonnegative with zero count on disallowed states.
\end{minipage}
\end{table}

\subsection{Tree Dynamic Programming and Path Recovery for Series-Parallel Shortest Path}\label{app:sp_oracle}

Let $T$ be a TTSP decomposition tree with $m$ leaves (original edges) and internal nodes of degree $\ge 2$, giving at most $2m-1$ nodes and $O(m)$ child incidences. Following the bottom-up recursion for series-parallel graphs \citep{takamizawa1982linear} and the three-state joint recursion of \citet[Lemma~4.11]{chassein2021complexity}, maintain at each node $v\in T$ the single-path optima $A_v,B_v$ under $a,b$ and the joint optimum $H_v$:
\begin{itemize}
\item \textbf{Leaf $e$:} $A_e=a_e$, $B_e=b_e$, $H_e=a_e+b_e+\pi_e$.
\item \textbf{Series node $v$ with children $u_1,\ldots,u_\tau$:} disjoint child edge sets give $A_v=\sum_{h=1}^\tau A_{u_h}$, $B_v=\sum_{h=1}^\tau B_{u_h}$, and $H_v=\sum_{h=1}^\tau H_{u_h}$.
\item \textbf{Parallel node $v$ with children $u_1,\ldots,u_\tau$:} routing both paths through one child yields $H_{u_h}$, while distinct children $u_h\ne u_l$ share no edges and cost $A_{u_h}+B_{u_l}$, giving
\[
\begin{aligned}
A_v&=\min_{1\le h\le \tau} A_{u_h},\qquad B_v=\min_{1\le h\le \tau} B_{u_h},\\
H_v&=\min\left\{\min_{1\le h\le \tau} H_{u_h},\ \min_{h\ne l}\bigl(A_{u_h}+B_{u_l}\bigr)\right\}.
\end{aligned}
\]
\end{itemize}
At a parallel node, tracking the two smallest $A_{u_h}$ values at distinct indices computes $\min_{h\ne l}(A_{u_h}+B_{u_l})$ in $O(\tau)$ time. Storing only scalar optima and constant-size recovery pointers per node ($p_v^A,p_v^B$, plus either the best common child or optimal distinct pair $(h^\star,l^\star)$) avoids $O(m^2)$ path copying. One postorder evaluation and one top-down pointer traversal (recursing into all children at series nodes and into the recorded branch or distinct branches at parallel nodes) visit each node at most once per path, completing evaluation and recovery in $O(m)$ time and space.

\FloatBarrier
\section{Supplementary Numerical Tables}\label{app:supp_tables}

Table~\ref{tab:b1_large_q} provides the full numerical results for the large-$q$ stress test summarized in Figure~\ref{fig:large_q}, and Table~\ref{tab:b2_memory} summarizes process-tree peak resident set size (RSS) statistics across all two-solution ($k=2$) experiments (peak RSS statistics for $k=3$ are reported directly in Section~\ref{sec:comp_k3}).

\begin{table}[!htbp]
\singlespacing
\caption{Numerical results of the large-$q$ stress test ($n=m=1{,}000,\ d_{\max}=1{,}000$, ten seeds, four cores, 300\,s time limit).}\label{tab:b1_large_q}
\setlength{\tabcolsep}{2.2pt}
\footnotesize
\begin{tabular*}{\textwidth}{@{\extracolsep{\fill}}r rrrr rrr r@{}}
\toprule
 & \multicolumn{4}{c}{\texttt{JOINT}} & \multicolumn{3}{c}{\texttt{CG21}} & \shortstack{Reduction\\ratio} \\
\cmidrule(lr){2-5}\cmidrule(lr){6-8}
$q$ & Solved & \shortstack{Mean\\$|\widehat{W}_2|$} & Bound$^\dagger$ & \shortstack{Mean / med.\\(s)} & Solved & \shortstack{Mean\\$|C_{\mathrm{seq}}|$} & \shortstack{Mean\\(s)} & $|C_{\mathrm{seq}}|/|\widehat{W}_2|$ \\
\midrule
\multicolumn{9}{@{}l}{\emph{Panel A: Cardinality-constrained selection ($n=1{,}000$)}} \\
50 & 10/10 & 2,600 & 2,602 & 1.00 / 1.01 & 10/10 & 355,179 & 213.9 & $137\times$ \\
100 & 10/10 & 10,191 & 10,202 & 2.01 / 2.02 & 0/10 & 2,695,159 & \texttt{TL} & $264\times$ \\
200 & 10/10 & 40,339 & 40,402 & 6.80 / 6.88 & \multicolumn{3}{c}{Excluded (candidate/memory limits)} & --- \\
300 & 10/10 & 90,441 & 90,602 & 15.48 / 15.47 & \multicolumn{3}{c}{Excluded (candidate/memory limits)} & --- \\
500 & 10/10 & 250,457 & 251,002 & 44.06 / 43.82 & \multicolumn{3}{c}{Excluded (candidate/memory limits)} & $812\times^\ast$ \\
\midrule
\multicolumn{9}{@{}l}{\emph{Panel B: Series-parallel shortest path ($m=1{,}000$)}} \\
50 & 10/10 & 2,600 & 2,602 & 1.36 / 1.36 & 10/10 & 355,013 & 83.7 & $137\times$ \\
100 & 10/10 & 10,189 & 10,202 & 3.75 / 3.88 & 0/10 & 2,692,600 & \texttt{TL} & $264\times$ \\
200 & 10/10 & 40,347 & 40,402 & 14.25 / 15.11 & \multicolumn{3}{c}{Excluded (candidate/memory limits)} & --- \\
300 & 10/10 & 90,456 & 90,602 & 31.09 / 31.11 & \multicolumn{3}{c}{Excluded (candidate/memory limits)} & --- \\
500 & 10/10 & 250,497 & 251,002 & 91.64 / 92.28 & \multicolumn{3}{c}{Excluded (candidate/memory limits)} & --- \\
\bottomrule
\end{tabular*}
\par\vspace{3pt}
\begin{minipage}{\textwidth}\footnotesize\singlespacing
\emph{Notes:} $\dagger$ denotes the tight theoretical bound $q^2+2q+2$ (Proposition~\ref{prop:k2_explicit}); \texttt{TL} indicates 0/10 solved within 300\,s. $\ast$ uses the independent exact count $|C_{\mathrm{seq}}|=203{,}400{,}316$ at $q=500$ (seed~1), giving $203{,}400{,}316 / 250{,}457 \approx 812\times$.
\end{minipage}
\end{table}

\begin{table}[!htbp]
\singlespacing
\caption{Median and maximum process-tree peak resident set size (RSS; MB) across the two-solution ($k=2$) experiments, with the run that produced each maximum.}\label{tab:b2_memory}
\setlength{\tabcolsep}{3.5pt}
\footnotesize
\begin{tabularx}{\textwidth}{@{}l r r >{\raggedright\arraybackslash}X@{}}
\toprule
Method & Median (MB) & Maximum (MB) & Maximum run (experiment $\cdot$ instance $\cdot$ status) \\
\midrule
\alg{JOINT} & 192.2 & 535.9 & Parallel scaling (8 workers) $\cdot$ Min-KP Corr. $n=400$, seed 7 (OPT) \\
\alg{JOINT-C} & 196.4 & 258.2 & Full curve $\cdot$ Min-KP IID $n=200$, seed 3 (OPT) \\
\alg{JOINT-NS} & 188.2 & 7{,}073.5 & Screening ablation $\cdot$ Min-KP Corr. $n=600$, seed 6 (TL) \\
\alg{CG21} & 266.0 & 8{,}264.8 & Large-scale $\cdot$ Min-KP Corr. $n=600$, seed 8 (TL) \\
\alg{CG21+Screen}$^\ast$ & 378.4 & 694.5 & Large-scale $\cdot$ Min-KP Corr. $n=600$, seed 1 (TL) \\
\alg{CG21-C} & 266.2 & 428.0 & Full curve $\cdot$ Selection IID $n=800$, seed 7 (TL) \\
\alg{HKW15} & 939.0 & 3{,}598.3 & Benchmark $\cdot$ Selection IID $n=80$, seed 5 (TL) \\
\alg{CGKP19-BB} & 87.7 & 3{,}314.5 & Benchmark $\cdot$ Selection IID $n=160$, seed 3 (TL) \\
\alg{CGKP19-EA} & 22{,}572.7 & 56{,}072.6 & Correlation $\cdot$ Min-KP Anti. $n=50$, seed 1 (TL) \\
\alg{APS22-Ex} & 168.5 & 1{,}724.3 & Correlation $\cdot$ Selection Anti. $n=80$, seed 10 (RL) \\
\alg{APS22-H} & 56.0 & 98.5 & Benchmark $\cdot$ Selection IID $n=40$, seed 3 (Heur.) \\
\alg{GSGD23} & 156.1 & 3{,}718.3 & Benchmark $\cdot$ Selection IID $n=320$, seed 8 (TL) \\
\bottomrule
\end{tabularx}
\par\vspace{3pt}
\begin{minipage}{\textwidth}\footnotesize\singlespacing
\emph{Notes:} Process-tree peak RSS is the maximum resident set size summed over the main process and all owned worker processes. $\ast$ \alg{CG21+Screen} ran only on the 180 large-scale instances of Table~\ref{tab:e2a_scale} ($n/m\in[400,1{,}600]$), raising its overall median above \alg{CG21} (which includes smaller runs). On those 180 instances, median/maximum peaks are 363.6/8{,}264.8\,MB (\alg{CG21}), 378.4/694.5\,MB (\alg{CG21+Screen}, 11.9$\times$ lower max), and 196.1/325.5\,MB (\alg{JOINT}).
\end{minipage}
\end{table}

\FloatBarrier
\section*{CRediT authorship contribution statement}
\textbf{Xuhe Tan:} Conceptualization, Methodology, Software, Validation, Formal analysis, Investigation, Data curation, Visualization, Writing -- original draft.
\textbf{Chuanhou Gao:} Conceptualization, Supervision, Formal analysis, Funding acquisition, Writing -- review \& editing.

\section*{Declaration of competing interest}
The authors declare that they have no known competing financial interests or personal relationships that could have appeared to influence the work reported in this paper.

\section*{Data and code availability}
All test instances are generated deterministically from the sampling schemes described in Section~\ref{sec:comp_setup}. The Python implementation of all proposed and baseline algorithms, instance generation scripts, and experimental result tables are publicly available at \url{https://github.com/Tanxuhe/joint-kmmm}.

\section*{Declaration of generative AI and AI-assisted technologies in the manuscript preparation process}
During the preparation of this work the authors used Google Gemini in order to improve the readability and language of the manuscript. After using this tool, the authors reviewed and edited the content as needed and take full responsibility for the content of the published article.

\section*{Acknowledgements}
This work was supported by the Fundamental and Interdisciplinary Disciplines Breakthrough Plan of the Ministry of Education of China [grant number JYB2025XDXM103]; and the National Key Research and Development Program of China [grant number 2025YFA1016800]. The funding sources had no involvement in study design; in the collection, analysis and interpretation of data; in the writing of the report; or in the decision to submit the article for publication.

{\singlespacing\small\setlength{\bibsep}{1.5pt}
\bibliographystyle{cas-model2-names}
\bibliography{references}

\begin{thebibliography}{46}
\expandafter\ifx\csname natexlab\endcsname\relax\def\natexlab#1{#1}\fi
\providecommand{\url}[1]{\texttt{#1}}
\providecommand{\href}[2]{#2}
\providecommand{\path}[1]{#1}
\providecommand{\DOIprefix}{doi:}
\providecommand{\ArXivprefix}{arXiv:}
\providecommand{\URLprefix}{URL: }
\providecommand{\Pubmedprefix}{pmid:}
\providecommand{\doi}[1]{\href{http://dx.doi.org/#1}{\path{#1}}}
\providecommand{\Pubmed}[1]{\href{pmid:#1}{\path{#1}}}
\providecommand{\bibinfo}[2]{#2}
\ifx\xfnm\relax \def\xfnm[#1]{\unskip,\space#1}\fi
\bibitem[{Ahuja et~al.(1993)Ahuja, Magnanti and Orlin}]{ahuja1993network}
\bibinfo{author}{Ahuja, R.K.}, \bibinfo{author}{Magnanti, T.L.},
  \bibinfo{author}{Orlin, J.B.}, \bibinfo{year}{1993}.
\newblock \bibinfo{title}{Network Flows: Theory, Algorithms, and Applications}.
\newblock \bibinfo{publisher}{Prentice Hall}, \bibinfo{address}{Englewood
  Cliffs, NJ}.
\bibitem[{Aissi et~al.(2009)Aissi, Bazgan and Vanderpooten}]{aissi2009min}
\bibinfo{author}{Aissi, H.}, \bibinfo{author}{Bazgan, C.},
  \bibinfo{author}{Vanderpooten, D.}, \bibinfo{year}{2009}.
\newblock \bibinfo{title}{Min--max and min--max regret versions of
  combinatorial optimization problems: A survey}.
\newblock \bibinfo{journal}{European Journal of Operational Research}
  \bibinfo{volume}{197}, \bibinfo{pages}{427--438}.
\newblock \DOIprefix\doi{10.1016/j.ejor.2008.09.012}.
\bibitem[{{\'A}lvarez-Miranda et~al.(2013){\'A}lvarez-Miranda, Ljubi{\'c} and
  Toth}]{alvarez2013note}
\bibinfo{author}{{\'A}lvarez-Miranda, E.}, \bibinfo{author}{Ljubi{\'c}, I.},
  \bibinfo{author}{Toth, P.}, \bibinfo{year}{2013}.
\newblock \bibinfo{title}{A note on the {Bertsimas} \& {Sim} algorithm for
  robust combinatorial optimization problems}.
\newblock \bibinfo{journal}{4OR} \bibinfo{volume}{11},
  \bibinfo{pages}{349--360}.
\newblock \DOIprefix\doi{10.1007/s10288-013-0231-6}.
\bibitem[{Arslan et~al.(2022)Arslan, Poss and Silva}]{arslan2022min}
\bibinfo{author}{Arslan, A.N.}, \bibinfo{author}{Poss, M.},
  \bibinfo{author}{Silva, M.}, \bibinfo{year}{2022}.
\newblock \bibinfo{title}{Min--sup--min robust combinatorial optimization with
  few recourse solutions}.
\newblock \bibinfo{journal}{INFORMS Journal on Computing} \bibinfo{volume}{34},
  \bibinfo{pages}{2212--2228}.
\newblock \DOIprefix\doi{10.1287/ijoc.2021.1156}.
\bibitem[{Ben-Tal et~al.(2009)Ben-Tal, El~Ghaoui and
  Nemirovski}]{bental2009robust}
\bibinfo{author}{Ben-Tal, A.}, \bibinfo{author}{El~Ghaoui, L.},
  \bibinfo{author}{Nemirovski, A.}, \bibinfo{year}{2009}.
\newblock \bibinfo{title}{Robust Optimization}.
\newblock \bibinfo{publisher}{Princeton University Press},
  \bibinfo{address}{Princeton, NJ}.
\bibitem[{Ben-Tal et~al.(2004)Ben-Tal, Goryashko, Guslitzer and
  Nemirovski}]{bental2004adjustable}
\bibinfo{author}{Ben-Tal, A.}, \bibinfo{author}{Goryashko, A.},
  \bibinfo{author}{Guslitzer, E.}, \bibinfo{author}{Nemirovski, A.},
  \bibinfo{year}{2004}.
\newblock \bibinfo{title}{Adjustable robust solutions of uncertain linear
  programs}.
\newblock \bibinfo{journal}{Mathematical Programming} \bibinfo{volume}{99},
  \bibinfo{pages}{351--376}.
\newblock \DOIprefix\doi{10.1007/s10107-003-0454-y}.
\bibitem[{Ben-Tal and Nemirovski(1998)}]{bental1998robust}
\bibinfo{author}{Ben-Tal, A.}, \bibinfo{author}{Nemirovski, A.},
  \bibinfo{year}{1998}.
\newblock \bibinfo{title}{Robust convex optimization}.
\newblock \bibinfo{journal}{Mathematics of Operations Research}
  \bibinfo{volume}{23}, \bibinfo{pages}{769--805}.
\newblock \DOIprefix\doi{10.1287/moor.23.4.769}.
\bibitem[{Bertsimas et~al.(2011)Bertsimas, Brown and
  Caramanis}]{bertsimas2011theory}
\bibinfo{author}{Bertsimas, D.}, \bibinfo{author}{Brown, D.B.},
  \bibinfo{author}{Caramanis, C.}, \bibinfo{year}{2011}.
\newblock \bibinfo{title}{Theory and applications of robust optimization}.
\newblock \bibinfo{journal}{SIAM Review} \bibinfo{volume}{53},
  \bibinfo{pages}{464--501}.
\newblock \DOIprefix\doi{10.1137/080734510}.
\bibitem[{Bertsimas and Caramanis(2010)}]{bertsimas2010finite}
\bibinfo{author}{Bertsimas, D.}, \bibinfo{author}{Caramanis, C.},
  \bibinfo{year}{2010}.
\newblock \bibinfo{title}{Finite adaptability in multistage linear
  optimization}.
\newblock \bibinfo{journal}{IEEE Transactions on Automatic Control}
  \bibinfo{volume}{55}, \bibinfo{pages}{2751--2766}.
\newblock \DOIprefix\doi{10.1109/TAC.2010.2049764}.
\bibitem[{Bertsimas and Sim(2003)}]{bertsimas2003robust}
\bibinfo{author}{Bertsimas, D.}, \bibinfo{author}{Sim, M.},
  \bibinfo{year}{2003}.
\newblock \bibinfo{title}{Robust discrete optimization and network flows}.
\newblock \bibinfo{journal}{Mathematical Programming} \bibinfo{volume}{98},
  \bibinfo{pages}{49--71}.
\newblock \DOIprefix\doi{10.1007/s10107-003-0396-4}.
\bibitem[{Bertsimas and Sim(2004)}]{bertsimas2004price}
\bibinfo{author}{Bertsimas, D.}, \bibinfo{author}{Sim, M.},
  \bibinfo{year}{2004}.
\newblock \bibinfo{title}{The price of robustness}.
\newblock \bibinfo{journal}{Operations Research} \bibinfo{volume}{52},
  \bibinfo{pages}{35--53}.
\newblock \DOIprefix\doi{10.1287/opre.1030.0065}.
\bibitem[{Brauner et~al.(2024)Brauner, Gurevsky and
  Kovalyov}]{brauner2024single}
\bibinfo{author}{Brauner, N.}, \bibinfo{author}{Gurevsky, E.},
  \bibinfo{author}{Kovalyov, M.Y.}, \bibinfo{year}{2024}.
\newblock \bibinfo{title}{A single representative min--max--min robust
  selection problem with alternatives and budgeted uncertainty}.
\newblock \bibinfo{journal}{Discrete Applied Mathematics}
  \bibinfo{volume}{349}, \bibinfo{pages}{106--112}.
\newblock \DOIprefix\doi{10.1016/j.dam.2024.02.005}.
\bibitem[{Buchheim and Kurtz(2017)}]{buchheim2017min}
\bibinfo{author}{Buchheim, C.}, \bibinfo{author}{Kurtz, J.},
  \bibinfo{year}{2017}.
\newblock \bibinfo{title}{Min--max--min robust combinatorial optimization}.
\newblock \bibinfo{journal}{Mathematical Programming} \bibinfo{volume}{163},
  \bibinfo{pages}{1--23}.
\newblock \DOIprefix\doi{10.1007/s10107-016-1053-z}.
\bibitem[{Buchheim and Kurtz(2018a)}]{buchheim2018complexity}
\bibinfo{author}{Buchheim, C.}, \bibinfo{author}{Kurtz, J.},
  \bibinfo{year}{2018}a.
\newblock \bibinfo{title}{Complexity of min--max--min robustness for
  combinatorial optimization under discrete uncertainty}.
\newblock \bibinfo{journal}{Discrete Optimization} \bibinfo{volume}{28},
  \bibinfo{pages}{1--15}.
\newblock \DOIprefix\doi{10.1016/j.disopt.2017.08.006}.
\bibitem[{Buchheim and Kurtz(2018b)}]{buchheim2018robust}
\bibinfo{author}{Buchheim, C.}, \bibinfo{author}{Kurtz, J.},
  \bibinfo{year}{2018}b.
\newblock \bibinfo{title}{Robust combinatorial optimization under convex and
  discrete cost uncertainty}.
\newblock \bibinfo{journal}{EURO Journal on Computational Optimization}
  \bibinfo{volume}{6}, \bibinfo{pages}{211--238}.
\newblock \DOIprefix\doi{10.1007/s13675-018-0103-0}.
\bibitem[{Chassein and Goerigk(2021)}]{chassein2021complexity}
\bibinfo{author}{Chassein, A.}, \bibinfo{author}{Goerigk, M.},
  \bibinfo{year}{2021}.
\newblock \bibinfo{title}{On the complexity of min--max--min robustness with
  two alternatives and budgeted uncertainty}.
\newblock \bibinfo{journal}{Discrete Applied Mathematics}
  \bibinfo{volume}{296}, \bibinfo{pages}{141--163}.
\newblock \DOIprefix\doi{10.1016/j.dam.2020.05.017}.
\bibitem[{Chassein et~al.(2018)Chassein, Goerigk, Kasperski and
  Zieli{\'n}ski}]{chassein2018recoverable}
\bibinfo{author}{Chassein, A.}, \bibinfo{author}{Goerigk, M.},
  \bibinfo{author}{Kasperski, A.}, \bibinfo{author}{Zieli{\'n}ski, P.},
  \bibinfo{year}{2018}.
\newblock \bibinfo{title}{On recoverable and two-stage robust selection
  problems with budgeted uncertainty}.
\newblock \bibinfo{journal}{European Journal of Operational Research}
  \bibinfo{volume}{265}, \bibinfo{pages}{423--436}.
\newblock \DOIprefix\doi{10.1016/j.ejor.2017.08.013}.
\bibitem[{Chassein et~al.(2019)Chassein, Goerigk, Kurtz and
  Poss}]{chassein2019faster}
\bibinfo{author}{Chassein, A.}, \bibinfo{author}{Goerigk, M.},
  \bibinfo{author}{Kurtz, J.}, \bibinfo{author}{Poss, M.},
  \bibinfo{year}{2019}.
\newblock \bibinfo{title}{Faster algorithms for min--max--min robustness for
  combinatorial problems with budgeted uncertainty}.
\newblock \bibinfo{journal}{European Journal of Operational Research}
  \bibinfo{volume}{279}, \bibinfo{pages}{308--319}.
\newblock \DOIprefix\doi{10.1016/j.ejor.2019.05.045}.
\bibitem[{Edelsbrunner(1987)}]{edelsbrunner1987algorithms}
\bibinfo{author}{Edelsbrunner, H.}, \bibinfo{year}{1987}.
\newblock \bibinfo{title}{Algorithms in Combinatorial Geometry}.
\newblock \bibinfo{publisher}{Springer}, \bibinfo{address}{Berlin}.
\bibitem[{Eisner and Severance(1976)}]{eisner1976mathematical}
\bibinfo{author}{Eisner, M.J.}, \bibinfo{author}{Severance, D.G.},
  \bibinfo{year}{1976}.
\newblock \bibinfo{title}{Mathematical techniques for efficient record
  segmentation in large shared databases}.
\newblock \bibinfo{journal}{Journal of the ACM} \bibinfo{volume}{23},
  \bibinfo{pages}{619--635}.
\newblock \DOIprefix\doi{10.1145/321978.321982}.
\bibitem[{Ghahtarani et~al.(2023)Ghahtarani, Saif, Ghasemi and
  Delage}]{ghahtarani2023double}
\bibinfo{author}{Ghahtarani, A.}, \bibinfo{author}{Saif, A.},
  \bibinfo{author}{Ghasemi, A.}, \bibinfo{author}{Delage, E.},
  \bibinfo{year}{2023}.
\newblock \bibinfo{title}{A double-oracle, logic-based {Benders} decomposition
  approach to solve the {$K$}-adaptability problem}.
\newblock \bibinfo{journal}{Computers \& Operations Research}
  \bibinfo{volume}{155}, \bibinfo{pages}{106243}.
\newblock \DOIprefix\doi{10.1016/j.cor.2023.106243}.
\bibitem[{Goerigk and Khosravi(2024)}]{goerigk2024benchmarking}
\bibinfo{author}{Goerigk, M.}, \bibinfo{author}{Khosravi, M.},
  \bibinfo{year}{2024}.
\newblock \bibinfo{title}{Benchmarking problems for robust discrete
  optimization}.
\newblock \bibinfo{journal}{Computers \& Operations Research}
  \bibinfo{volume}{166}, \bibinfo{pages}{106608}.
\newblock \DOIprefix\doi{10.1016/j.cor.2024.106608}.
\bibitem[{Goerigk and Kurtz(2025)}]{goerigk2025data}
\bibinfo{author}{Goerigk, M.}, \bibinfo{author}{Kurtz, J.},
  \bibinfo{year}{2025}.
\newblock \bibinfo{title}{Data-driven prediction of relevant scenarios for
  robust combinatorial optimization}.
\newblock \bibinfo{journal}{Computers \& Operations Research}
  \bibinfo{volume}{174}, \bibinfo{pages}{106886}.
\newblock \DOIprefix\doi{10.1016/j.cor.2024.106886}.
\bibitem[{Goerigk et~al.(2020)Goerigk, Kurtz and Poss}]{goerigk2020min}
\bibinfo{author}{Goerigk, M.}, \bibinfo{author}{Kurtz, J.},
  \bibinfo{author}{Poss, M.}, \bibinfo{year}{2020}.
\newblock \bibinfo{title}{Min--max--min robustness for combinatorial problems
  with discrete budgeted uncertainty}.
\newblock \bibinfo{journal}{Discrete Applied Mathematics}
  \bibinfo{volume}{285}, \bibinfo{pages}{707--725}.
\newblock \DOIprefix\doi{10.1016/j.dam.2020.07.011}.
\bibitem[{Hanasusanto et~al.(2015)Hanasusanto, Kuhn and
  Wiesemann}]{hanasusanto2015k}
\bibinfo{author}{Hanasusanto, G.A.}, \bibinfo{author}{Kuhn, D.},
  \bibinfo{author}{Wiesemann, W.}, \bibinfo{year}{2015}.
\newblock \bibinfo{title}{{$K$}-adaptability in two-stage robust binary
  programming}.
\newblock \bibinfo{journal}{Operations Research} \bibinfo{volume}{63},
  \bibinfo{pages}{877--891}.
\newblock \DOIprefix\doi{10.1287/opre.2015.1392}.
\bibitem[{Julien et~al.(2025)Julien, Postek and Birbil}]{julien2025machine}
\bibinfo{author}{Julien, E.}, \bibinfo{author}{Postek, K.},
  \bibinfo{author}{Birbil, {\c{S}}.{\.I}.}, \bibinfo{year}{2025}.
\newblock \bibinfo{title}{Machine learning for {$K$}-adaptability in two-stage
  robust optimization}.
\newblock \bibinfo{journal}{INFORMS Journal on Computing} \bibinfo{volume}{37},
  \bibinfo{pages}{644--665}.
\newblock \DOIprefix\doi{10.1287/ijoc.2022.0314}.
\bibitem[{K{\"a}mmerling and Kurtz(2020)}]{kammerling2020oracle}
\bibinfo{author}{K{\"a}mmerling, N.}, \bibinfo{author}{Kurtz, J.},
  \bibinfo{year}{2020}.
\newblock \bibinfo{title}{Oracle-based algorithms for binary two-stage robust
  optimization}.
\newblock \bibinfo{journal}{Computational Optimization and Applications}
  \bibinfo{volume}{77}, \bibinfo{pages}{539--569}.
\newblock \DOIprefix\doi{10.1007/s10589-020-00207-w}.
\bibitem[{Kasperski and Zieli{\'n}ski(2016)}]{kasperski2016robust}
\bibinfo{author}{Kasperski, A.}, \bibinfo{author}{Zieli{\'n}ski, P.},
  \bibinfo{year}{2016}.
\newblock \bibinfo{title}{Robust discrete optimization under discrete and
  interval uncertainty: A survey}, in: \bibinfo{editor}{Doumpos, M.},
  \bibinfo{editor}{Zopounidis, C.}, \bibinfo{editor}{Grigoroudis, E.} (Eds.),
  \bibinfo{booktitle}{Robustness Analysis in Decision Aiding, Optimization, and
  Analytics}. \bibinfo{publisher}{Springer}, \bibinfo{address}{Cham}. volume
  \bibinfo{volume}{241} of \textit{\bibinfo{series}{International Series in
  Operations Research \& Management Science}}, pp. \bibinfo{pages}{113--143}.
\newblock \DOIprefix\doi{10.1007/978-3-319-33121-8_6}.
\bibitem[{Kellerer et~al.(2004)Kellerer, Pferschy and
  Pisinger}]{kellerer2004knapsack}
\bibinfo{author}{Kellerer, H.}, \bibinfo{author}{Pferschy, U.},
  \bibinfo{author}{Pisinger, D.}, \bibinfo{year}{2004}.
\newblock \bibinfo{title}{Knapsack Problems}.
\newblock \bibinfo{publisher}{Springer}, \bibinfo{address}{Berlin}.
\bibitem[{Kouvelis and Yu(1997)}]{kouvelis1997robust}
\bibinfo{author}{Kouvelis, P.}, \bibinfo{author}{Yu, G.}, \bibinfo{year}{1997}.
\newblock \bibinfo{title}{Robust Discrete Optimization and Its Applications}.
\newblock \bibinfo{publisher}{Kluwer Academic Publishers},
  \bibinfo{address}{Dordrecht}.
\bibitem[{Kurtz(2024)}]{kurtz2024approximation}
\bibinfo{author}{Kurtz, J.}, \bibinfo{year}{2024}.
\newblock \bibinfo{title}{Approximation guarantees for min--max--min robust
  optimization and {$k$}-adaptability under objective uncertainty}.
\newblock \bibinfo{journal}{SIAM Journal on Optimization} \bibinfo{volume}{34},
  \bibinfo{pages}{2121--2149}.
\newblock \DOIprefix\doi{10.1137/23M1595084}.
\bibitem[{Kurtz(2026)}]{kurtz2026bounding}
\bibinfo{author}{Kurtz, J.}, \bibinfo{year}{2026}.
\newblock \bibinfo{title}{Bounding the optimal number of policies for robust
  {$K$}-adaptability}.
\newblock \bibinfo{journal}{Mathematical Programming}
  \DOIprefix\doi{10.1007/s10107-026-02329-1}. \bibinfo{note}{{Advance online
  publication}}.
\bibitem[{Lee and Kwon(2014)}]{lee2014short}
\bibinfo{author}{Lee, T.}, \bibinfo{author}{Kwon, C.}, \bibinfo{year}{2014}.
\newblock \bibinfo{title}{A short note on the robust combinatorial optimization
  problems with cardinality constrained uncertainty}.
\newblock \bibinfo{journal}{4OR} \bibinfo{volume}{12},
  \bibinfo{pages}{373--378}.
\newblock \DOIprefix\doi{10.1007/s10288-014-0270-7}.
\bibitem[{Lendl et~al.(2019)Lendl, {\'C}usti{\'c} and
  Punnen}]{lendl2019combinatorial}
\bibinfo{author}{Lendl, S.}, \bibinfo{author}{{\'C}usti{\'c}, A.},
  \bibinfo{author}{Punnen, A.P.}, \bibinfo{year}{2019}.
\newblock \bibinfo{title}{Combinatorial optimization problems with interaction
  costs: Complexity and solvable cases}.
\newblock \bibinfo{journal}{Discrete Optimization} \bibinfo{volume}{33},
  \bibinfo{pages}{101--117}.
\newblock \DOIprefix\doi{10.1016/j.disopt.2019.03.004}.
\bibitem[{Martello and Toth(1990)}]{martello1990knapsack}
\bibinfo{author}{Martello, S.}, \bibinfo{author}{Toth, P.},
  \bibinfo{year}{1990}.
\newblock \bibinfo{title}{Knapsack Problems: Algorithms and Computer
  Implementations}.
\newblock \bibinfo{publisher}{John Wiley \& Sons},
  \bibinfo{address}{Chichester}.
\bibitem[{Nemesch et~al.(2025)Nemesch, Ruzika, Thielen and
  Wittmann}]{nemesch2025survey}
\bibinfo{author}{Nemesch, L.}, \bibinfo{author}{Ruzika, S.},
  \bibinfo{author}{Thielen, C.}, \bibinfo{author}{Wittmann, A.},
  \bibinfo{year}{2025}.
\newblock \bibinfo{title}{A survey of exact and approximation algorithms for
  linear-parametric optimization problems}.
\newblock \bibinfo{journal}{Journal of Global Optimization}
  \bibinfo{volume}{93}, \bibinfo{pages}{299--333}.
\newblock \DOIprefix\doi{10.1007/s10898-025-01512-6}.
\bibitem[{Pisinger(2005)}]{pisinger2005where}
\bibinfo{author}{Pisinger, D.}, \bibinfo{year}{2005}.
\newblock \bibinfo{title}{Where are the hard knapsack problems?}
\newblock \bibinfo{journal}{Computers \& Operations Research}
  \bibinfo{volume}{32}, \bibinfo{pages}{2271--2284}.
\newblock \DOIprefix\doi{10.1016/j.cor.2004.03.002}.
\bibitem[{Poss(2013)}]{poss2013robust}
\bibinfo{author}{Poss, M.}, \bibinfo{year}{2013}.
\newblock \bibinfo{title}{Robust combinatorial optimization with variable
  budgeted uncertainty}.
\newblock \bibinfo{journal}{4OR} \bibinfo{volume}{11}, \bibinfo{pages}{75--92}.
\newblock \DOIprefix\doi{10.1007/s10288-012-0217-9}.
\bibitem[{Poss(2018)}]{poss2018robust}
\bibinfo{author}{Poss, M.}, \bibinfo{year}{2018}.
\newblock \bibinfo{title}{Robust combinatorial optimization with knapsack
  uncertainty}.
\newblock \bibinfo{journal}{Discrete Optimization} \bibinfo{volume}{27},
  \bibinfo{pages}{88--102}.
\newblock \DOIprefix\doi{10.1016/j.disopt.2017.09.004}.
\bibitem[{Postek and {den Hertog}(2016)}]{postek2016multistage}
\bibinfo{author}{Postek, K.}, \bibinfo{author}{{den Hertog}, D.},
  \bibinfo{year}{2016}.
\newblock \bibinfo{title}{Multistage adjustable robust mixed-integer
  optimization via iterative splitting of the uncertainty set}.
\newblock \bibinfo{journal}{INFORMS Journal on Computing} \bibinfo{volume}{28},
  \bibinfo{pages}{553--574}.
\newblock \DOIprefix\doi{10.1287/ijoc.2016.0696}.
\bibitem[{Subramanyam et~al.(2020)Subramanyam, Gounaris and
  Wiesemann}]{subramanyam2020k}
\bibinfo{author}{Subramanyam, A.}, \bibinfo{author}{Gounaris, C.E.},
  \bibinfo{author}{Wiesemann, W.}, \bibinfo{year}{2020}.
\newblock \bibinfo{title}{{$K$}-adaptability in two-stage mixed-integer robust
  optimization}.
\newblock \bibinfo{journal}{Mathematical Programming Computation}
  \bibinfo{volume}{12}, \bibinfo{pages}{193--224}.
\newblock \DOIprefix\doi{10.1007/s12532-019-00174-2}.
\bibitem[{Takamizawa et~al.(1982)Takamizawa, Nishizeki and
  Saito}]{takamizawa1982linear}
\bibinfo{author}{Takamizawa, K.}, \bibinfo{author}{Nishizeki, T.},
  \bibinfo{author}{Saito, N.}, \bibinfo{year}{1982}.
\newblock \bibinfo{title}{Linear-time computability of combinatorial problems
  on series-parallel graphs}.
\newblock \bibinfo{journal}{Journal of the ACM} \bibinfo{volume}{29},
  \bibinfo{pages}{623--641}.
\newblock \DOIprefix\doi{10.1145/322326.322328}.
\bibitem[{Valdes et~al.(1982)Valdes, Tarjan and Lawler}]{valdes1982recognition}
\bibinfo{author}{Valdes, J.}, \bibinfo{author}{Tarjan, R.E.},
  \bibinfo{author}{Lawler, E.L.}, \bibinfo{year}{1982}.
\newblock \bibinfo{title}{The recognition of series parallel digraphs}.
\newblock \bibinfo{journal}{SIAM Journal on Computing} \bibinfo{volume}{11},
  \bibinfo{pages}{298--313}.
\newblock \DOIprefix\doi{10.1137/0211023}.
\bibitem[{Yan{\i}ko{\u{g}}lu et~al.(2019)Yan{\i}ko{\u{g}}lu, Gorissen and {den
  Hertog}}]{yanikoglu2019survey}
\bibinfo{author}{Yan{\i}ko{\u{g}}lu, {\.I}.}, \bibinfo{author}{Gorissen, B.L.},
  \bibinfo{author}{{den Hertog}, D.}, \bibinfo{year}{2019}.
\newblock \bibinfo{title}{A survey of adjustable robust optimization}.
\newblock \bibinfo{journal}{European Journal of Operational Research}
  \bibinfo{volume}{277}, \bibinfo{pages}{799--813}.
\newblock \DOIprefix\doi{10.1016/j.ejor.2018.08.031}.
\bibitem[{Zaslavsky(1975)}]{zaslavsky1975facing}
\bibinfo{author}{Zaslavsky, T.}, \bibinfo{year}{1975}.
\newblock \bibinfo{title}{Facing up to arrangements: Face-count formulas for
  partitions of space by hyperplanes}.
\newblock \bibinfo{journal}{Memoirs of the American Mathematical Society}
  \bibinfo{volume}{1}.
\newblock \DOIprefix\doi{10.1090/memo/0154}.
\bibitem[{Zeng and Zhao(2013)}]{zeng2013solving}
\bibinfo{author}{Zeng, B.}, \bibinfo{author}{Zhao, L.}, \bibinfo{year}{2013}.
\newblock \bibinfo{title}{Solving two-stage robust optimization problems using
  a column-and-constraint generation method}.
\newblock \bibinfo{journal}{Operations Research Letters} \bibinfo{volume}{41},
  \bibinfo{pages}{457--461}.
\newblock \DOIprefix\doi{10.1016/j.orl.2013.05.003}.

\end{thebibliography}
}

\end{document}